\documentclass[11pt]{amsart}
\usepackage[T1]{fontenc}
\usepackage[utf8]{inputenc}
\usepackage{lmodern}
\usepackage[margin=1in]{geometry}
\usepackage{amssymb,mathtools,mathrsfs}
\usepackage[expansion=false]{microtype}
\usepackage{enumitem}
\usepackage[colorlinks=true,linkcolor=blue,citecolor=blue,urlcolor=blue]{hyperref}
\newcommand{\C}{\mathbb C}

\newcommand{\dd}{\mathrm d}
\DeclareMathOperator{\Res}{Res}
\newtheorem{theorem}{Theorem}[section]
\newtheorem{proposition}[theorem]{Proposition}
\newtheorem{lemma}[theorem]{Lemma}
\newtheorem{corollary}[theorem]{Corollary}
\theoremstyle{definition}
\newtheorem{definition}[theorem]{Definition}
\theoremstyle{remark}
\newtheorem{remark}[theorem]{Remark}
\numberwithin{equation}{section}
\allowdisplaybreaks
\title[The conifold gap from the $x$--$y$ swap]{The conifold gap from the $x$--$y$ swap:\\
local recursion, the formal quintic, and toric mirrors}
\author[J. Chen]{Juping Chen}
\address{Juping Chen, Department of Mathematical Sciences, Tsinghua University,
Haidian District, Beijing 100084, China}
\email{cjp24@mails.tsinghua.edu.cn}
\author[L. Chen]{Linji Chen}
\address{Linji Chen, Beijing International Center for Mathematical Research,
Peking University, 5 Yiheyuan Road, Beijing 100871, China}
\email{aco@stu.pku.edu.cn}
\author[B. Fang]{Bohan Fang}
\address{Bohan Fang, Beijing International Center for Mathematical Research,
Peking University, 5 Yiheyuan Road, Beijing 100871, China}
\email{bohanfang@gmail.com}
\author[Z. Zong]{Zhengyu Zong}
\address{Zhengyu Zong, Department of Mathematical Sciences, Tsinghua University,
Haidian District, Beijing 100084, China}
\email{zyzong@mail.tsinghua.edu.cn}
\hypersetup{pdfauthor={Juping Chen, Linji Chen, Bohan Fang, and Zhengyu Zong}}
\begin{document}

\begin{abstract}
A conifold gap fixes the entire polar part of a higher-genus free energy
in the vanishing period. We derive a local gap theorem for topological
recursion from a selection rule for polynomial moments of a rational
reference curve. In the relative graph expansion, each nonzero moment
on the degenerating block requires a minimum weight, while the order
of a deformation bounds the weight it can supply. Their comparison removes all subleading
poles, including those arising from interactions with regular recursion
points. A separate residue calculation determines the leading
coefficient. For the root-specialized formal quintic we construct
local formal spectral data that realize the Givental potential in a
specified conifold period frame. The construction identifies its full
calibration, unit translation, bidifferential and vacuum, with physical
scale given by the exact geometric period. Local stationary phase bounds the pole at each loop order
and gives a holomorphic remainder at each fixed genus. For a one-node toric
mirror curve, the plumbing and polarization results of Chen, Chen, Fang
and Zong put the geometric free energy in the setting of the local
theorem. A stronger selection rule for its Gaussian neck identifies the
boundary value of the remainder with the limiting regular vacuum.
\end{abstract}
\maketitle
\vspace{-\baselineskip}
\tableofcontents
\clearpage

\section{Introduction}
\label{xy-introduction}

\subsection{Historical background and motivations}

The conifold gap has its origin in the physics of a vanishing cycle.
Strominger \cite{Strominger} identified the state that becomes massless
when the cycle collapses. Ghoshal and Vafa \cite{GhoshalVafa} related
the topological string near the conifold to the \(c=1\) string at the
self-dual radius, whose genus expansion gives the universal Bernoulli
coefficient of the leading pole. Huang and Klemm \cite{HK} used the gap
as a boundary condition in Seiberg--Witten theory. For the mirror
quintic, Huang, Klemm and Quackenbush \cite[Sections~2.2 and~3.5]{HKQ}
imposed it in the flat coordinate given by the ratio of the vanishing
period to a regular period. The absence of subleading poles then
constrains the holomorphic ambiguity left by the BCOV equations~\cite{BCOV}.

Write \(t\) for the normalized vanishing period, \(s\) for any local
coordinates tangent to the discriminant, and \(s_0\) for their base
value. In our sign and period conventions the gap for the free energy
\(F_g^c\) in the conifold frame takes the form
\begin{equation}
 F_g^c(t,s)=C_g t^{2-2g}+H_g(t,s),\qquad
 C_g=\frac{B_{2g}}{2g(2g-2)},\qquad
 H_g\in\C\{t,s-s_0\},\quad g\geq2.
 \label{xy-intro-gap}
\end{equation}
Here \(g\) is the genus index, \(z/(e^z-1)=\sum_{j\ge0}B_jz^j/j!\)
defines the Bernoulli numbers, and braces denote convergent power
series at the indicated point. Along with the universal leading
coefficient, \eqref{xy-intro-gap} prescribes the vanishing of every
coefficient from \(t^{3-2g}\) through \(t^{-1}\). A change of parameter
\(t\mapsto t(1+bt+\cdots)\) already changes the first of these
coefficients when \(b\ne0\). An argument for the gap must therefore
identify the physical scale to all orders.

For the resolved conifold, the all-genus gap follows from the
multiple-cover formula of Faber and Pandharipande
\cite[Theorem~3]{FP}. Brini \cite{Brini} proved the gap for local
\(\mathbb P^2\), and Chang, Guo, You and Zhang \cite[Theorem~2]{CGYZ}
proved it for the compact quintic threefold using mixed-spin
\(p\)-fields. In topological recursion, Iorgov, Iwaki, Lisovyy and
Zhuravlov \cite[Theorem~4.9]{IILZ} proved the gap for the free energies
of the Weierstrass elliptic spectral curve associated with Painlev\'e~I.
Chen, Chen, Fang and Zong \cite[Theorem~5.1 and Corollary~5.2]{CCFZ}
established the gap for regular one-node degenerations of toric mirror
curves. Our approach uses the \(x\)--\(y\) swap, which relates
topological recursion for \((x,y)\) to that for \((y,x)\). On the
reference curves used here, \(y\) is unramified, and the swap formula
gives a vanishing rule for polynomial moments that rules out the
subleading poles.

For a spectral curve, Eynard--Orantin recursion expresses the
correlation differentials by residues at the simple zeros of the
projection differential \(dx\). Its closed genus-\(g\) invariant,
or vacuum free energy, is a residue of a primitive of \(y\,dx\)
against the one-point differential \cite[Definition~4.3]{EO}.
We use the convention in \eqref{mom-kernel-convention}. The graph
formula of Dunin-Barkowski, Orantin, Shadrin and Spitz \cite{DOSS}
expresses this local recursion for marked correlators in terms of
intersection numbers and Taylor coefficients at the recursion points.
For a degeneration a different grouping proves useful. We expand the
one-point and two-point data around a reference curve, keeping each of
its complete correlators as a vertex. A polynomial at an incident flag
then extracts a moment of that correlator. The question becomes which
moments can survive with sufficiently low deformation order to
contribute a pole.

The \(x\)--\(y\) swap answers the moment question on a reference
curve with \(y(v)=v\). The unramified-\(y\) formula of
Alexandrov, Bychkov, Dunin-Barkowski, Kazarian and Shadrin
\cite[Theorem~7.1]{ABDBKSxy} makes the moments holomorphic in an
auxiliary degeneration parameter. Homogeneity fixes the power of this
parameter and hence restricts the possible moments. The same selection
rule applies to two different problems below. For the formal quintic
one must first realize a prescribed reconstruction by spectral data
with polynomial coefficients. For a toric mirror curve the spectral
data are given, and one must extract the requisite degree bounds from
the geometry of the neck.

\newpage
\subsection{Main results}

Fix a genus \(g\geq2\) and write \(C_g=B_{2g}/(2g(2g-2))\) as in
\eqref{xy-intro-gap}. Let \(\mathscr A=\C\{s-s_0\}\) be the ring of
holomorphic germs in the parameters \(s\) along the discriminant.

We first ask which deformations of a spectral curve preserve the
polar part of its free energy in the exact period \(t\). The moment
selection rule gives a criterion that can be checked order by order
on the normalized second coordinate and the bidifferential.

\begin{theorem}[\(=\) Theorem~\ref{xy-local-gap}, local gap]\label{intro-local-gap}
For \(N\geq2\), take the reference data on the \(v\)-sphere
\[
 X_N(v)=\frac{v^{N-1}}{N-1}+\frac1v,\qquad
 y_0(v)=v,\qquad B_0(v,w)=\frac{\dd v\,\dd w}{(v-w)^2}.
\]
For a formal parameter \(\varepsilon\), let \(F_g\) be the recursion
free energy at \(v^N=1\) for \(x=X_N\),
\(y=\varepsilon^N u\,\widehat y\) and \(B\), where
\(u\in\mathscr A[[\varepsilon]]^\times\). Suppose that
\[
 \begin{alignedat}{3}
  \widehat y&=v+\sum_{r\geq1}\varepsilon^r p_r(v),
  &\qquad p_r&\in v^2\mathscr A[v],
  &\qquad \deg_v p_r&\leq r+1,\\
  B&=B_0+\sum_{r\geq1}\varepsilon^r k_r(v,w)\,\dd v\,\dd w,
  & k_r&\in\mathscr A[v,w],
  & \deg_{v,w} k_r&\leq r-2.
 \end{alignedat}
\]
Each \(k_r\) is symmetric, and \(\deg_{v,w}\) denotes total degree.
The bound for \(r=1\) means \(k_1=0\).
In the exact period \(t=\Res_{v=0}y\,\dd x=-\varepsilon^Nu\),
\[
 F_g-C_gt^{2-2g}\in\mathscr A[[\varepsilon]].
\]
If \(u\) is a holomorphic unit and \(F_g\) is jointly meromorphic
in \((\varepsilon,s)\) at \((0,s_0)\), the remainder is holomorphic
there. If it also descends to \(t\), it belongs to \(\C\{t,s-s_0\}\).
\end{theorem}

To see how the degree bounds enter, remove the scale \(-t\) from
\(y\). Restoring it multiplies the normalized free energy by
\((-t)^{2-2g}\). Theorem~\ref{mom-filtered-graph} and
Corollary~\ref{mom-weighted-gap} show that every correction to the
normalized vacuum is divisible by \(\varepsilon^{N(2g-2)}\), exactly
the power needed to cancel this pole. It remains to evaluate the
undeformed vacuum. Using the swap residue of \cite[Corollary~1.2]{Hock},
Proposition~\ref{gauss-reference-constant} gives \(C_gc^{2-2g}\) for
\(x=P(v)+c/v\) with \(P\) a nonconstant polynomial, \(c\ne0\) and
all finite zeros of \(\dd x\) simple. For \(X_N\) we have \(c=1\),
which gives the coefficient \(C_g\).

For the formal quintic we start with a Givental potential. To apply
Theorem~\ref{intro-local-gap} with \(N=5\), we must realize this
potential by recursion at the five critical points of \(X_5\) and
identify the residue in that theorem with the geometric period.
This last identification fixes the scale to all orders.

\begin{theorem}[\(=\) Theorem~\ref{thm:conifold-gap}, formal quintic]\label{intro-quintic-gap}
Consider the Euler-twisted theory of \(\mathcal O(5)\) on
\(\mathbb P^4\) with the five coordinate weights specialized to the fifth roots of unity as
in \cite{GJR}. Put \(D=1-5^5q\), where \(q\) is the mirror parameter.
Choose the geometric vanishing period \(w_{\mathrm{van}}=D+O(D^2)\)
and a log-free period \(\Pi\) with \(\Pi(0)=1\), and set
\(t=-i\sqrt5\,w_{\mathrm{van}}/\Pi\).
Let \(F_g^c\) be the unmarked Givental potential in this period frame
as specified in Definition~\ref{def:conifold-potential}.

There exist normalized local formal spectral data
\((X_5,\widehat y,B_D)\) at \(v^5=1\) with
\[
 \begin{alignedat}{3}
  \widehat y&=v+\sum_{j\geq1}D^jf_j(v),
  &\qquad f_j&\in v^2\C[v],
  &\qquad \deg_v f_j&\leq5j+1,\\
  B_D&=B_0+\sum_{j\geq1}D^jb_j(v,w)\,\dd v\,\dd w,
  & b_j&\in\C[v,w],
  & \deg_{v,w} b_j&\leq5j-2.
 \end{alignedat}
\]
These expansions use the same polynomial \(f_j\) at all five points
and the same symmetric polynomial \(b_j\) at all pairs.
The recursion free energy \(\mathcal F_g(D)\) of these data satisfies
\[
 F_g^c(t)=(-t)^{2-2g}\mathcal F_g(D)
         =C_gt^{2-2g}+H_g(t),\qquad H_g\in\C\{t\}.
\]
\end{theorem}

The unit row of the calibration determines \(\widehat y\), and all
five rows determine \(B_D\) by Proposition~\ref{ker-polynomial}.
Section~\ref{ker-application} gives the physical curve in the saddle
coordinate.

To apply Theorem~\ref{intro-local-gap}, take \(\varepsilon^5=D\)
and \(u=-t/D\), a holomorphic unit. Since \(D^j=\varepsilon^{5j}\),
the two expansions have \(p_{5j}=f_j\) and \(k_{5j}=b_j\), with
all other positive orders zero. Corollary~\ref{mom-weighted-gap}
gives \(\mathcal F_g(D)-C_g\in D^{2g-2}\C[[D]]\), so only the
reference pole survives rescaling. Local stationary phase gives
meromorphicity at fixed genus and hence convergence of the formal remainder.
To transfer the gap to the compact
quintic, it would suffice to compare the two potentials modulo
holomorphic germs in the same period frame.

Guo, Janda and Ruan \cite[Remark~1.6]{GJR} proposed an approach to
the compact-quintic conifold gap through the formal quintic, as
described in \cite[Remark~1.9]{CGYZ}. A companion note
\cite{FQTransfer} (AI-audited without human verification) argues
that, in the cyclic conifold frame used here, the compact-quintic and
numerical formal-quintic free energies differ by a holomorphic germ
for every \(g\geq2\). Together with this comparison,
Theorem~\ref{thm:conifold-gap} gives the gap for the compact-quintic
potential in this frame. Chang, Guo, You and Zhang proved the
compact-quintic gap by a mixed-spin \(p\)-field construction using
the cone-vertex theory \cite[Theorem~2]{CGYZ}.

In our second application the mirror curve itself supplies the
spectral data. After rescaling near a toric node, the two recursion points
on the neck give the \(N=2\) model \(X_2(v)=v+1/v\). The
bidifferential couples this pair to the remaining regular points.
Theorem~\ref{xy-regular-extension} shows that these couplings preserve
the gap under the corresponding degree bounds. Its estimate still
allows a contribution of order zero. Which recursion points determine
the constant term of the holomorphic remainder?

\begin{theorem}[\(=\) Theorem~\ref{xy-toric-gap}, a single toric node]\label{intro-toric-gap}
Consider a family of compactified mirror curves of a smooth toric
Calabi--Yau threefold with a single ordinary node in the dense torus,
smoothed transversely under the geometric hypotheses of
Theorem~\ref{xy-toric-gap}. Fix a good integer framing \(f\) and a
conifold-adapted \(A\)-polarization. Let \(F_g^c\) be the geometric
recursion free energy for \(x_f=\log X+f\log Y\), \(y=\log Y\) and
the \(A\)-normalized fundamental bidifferential, where \(X,Y\) are
the torus coordinates. For the oriented vanishing cycle \(\gamma\)
of \eqref{eq:xy-toric-period}, put
\[
 t=\frac{1}{2\pi i}\int_\gamma y\,\dd x_f .
\]
Then \((t,s)\) are local holomorphic coordinates, and
\[
 F_g^c(t,s)=C_gt^{2-2g}+H_g(t,s),\qquad
 H_g\in\C\{t,s-s_0\},\qquad H_g(0,s)=F_g^{\mathrm{reg}}(0,s).
\]
Here \(F_g^{\mathrm{reg}}(0,s)\) is the vacuum of the remaining
recursion points after the two neck points are omitted, with their
full limiting bidifferential. It is zero if no points remain.
The result holds for separating and nonseparating nodes.
\end{theorem}

Chen, Chen, Fang and Zong prove the toric gap in this polarization
\cite[Theorem~5.1 and Corollary~5.2]{CCFZ}. We use their normal form,
plumbing estimates and descent. For the boundary value,
the strict Gaussian moment bound of Lemma~\ref{mom-gaussian-selection}
gives two extra powers of the parameter on the square-root cover
for each neck vertex in a graph with a deformation insertion. Thus, after subtraction
of the reference pole, only the regular vacuum contributes at \(t=0\)
(Corollary~\ref{mom-gaussian-boundary}).

\subsection{Overview of the paper}

Section~\ref{sec:local} compares the weights of nonzero reference
moments with the orders of graph insertions and computes the reference
vacuum. The estimate also allows couplings to regular recursion points.

Section~\ref{sec:quintic} realizes the specified formal-quintic
potential on the five-branch reference curve in the exact period
frame. Local stationary phase at its saddles gives the pole bound at
each loop order needed to pass from the formal gap to an analytic one.

Section~\ref{sec:toric} verifies the local hypotheses on a plumbed
mirror curve. The strict Gaussian moment bound on its neck determines
the regular boundary value.

\subsection{Use of artificial intelligence}

This work involved extensive, multi-round interaction with generative AI.
Codex and Claude assisted with the writing. The authors verified the
mathematical arguments and the final text.

\subsection*{Acknowledgements}

Bohan Fang is partially supported by NSFC grant 12125101, the National
Key R\&D Program of China (2023YFA1009803), and NSFC grant 11890661.
Zhengyu Zong is partially supported by NSFC grant 11701315 and by
grant 1252008 from the Natural Science Foundation of Beijing, China.

\section{The local gap mechanism}
\label{sec:local}

\subsection{A local gap theorem}
\label{xy-local-section}

The pole in the local gap has two features with different origins.
Its coefficient is the free energy of a rational reference datum.
Its isolation from the other negative powers comes from restrictions
on the moments of every stable reference correlator. We will first
derive these restrictions from the $x$--$y$ swap
(Lemma~\ref{mom-vanishing}). Expanding the deformed vacuum about the
reference datum then makes each of its nonconstant terms a graph of
those moments (Lemma~\ref{mom-relative}). The degrees of the
deformations bound the moment weights from above, while the selection
rule bounds the same weights from below. Theorem~\ref{mom-filtered-graph}
compares the bounds, and Corollary~\ref{mom-weighted-gap} applies the
comparison to our polynomial data. The separate evaluation of the
reference vacuum in Proposition~\ref{gauss-reference-constant} fixes
the surviving polar coefficient.

A local spectral datum here specifies functions $x,y$ on neighborhoods
of the chosen simple zeros of $dx$, and a symmetric bidifferential
$B$ on pairs of such neighborhoods with the usual double pole on
the diagonal. At a recursion point $a$ there is a local involution
$\sigma_a$ exchanging the two sheets of $x$. Recursion uses the germ
of $y$ at $a$, including its nonzero linear coefficient in a square-root
coordinate. Evaluated on the full collection of neighborhoods, it gives
the stable $n$-forms $\omega_{h,n}$ for $n\geq1$ and $2h-2+n>0$.
We call the collection whose one-form $y\,dx$ acquires the vanishing
scale the distinguished block. A block with regular local data can
later be coupled to it.

Fix an integer $N\geq2$. The reference datum on $\mathbb P^1$ with
coordinate $v$ is
\begin{equation}\label{mom-reference}
 x_0(v)=X_N(v):=\frac{v^{N-1}}{N-1}+\frac1v,
 \qquad y_0(v)=v,
 \qquad B_0(v,w)=\frac{dv\,dw}{(v-w)^2}.
\end{equation}
The recursion points are the $N$ simple zeros $v^N=1$ of $dx_0$.
We use the recursion kernel $K_a$ below. For $g\geq2$ its vacuum,
or free energy $F_g$, is the scalar obtained by closing the one-output
correlator $\omega_{g,1}$ by the indicated residue.
\begin{equation}\label{mom-kernel-convention}
 K_a(p,q)=\frac{\frac12\int_{\sigma_a(q)}^q B(p,\cdot)}
 {(y(q)-y(\sigma_a(q)))\,dx(q)},\qquad
 F_g=\frac1{2-2g}\sum_a\Res_{p=a}\Phi_a(p)\omega_{g,1}(p),
 \quad d\Phi_a=y\,dx .
\end{equation}
Here $\Phi_a$ is a local primitive on the disk at $a$ and the sum is
over the specified zeros of $dx$. A superscript $0$ on a correlator
denotes evaluation at the reference datum \eqref{mom-reference}.

Write $\varepsilon$ for the formal deformation parameter and
$s$ for the remaining, or spectator, parameters with base point $s_0$.
The coefficient ring $\mathscr A=\mathbb C\{s-s_0\}$ consists of
holomorphic germs, with $\mathscr A=\C$ in the absence of spectators.
In $\mathscr A[[\varepsilon]]$ we take coefficients in this ring at
each order of $\varepsilon$. A series is a unit if its constant
coefficient is nonzero at $s_0$.

\begin{theorem}[Local gap]\label{xy-local-gap}
Suppose the distinguished local data admit the presentation
\begin{equation}\label{xy-gap-data}
 x=X_N,\qquad y=\lambda\widehat y,\qquad
 \lambda=\varepsilon^N u,\quad u\in\mathscr A[[\varepsilon]]^\times,
\end{equation}
where
\begin{align}
 \widehat y&=v+\sum_{r\geq1}\varepsilon^r f_r(v),
 &f_r\in v^2\mathscr A[v],\quad \deg f_r\leq r+1,
 \label{xy-gap-unit}\\
 B&=B_0+\sum_{r\geq1}\varepsilon^r b_r(v,w)\,dv\,dw,
 &b_r(v,w)=b_r(w,v),\quad\deg b_r\leq r-2.
 \label{xy-gap-edge}
\end{align}
The last degree is total degree; a negative degree bound means zero.
Define the exact local period by
\begin{equation}\label{xy-gap-period}
 t=\Res_{v=0}y\,dx=-\lambda.
\end{equation}
For every $g\geq2$,
\begin{equation}\label{xy-gap-conclusion}
 F_g-C_gt^{2-2g}\in\mathscr A[[\varepsilon]],
 \qquad C_g=\frac{B_{2g}}{2g(2g-2)}.
\end{equation}
Here $z/(e^z-1)=\sum_{j\geq0}B_jz^j/j!$.

For the analytic conclusion assume, in addition, that $u$ is a
holomorphic unit in $(\varepsilon,s)$ and that the physical $F_g$ is
meromorphic at $\varepsilon=0$, jointly with the spectators.  Then
the remainder in \eqref{xy-gap-conclusion} is holomorphic.  If it
descends to the exact parameter $t$, then
\begin{equation}\label{xy-gap-analytic}
 F_g(t,s)=C_gt^{2-2g}+H_g(t,s),
 \qquad H_g\in\mathbb C\{t,s-s_0\}.
\end{equation}
\end{theorem}

To compare the orders in this result, distinguish the reference,
normalized and physically scaled free energies
\[
 F_g^{\mathrm{ref}}:=F_g(X_N,v,B_0),\qquad
 \widehat F_g:=F_g(X_N,\widehat y,B),\qquad
 F_g:=F_g(X_N,\lambda\widehat y,B).
\]
Homogeneity of recursion and of the closure gives
\[
 F_g=\lambda^{2-2g}\widehat F_g,\qquad
 \widehat F_g(0,s)=F_g^{\mathrm{ref}}.
\]
Extracting $\lambda$ leaves the normalized datum to which
Lemma~\ref{mom-relative} applies, with $y_0+f=\widehat y$.
Theorem~\ref{mom-filtered-graph} restores this scale at each vertex
and source. Its exact value, including the unit $u$, can be read
from a single residue, since
\[
 v\,dX_N=(v^{N-1}-v^{-1})\,dv,\qquad
 \Res_0 v\,dX_N=-1,\qquad f_r\,dX_N\in\mathscr A[v]\,dv.
\]
Consequently $\Res_0\widehat y\,dX_N=-1$ and $t=-\lambda$.

The residue closure \eqref{mom-kernel-convention} fixes the
genus-dependent constant of the unmarked local graph potential.
The variation formulas below then determine the corrections to this
reference value.

The same scale can be distributed between $x$ and $y$. The data
$x=A\varepsilon^{N-1}X_N$ and
$y=C\varepsilon\widehat y$ have exactly the same kernel and initial
one-form as \eqref{xy-gap-data} with
$\lambda=AC\varepsilon^N$.  Thus the theorem applies in that
presentation as well.

\subsubsection{Polynomial moments from the swap}

For $a\geq0$ set $e_a(v)=v^a\,dv$ and
\begin{equation}\label{mom-functional}
 \mathcal C_a\omega=-\Res_{v=\infty}
 \frac{v^{a+1}}{a+1}\omega(v).
\end{equation}
If $\omega=(\sum_j d_jv^j)\,dv$ is expanded at infinity, then
$\mathcal C_a\omega=d_{-a-2}/(a+1)$. We give the moment weight
$a+1$, the scaling degree of its primitive $v^{a+1}/(a+1)$.
This choice makes the following two contractions immediate.
Indeed, expanding the Cauchy kernel for $|w|>|v|$ gives
\[
 B_0(v,w)=\sum_{j\geq0}(j+1)v^jw^{-j-2}\,dv\,dw,
 \qquad \mathcal C_a^{(w)}B_0(v,w)=v^a\,dv=e_a(v).
\]
Also $v^{a+1}e_b(v)/(a+1)$ is a polynomial differential, so
$\mathcal C_a e_b=0$ for all $a,b\geq0$.
For $\Omega=\sum_a c_ae_a$ polynomial, write
$\mathcal C_\Omega=\sum_a c_a\mathcal C_a$.

\begin{lemma}\label{mom-vanishing}
Let $h\geq0$ and $n\geq1$ be integers with $\chi=2h-2+n>0$.
For nonnegative integers $a_1,\ldots,a_n$ let $W=\sum_i(a_i+1)$
be the sum of the moment weights. Then
\begin{equation}\label{mom-vanishing-equation}
 \mathcal C_{a_1}\cdots\mathcal C_{a_n}\omega^0_{h,n}\ne0
 \quad\Longrightarrow\quad
 W-N\chi\in N\mathbb Z_{\geq0}.
\end{equation}
\end{lemma}

\begin{proof}
Introduce the auxiliary family
$x_\rho(w)=w^{N-1}/(N-1)+\rho/w$ with $y_\rho=w$ and the Cauchy
bidifferential, and denote its stable correlators by
$\omega^{(\rho)}_{h,n}$ for $\rho\ne0$. For fixed $(h,n)$ and
$\mathbf a=(a_1,\ldots,a_n)$, put
\[
 M_{h,n;\mathbf a}(\rho)
 :=\prod_{i=1}^n\mathcal C_{a_i}^{(w_i)}
       \omega^{(\rho)}_{h,n}(w_1,\ldots,w_n).
\]
The reference moment is $M_{h,n;\mathbf a}(1)$.
Scaling $w$ will express the entire function on a punctured sector
as this reference value times $\rho^{-\chi+W/N}$. To restrict
the exponent, we first show that the function extends as a
single-valued holomorphic germ at $\rho=0$. The swap formula gives
this extension on fixed integration contours.
For $\rho\ne0$, the zeros of $dx_\rho$ are simple
and $dy_\rho$ has no zeros, so the unramified-$y$ formula of
\cite[Theorem~7.1, (7.6)--(7.9)]{ABDBKSxy} applies.

Let $\hbar$ and $u_1,\ldots,u_n$ be formal coefficient variables.
For a differential $\eta$ in the $i$th variable define $D_{x_i}$, and
the even scalar series $\mathcal S$, by
\[
 \mathcal S(z)=\frac{e^{z/2}-e^{-z/2}}z,
 \qquad D_{x_i}\eta=d_i\left(\frac{\eta}{dx_\rho(w_i)}\right).
\]
In our convention the formula expresses $(-1)^n\omega^{(\rho)}_{h,n}$
as
\begin{equation}\label{mom-xy-formula}
 [\hbar^{2h}]\sum_{r_1,\ldots,r_n\geq0}
 \prod_{i=1}^n D_{x_i}^{r_i}[u_i^{r_i}]
 \sum_\Gamma\hbar^{2b_1(\Gamma)}
 \prod_{i\in V(\Gamma)}W_i
 \prod_{\{i,j\}\in E(\Gamma)}W_{ij},
\end{equation}
where $\Gamma$ runs over connected simple graphs on the labelled
vertices and
\[
 W_i=-\frac{dw_i}{u_i}
 \exp\left[-u_i\bigl(\mathcal S(\hbar u_i\partial_{w_i})-1\bigr)
 x_\rho(w_i)\right],\qquad
 W_{ij}=\frac{u_i u_j}
 {(w_i-w_j)^2-\hbar^2(u_i+u_j)^2/4}.
\]
Here $b_1(\Gamma)=|E(\Gamma)|-|V(\Gamma)|+1$ is the number of
independent cycles. The sign of the kernel in
\cite[Theorem~7.1]{ABDBKSxy} gives the factor
$(-1)^{2h-2+n}=(-1)^n$ on converting to \eqref{mom-kernel-convention}.
At fixed $(h,n)$ there are finitely many simple
graphs.  An exponential factor of $\hbar$-degree $2j$ has
$u_i$-degree $2j+1$ with $j\geq1$, and the term of degree
$2j$ in the edge weight $W_{ij}$ has total auxiliary degree $2j+2$,
with $j\geq0$.  After the prefactor $\hbar^{2b_1(\Gamma)}$,
the available $\hbar$-degree is bounded by $2h$.
This bounds the number and the indices of exponential factors
and the orders in all edge denominators.  The vertex prefactors
$u_i^{-1}$ have fixed degrees for a fixed graph.
If $L$ exponential factors have total half
$\hbar$-degree $K$, and the edge corrections have total half
degree $J$, then $K+J=h-b_1(\Gamma)$ and $L\leq K$.
Their total auxiliary degree is
$2|E|-n+2K+L+2J=2h+n-2+L\leq3h+n-2$.
Thus only $\sum_i r_i\leq3h+n-2$ can contribute.

Choose distinct fixed positive radii $R_i$ for the moment contours
$|w_i|=R_i$.  For $\rho\ne0$ sufficiently small, the complete
stable correlator has poles in each variable only at
$w_i^N=\rho$, and has no diagonal poles.  Thus these contours,
enclosing all those poles, compute its infinity moments by the
global residue theorem.  We may then substitute the finite
coefficient of \eqref{mom-xy-formula} on this fixed contour product.
Individual graph terms may have diagonal poles; they are integrated
on these same distinct circles, without identifying their separate
integrals with simultaneous infinity residues.
The only $\rho$-dependent denominators in this finite
expression are powers of
\[
 x_\rho'(w_i)=w_i^{-2}(w_i^N-\rho).
\]
They are nonzero on the contours for
$|\rho|<\min_i R_i^N$.  The denominators $w_i-w_j$ are also
nonzero there.  Thus the contour integrands are jointly
holomorphic in $\rho$, uniformly on the compact contour product,
which proves holomorphicity of their integrals.  Equivalently,
\[
 \frac1{x_\rho'(w)}=w^{2-N}
 \sum_{k\geq0}\rho^kw^{-Nk}
\]
converges uniformly on each chosen contour.

\emph{Homogeneity.}
On a sector with a chosen $N$th root, $w=\rho^{1/N}v$ gives
$x_\rho=\rho^{(N-1)/N}x_0$, $y_\rho=\rho^{1/N}y_0$.
The $N$ critical points $w^N=\rho$ approach the origin together,
while their rescaled positions $v^N=1$ stay distinct.
The initial one-form scales by $\rho$, whereas each moment
primitive scales by $\rho^{(a_i+1)/N}$.  Homogeneity of recursion
therefore gives
\[
 \mathcal C_{a_1}\cdots\mathcal C_{a_n}\omega^{(\rho)}_{h,n}
 =\rho^{2-2h-n+\sum_i(a_i+1)/N}
 \mathcal C_{a_1}\cdots\mathcal C_{a_n}\omega^0_{h,n}.
\]
With $\chi=2h-2+n$ the last identity reads
$M_{h,n;\mathbf a}(\rho)=\rho^{-\chi+W/N}M_{h,n;\mathbf a}(1)$.
If $M_{h,n;\mathbf a}(1)\ne0$, single-valuedness around zero makes
the exponent integral, and holomorphy there makes it nonnegative.
This yields both the congruence and the inequality in
\eqref{mom-vanishing-equation}.
\end{proof}

\subsubsection{Relative expansion, including the vacuum}

The auxiliary parameter $\rho$ has served to determine the moments
of the fixed reference theory at $\rho=1$. In applying
Theorem~\ref{xy-local-gap}, one works with perturbations of those
fixed data, using their polynomial degree bounds and their exact
one-form scale.
For this purpose we first recall how local recursion represents an
individual correlator, including the coefficients used when closing
an output.
At a simple recursion point $a_i$, choose the local coordinate
$x=x(a_i)+z_i^2$ and write
\[
 y=\sum_{m\geq0}h_m^iz_i^m,\quad h_1^i\ne0,\qquad
 B^{ij}(z,z')=\delta_{ij}\frac{dz\,dz'}{(z-z')^2}
       +\sum_{m,n\geq0}b_{mn}^{ij}z^m(z')^n\,dz\,dz'.
\]
In this convention \cite[Section~3, Theorem~3.7]{DOSS} expresses
the stable correlators of the chosen spectral datum as sums of local
intersection numbers weighted by the displayed Taylor coefficients.
Each vertex $v$ carries a genus $h_v\geq0$ and a label $i_v$ for its
recursion point.
An internal edge pairs two incident half-edges, including two
distinct half-edges when it is a self-loop.  Unpaired flags are
leaves: ordinary leaves retain the labelled output points, while
dilaton leaves encode higher odd coefficients of $y$.
Each flag has a nonnegative descendant degree $d_f$; for a dilaton
leaf the degree is at least two.  If $n_v$ counts all incident
flags at this local graph level, stability and connected genus mean
\[
 2h_v-2+n_v>0,\qquad g=\sum_vh_v+b_1(\Gamma).
\]
Here $g$ is the recursion genus. The decorated graphs have the
combinatorics of the boundary strata of moduli spaces of marked
curves. The degree $d_f$ belongs to a cotangent class on such a
space, whereas $a+1$ in \eqref{mom-functional} measures a polynomial
moment on the reference curve.

Here $\overline{\mathcal M}_{h,n}$ is the moduli space of stable
marked curves and $\psi_i=c_1(L_i)$, where $L_i$ is the cotangent
line bundle at the $i$th marking.  In the stable range
$2h-2+n>0$ its complex dimension gives
\[
 \int_{\overline{\mathcal M}_{h,n}}\prod_{i=1}^n\psi_i^{d_i}=0
 \quad\text{unless}\quad \sum_{i=1}^n d_i=3h-3+n.
\]
We also use the descendant dilaton equation
\[
 \int_{\overline{\mathcal M}_{h,n+1}}
 \psi_{n+1}\prod_{i=1}^n\psi_i^{d_i}
 =(2h-2+n)\int_{\overline{\mathcal M}_{h,n}}
                      \prod_{i=1}^n\psi_i^{d_i}.
\]
Each $\psi$ is the cotangent class on the moduli space occurring
in its integral, and the target $(h,n)$ is stable. Thus every flag
at a $(0,3)$ vertex has descendant degree zero. The dilaton equation
will provide the multiplicity of a vertex when an output is closed.

For a vertex of type $(h,n)$ and label $i$, multiply its intersection
number by the first factor below. The second factor is the weight
of an auxiliary dilaton leaf of degree $d$.
\[
 (-2h_1^i)^{2-2h-n},\qquad
 \check h_d^i=2(2d-1)!!h_{2d-1}^i\quad(d\geq2).
\]
An internal edge of endpoint degrees $p,q$ and labels $i,j$ has
weight $b_{2p,2q}^{ij}(2p-1)!!(2q-1)!!$. An ordinary leaf keeps
its output variable $p$ and contributes the differential
\begin{equation}\label{mom-ordinary-leaf}
 d\xi_d^i(p)=(2d-1)!!\Res_{q=a_i}
            \frac{B(q,p)}{z_i(q)^{2d+1}},\qquad (-1)!!=1.
\end{equation}
Our $b_{mn}^{ij}$ is the coefficient $B_{m,n}^{i,j}$ of
\cite[(3-28)--(3-31)]{DOSS}.
The dilaton leaves enter this formula for ordinary outputs as well
as its vacuum closure.

In this language the formula has the schematic form
\[
 \omega_{g,n}=\sum_\Gamma\frac{1}{|\operatorname{Aut}\Gamma|}
  \prod_v V_v\prod_e E_e
  \prod_{\ell\in L_{\mathrm{ord}}}L_\ell
  \prod_{\ell\in L_{\mathrm{dil}}}T_\ell .
\]
Here $V_v$, $E_e$, $L_\ell$ and $T_\ell$ are respectively the vertex,
edge, ordinary-leaf and dilaton-leaf factors just described.
The sum includes the genus, point and degree decorations.
Grouping \cite[(3-28)]{DOSS} by decorated graphs gives the symmetry
weights in its Givental convention \cite[(2-26)]{DOSS}, with
automorphisms preserving the decorations and labelled outputs.

For marked correlators the ordinary leaves retain the external
variables. To determine the genus-dependent constant in the vacuum,
we close a single such leaf with the primitive of the actual
one-form $y\,dx$.

\begin{lemma}\label{lem:vacuum-closing}
For regular local spectral data and $g\geq2$, the residue closure
\eqref{mom-kernel-convention} equals the connected graph sum with
the local vertex, edge and dilaton weights above and no ordinary
leaves. When these data agree with a unital Givental reconstruction
in the DOSS convention, this sum is its unmarked potential.
\end{lemma}

\begin{proof}
At a recursion point $a_i$, take the local primitive $\Phi_i$
of $y\,dx$ that vanishes there. From $x=x(a_i)+z_i^2$ and
the Cauchy term of $B$ in \eqref{mom-ordinary-leaf} we get
\begin{equation}\label{eq:closing-local-data}
 \Phi_i=\sum_{j\geq0}\frac{2h_j^i}{j+2}z_i^{j+2},
 \qquad d\xi_d^i=\frac{(2d+1)!!\,dz_i}{z_i^{2d+2}}
       +\text{a form holomorphic at the recursion points}.
\end{equation}
The displayed pole is supported at $a_i$. The holomorphic part
has zero closing residue. The residue of the polar part vanishes
for $d=0$, and for $d\geq1$ it equals
\begin{equation}\label{eq:closing-residue}
 \Res_{p=a_i}\Phi_i(p)\,d\xi_d^i(p)=2(2d-1)!!\,h_{2d-1}^i .
\end{equation}
For $d\geq2$ this is the weight of the corresponding dilaton leaf.
For $d=1$, the residue $2h_1^i$ times the extra vertex factor
$(-2h_1^i)^{-1}$ gives $-1$. The dilaton equation then multiplies
the unmarked vertex by $2-2h_v-n_v$, where $n_v$ counts its
half-edges and existing dilaton leaves.

Removing a degree-one leaf could destabilize a genus-zero trivalent
vertex, on which the positive $\psi$-power vanishes, or a genus-one
vertex with this leaf as its sole flag. The latter would be the
entire connected genus-one graph. Thus the surviving contributions
come from marking a dilaton leaf or a vertex of a stable unmarked
graph. For any fixed decorated graph $\Gamma$ with a finite set
$\mathcal M_\Gamma$ of eligible markings, orbit--stabilizer gives
\[
 \sum_{[m]\in\mathcal M_\Gamma/\operatorname{Aut}\Gamma}
     \frac{1}{|\operatorname{Aut}(\Gamma,m)|}
 =\frac{|\mathcal M_\Gamma|}{|\operatorname{Aut}\Gamma|}.
\]
For vertex markings apply this identity at each fixed vertex type,
on which the multiplier is constant. For a graph with $k$ dilaton
leaves, the two kinds of marking therefore contribute the multiplier
\begin{equation}\label{eq:closing-multiplier}
 k+\sum_v(2-2h_v-n_v)=2-2g,
\end{equation}
since $\sum_v n_v=2|E|+k$ and $g=\sum_v h_v+|E|-|V|+1$.
The denominator in \eqref{mom-kernel-convention} cancels this
factor with the unmarked automorphism weight intact.
\end{proof}

Varying the spectral datum gives a second graph expansion. Its
vertices are polynomial moments of the \emph{complete} reference
correlators $\omega^0_{h,n}$, so each already includes the local
intersection-number sum. A variation of $y$ inserts a source leaf
contracted by $\mathcal C_\Omega$, and a variation of $B$ joins two
flags by the perturbation $\Delta B$. These are the relative
graphs in the next lemma. The connected simple graphs in the swap
formula \eqref{mom-xy-formula} played an earlier role, with one
vertex for each labelled output variable used to compute the
reference moments.

\begin{lemma}\label{mom-relative}
Let $\Omega=f\,dx_0$ be polynomial, with $f$ holomorphic at the
recursion points, and let
\[
 y=y_0+f,\qquad
 B=B_0+\sum_{a,b\geq0}\kappa_{ab}e_a\otimes e_b,
 \qquad\kappa_{ab}=\kappa_{ba}.
\]
Assume $f$ and $\kappa$ have positive order in a formal ideal and
that each coefficient has finite support. For $g\geq2$, the deformed
vacuum is $F_g(y_0,B_0)$ plus a sum over connected graphs of genus
$g$ with at least one perturbation edge or source leaf. At a vertex
$v$ let $r_v$ count the incident relative half-edges and $k_v$ the
source leaves. Set $n_v=r_v+k_v$ and require
\[
                         2h_v-2+r_v>0.
\]
The vertex carries the complete reference correlator
$\omega^0_{h_v,n_v}$. Each source leaf acts by $\mathcal C_\Omega$,
and each relative edge by $\sum_{a,b}\kappa_{ab}\mathcal C_a\otimes
\mathcal C_b$. Each decorated graph has weight
$1/|\operatorname{Aut}\Gamma|$ before the indicated contractions.
\end{lemma}

The isolated reference vertex $(g,0)$ satisfies the same stability
condition for $g\geq2$ and supplies the term separated above.
In intermediate graphs with ordinary outputs those outputs also
count toward $r_v$. Dilaton leaves belong to the internal DOSS
expansion of the complete reference correlator.
Each contracted flag on
the distinguished block carries a moment index $a_f$ of weight
$a_f+1$. At a regular point the corresponding operation will be a
local contour functional (Section~\ref{xy-regular-section}).

For example, in a complete coefficient algebra with deformation
ideal $\mathfrak m$, the condition of positive order means that
$f$ and the coefficients $\kappa_{ab}$ belong to $\mathfrak m$.
At a specified formal coefficient, finite support bounds the number
of polynomial modes. Here the completion is $\varepsilon$-adic,
with ideal $(\varepsilon)$ and coefficients in $\mathscr A$.
At first order in $\mathfrak m$ this expansion reads
\[
\begin{aligned}
 F_g(y,B)-F_g^{\mathrm{ref}}
 ={}&\mathcal C_\Omega\omega^0_{g,1}\\
 &+\frac12\sum_{a,b}\kappa_{ab}
  \left(\mathcal C_a\mathcal C_b\omega^0_{g-1,2}
       +\sum_{h=1}^{g-1}
       (\mathcal C_a\omega^0_{h,1})
       (\mathcal C_b\omega^0_{g-h,1})\right)
       +O(\mathfrak m^2).
\end{aligned}
\]
The three terms are respectively one source leaf, one self-loop,
and an edge joining two stable vertices.

\begin{proof}
We first record the source expansion at $B=B_0$. It will be applied
at the stable vertices obtained by expanding in $B$ at fixed
$y=y_0+f$. For a fixed-$x$ variation $\delta y=f$,
\begin{equation}\label{mom-y-variation}
 \delta\omega_{h,n}
 =\sum_a\Res_{p=a}\Phi_\Omega(p)\omega_{h,n+1}(p,\cdot)
 =\mathcal C_\Omega\omega_{h,n+1},
 \qquad d\Phi_\Omega=\Omega.
\end{equation}
For positive outputs this is the variation of a stable correlator.
For $n=0$ and $h\geq2$ we read the left-hand side as $\delta F_h$.
To obtain its coefficient, we apply the same local residue to the
graph sum before forgetting the marked output.

In the coordinate $x=x(a)+z^2$ the variation primitive is
$\Phi_\Omega=\sum_{j\geq0}2\delta h_jz^{j+2}/(j+2)$, up to a
constant irrelevant to the residue.  It is distinct from the
closing primitive $\Phi=\int y\,dx$.  The local conventions just
recalled give
\[
 \Res_{z=0}\Phi_\Omega\frac{(2d+1)!!\,dz}{z^{2d+2}}
 =\begin{cases}
 0,&d=0,\\
 2(2d-1)!!\,\delta h_{2d-1},&d\geq1.
 \end{cases}
\]
For $d\geq2$ these terms differentiate the dilaton-leaf weights.
For $d=1$, the extra factor $(-2h_1)^{-1}$ and the residue
$2\delta h_1$ give $-\delta h_1/h_1$; the dilaton equation
multiplies this by $2h_v-2+n_v$.  This is the logarithmic
derivative of $(-2h_1)^{2-2h_v-n_v}$.  The edge and output
coefficients depend on the fixed $x,B_0$ and do not vary here.

For the vacuum, Lemma~\ref{lem:vacuum-closing} identifies the
unmarked graph sum with the prescribed residue closure. Its
derivative in the direction $f$ therefore has exactly the vertex
and dilaton-leaf contributions computed with $\Phi_\Omega$ above.

Stable correlators for $B_0$ have poles only at the recursion
points.  Since $\Phi_\Omega$ is polynomial, the global residue
theorem gives the second equality in \eqref{mom-y-variation}.
For the independent formal parameter $\tau$, set
$y_\tau=y_0+\tau f$.  The functional $\mathcal C_\Omega$ stays
constant along this family, and repeated differentiation gives
\[
 \left.\partial_\tau^k\omega_{h,n}(y_\tau,B_0)\right|_{\tau=0}
       =\mathcal C_\Omega^k\omega^0_{h,n+k}.
\]
Taylor expansion, with its factor $1/k!$, therefore gives
\begin{equation}\label{mom-y-taylor}
 \omega_{h,n}(y_0+f,B_0)
 =\sum_{k\geq0}\frac1{k!}\mathcal C_\Omega^k
 \omega^0_{h,n+k},
\end{equation}
with the analogous vacuum formula for $h\geq2$, whose $k=0$
term is $F_h^{\mathrm{ref}}$.  Substitution of $\tau=1$ is
legitimate in the original deformation ideal because each source
insertion has positive order.

With $y=y_0+f$ fixed, use the bidifferential variation formula
\cite[Proposition~4.18, (92)]{ABDBKSblob}.  Its hypothesis is
that $\delta B$ is symmetric and holomorphic near the recursion
points in both variables.  Besides cutting an internal edge,
the formula contains terms changing an ordinary output leg.
For $\delta B=\sum\delta\kappa_{ab}e_a\otimes e_b$, each such
term has the form
\[
 \Delta_{\mathrm{out}}\omega(\ldots,p_i,\ldots)
       =\sum_b e_b(p_i)\,T_b(\ldots).
\]
Applying $\mathcal C_{a_i}$ to the changed output kills this term
because $\mathcal C_{a_i}e_b=0$. The internal-edge variation
survives, yielding the following equation for moments.

Write $M_{h,I}=\prod_{i\in I}\mathcal C_{a_i}
\omega_{h,|I|}$, and use extra subscripts for additional moments.
After taking moments, the variation formula becomes
\begin{equation}\label{mom-B-variation}
 \delta M_{g,I}=\frac12\sum_{a,b}\delta\kappa_{ab}
 \left(M_{g-1,I,a,b}
 +\sum_{\substack{h+h'=g,\ J\sqcup J'=I\\
 2h-1+|J|>0,\ 2h'-1+|J'|>0}}
 M_{h,J,a}M_{h',J',b}\right).
\end{equation}
The local contractions equal $\mathcal C_a$: in any external
variable the correlators have poles only at the recursion points
and possibly a polynomial part at infinity, whose polynomial
moments vanish.  Moreover,
\[
 \mathcal C_a^{(w)}B(v,w)
   =e_a(v)+\sum_{i,j}\kappa_{ij}e_i(v)\mathcal C_a e_j
   =e_a(v).
\]
These pole properties and the global residue theorem justify
using the same local residue functional and infinity moment
throughout the bidifferential deformation.

For $I=\varnothing$, $g\geq2$, formula
\eqref{mom-B-variation} also holds with $M_{g,\varnothing}=F_g$.
The cited formula is a positive-output formula; its vacuum
extension here follows from differentiating the closed local
graphs, or from closing the positive-output variation.
In the latter argument the output-leg corrections are holomorphic
at the recursion points, as is the local closing primitive, so
their closing residues vanish.  The connected cut term closes
with factor $2-2(g-1)-2=2-2g$, and the two disconnected factors
close with sum $(1-2h)+(1-2h')=2-2g$.
These factors cancel the denominator in
\eqref{mom-kernel-convention}.

For $B_\tau=B_0+\tau\Delta B$, Taylor expansion in $\tau$ iterates
\eqref{mom-B-variation} with $y$ fixed. A nonseparating cut replaces
$(h,r)$ by $(h-1,r+2)$ and preserves $2h-2+r$. A separating cut
produces two stable factors by the two inequalities in the sum.
Starting from $(g,0)$, every resulting vertex at $B_0$ is therefore
stable before source insertion. The unstable initial data give no additional vertices along this
deformation. Indeed, with $y=y_0+f$ fixed,
\[
 \mathcal C_a\mathcal C_b B_\tau=\mathcal C_a e_b=0,\qquad
 \mathcal C_a(y\,dx_0)
 =\mathcal C_a(y_0\,dx_0)+\mathcal C_a\Omega=0.
\]
The reference one-point moment vanishes, and the polynomial
differential $\Omega=f\,dx_0$ has zero moment as well.

At each such vertex, substitute \eqref{mom-y-taylor} for the
correlator with $y=y_0+f$. The term with $k$ sources is
$\mathcal C_\Omega^k\omega^0_{h,r+k}/k!$, with the separate
isolated vacuum at $r=k=0$. Thus the two Taylor series give the
complete deformed vacuum on the stated graph domain. The factor
$1/2$ forgets the orientation of each new edge. The Taylor
factorials remove the ordering of edge insertions and of source
leaves at each vertex. Grouping identical decorations yields the
inverse automorphism weight by orbit--stabilizer.

Explicitly, if $\Omega=\sum_a c_ae_a$, a decorated relative
vacuum graph has weight
\[
 \frac{1}{|\operatorname{Aut}\Gamma|}
 \prod_v\left(\prod_{f\text{ at }v}\mathcal C_{a_f}
                    \omega^0_{h_v,n_v}\right)
 \prod_{\ell\text{ source}}c_{a_\ell}
 \prod_{e=(f,f')}\kappa_{a_fa_{f'}} .
\]
Here the sum is over the graphs in the lemma and their moment
indices.  Each source or edge has positive order, so fixing
a formal coefficient bounds their number.  Stability bounds
the remaining vertices at fixed genus, and finite discrete
support bounds the mode sums. This proves coefficientwise finiteness.
\end{proof}

\subsubsection{One filtered estimate for the local and regular blocks}

We now compare the weight at each vertex with the order paid for
its incident flags. The estimate allows a second, regular block,
which may be empty. A reference block is a collection of recursion
neighborhoods together with their internal one-point and
bidifferential data. Its vertices carry the correlators calculated
using the entire collection. The distinguished block carries the
scale $\lambda$, while the regular block absorbs all internal
parameter dependence into its reference theory. The relative
insertions are consequently distinguished sources, edges internal
to the distinguished block, and edges between the two blocks.

\begin{theorem}\label{mom-filtered-graph}
Let $q\geq1$ and $\delta\geq0$ be integers, and let
$\lambda=\varepsilon^q u$ with
$u\in\mathscr A[[\varepsilon]]^\times$.
Suppose a complete connected relative vacuum expansion has one
distinguished reference block and a finite regular block, with the
following properties.
\begin{enumerate}[label=\textup{(\roman*)},leftmargin=*]
\item A distinguished stable vertex of type $(h_v,n_v)$ has
$\chi_v=2h_v-2+n_v>0$, physical factor $\lambda^{-\chi_v}$,
and integer flag weights whose sum is at least $q\chi_v+\delta$
whenever the vertex is nonzero and $n_v\geq1$.
Its isolated genus-$g$ reference
vacuum is $A_g\lambda^{2-2g}$.
\item All regular vertex coefficients and the isolated regular
vacuum $F_g^{\mathrm{reg}}$ are holomorphic.  The entire internal
data of the regular block are included in that reference block.
\item A distinguished perturbation leaf of positive marked order
$r$ contributes one factor $\lambda$ and has weight at most $r+q$.
A distinguished--distinguished perturbation edge has total endpoint
weight at most its positive order $r$.  A mixed edge has distinguished
endpoint weight at most its positive order $r$.
\item At each marked order the discrete support is finite, and each
fixed regular vertex type uses only finitely many local jets.  The
relative expansion includes the prescribed vacuum closure.
\end{enumerate}
Then, for every $g\geq2$,
\begin{equation}\label{mom-filtered-conclusion}
 F_g-A_g\lambda^{2-2g}-F_g^{\mathrm{reg}}
 \in\varepsilon^\delta\mathscr A[[\varepsilon]].
\end{equation}
More precisely, a nonreference graph with $V_{\mathrm{dist}}$
distinguished stable vertices has physical order at least
$\delta V_{\mathrm{dist}}$.
\end{theorem}

\begin{proof}
The two isolated terms are the complete reference vacua
$A_g\lambda^{2-2g}$ and $F_g^{\mathrm{reg}}$. Each remaining
connected graph has a relative insertion. Since every allowed
insertion touches the distinguished block, $V_{\mathrm{dist}}\geq1$
and the distinguished vertices in such a graph carry flags.
For a nonzero mode-decorated graph let
$\chi_{\mathrm{dist}}=\sum_{v\mathrm{\ dist}}(2h_v-2+n_v)$,
let $k$ count source leaves (not DOSS dilaton leaves), and let
$R$ be the sum of the positive marked $\varepsilon$ orders of
all selected sources and edges.  This marked order is not yet
the physical order of the graph.  Let $W$ be the sum of the
polynomial-moment weights at distinguished flags.
Summing the vertex lower bounds and the insertion upper bounds gives
\begin{equation}\label{mom-filtered-inequality}
 q\chi_{\mathrm{dist}}+\delta V_{\mathrm{dist}}
 \leq W\leq R+qk.
\end{equation}
For the upper bound, each source contributes at most $r+q$,
each distinguished edge at most $r$ for both ends together,
and a mixed edge at most $r$ at its distinguished end only.
For fixed modes and marked orders the actual contribution has the form
\[
 \operatorname{Cont}_\Gamma
   =\varepsilon^R\lambda^{k-\chi_{\mathrm{dist}}}
       a_\Gamma(\varepsilon,s),\qquad
 a_\Gamma\in\mathscr A[[\varepsilon]].
\]
The factor $a_\Gamma$ includes the reference moments, regular
coefficients and symmetry factor; further vanishing in it can
only raise the order.  Since positive and negative integer powers
of the unit $u$ have no negative order,
\[
 \operatorname{ord}_\varepsilon\operatorname{Cont}_\Gamma
 \geq R+qk-q\chi_{\mathrm{dist}}
 \geq\delta V_{\mathrm{dist}}.
\]
The bound excludes every negative order after subtracting the
reference vacua. For $\delta>0$ it gives a gain of at least
$\delta$ for each distinguished vertex of the graph.

\emph{Coefficientwise completion.}
The order of a single graph and the legitimacy of summing all
graphs are separate issues.  If $E,V$ are the sets of relative
edges and vertices, the valence and genus identities are
\[
 \sum_v n_v=2|E|+k,\qquad
 g=\sum_vh_v+|E|-|V|+1.
\]
Stability therefore gives
\[
 \sum_{\text{all }v}\chi_v=2g-2+k,
 \qquad\chi_{\mathrm{dist}}\leq2g-2+k.
\]
Before applying moment vanishing, a graph of marked order $R$ thus
has physical order at least $R-q(2g-2)$.  A contribution to
$[\varepsilon^m]$ must therefore have
$R\leq m+q(2g-2)$.  This bounds the number of positive-order
insertions.  The identity for $\sum_v\chi_v$ and $\chi_v>0$
then bound the number of stable vertices; at fixed genus the
remaining graph types, discrete supports and required jets are
finite. Powers of the unit $u$ preserve this lower bound. Thus
the graphs can be summed and regrouped coefficientwise.
\end{proof}

The selection rule applies to each complete reference correlator.
For the graphs of Lemma~\ref{mom-relative} we now translate the
polynomial degrees into the flag-weight bounds of
Theorem~\ref{mom-filtered-graph}.
\begin{corollary}\label{mom-weighted-gap}
For the normalized data \eqref{xy-gap-unit}--\eqref{xy-gap-edge},
\begin{equation}\label{mom-weighted-conclusion}
 \widehat F_g-\widehat F_g(0)
 \in\varepsilon^{N(2g-2)}\mathscr A[[\varepsilon]],
 \qquad g\geq2.
\end{equation}
If the normalized data involve only powers of $D=\varepsilon^N$,
write $\tilde f_j=f_{Nj}$ and $\tilde b_j=b_{Nj}$ for the coefficients
of $D^j$. Then $\deg\tilde f_j\leq Nj+1$ and $\deg\tilde b_j\leq Nj-2$ imply
$\widehat F_g(D)-\widehat F_g(0)\in D^{2g-2}\mathscr A[[D]]$.
\end{corollary}

\begin{proof}
The source $f_r\,dx_0=f_r(v)(v^{N-2}-v^{-2})\,dv$ is polynomial
since $v^2$ divides $f_r$. Its degree is at most $r+N-1$, so a
source flag has weight $a+1\leq r+N$. An edge of order $r$ has
total weight $a+b+2\leq r$. Lemma~\ref{mom-vanishing} supplies
the vertex lower bound with total valence $n_v=r_v+k_v$. Apply
Theorem~\ref{mom-filtered-graph} with $q=N$, $\delta=0$, and an
empty regular block. Since
$\lambda^{2-2g}(\widehat F_g-F_g^{\mathrm{ref}})$ has nonnegative
order and $\lambda=\varepsilon^N u$ with $u$ a unit,
\eqref{mom-weighted-conclusion} follows. A power $D^j$ has
$\varepsilon$-order $Nj$, giving the second assertion.
\end{proof}

\subsection{The reference vacuum and the analytic conclusion}
\label{gauss-section}
The preceding estimate controls every deformation term. The
coefficient of the principal pole, however, is the value of the
undeformed vacuum. It has a uniform evaluation for a larger class
of rational functions, since the one-output swap expresses it as a
residue at the poles of $x$.
\begin{proposition}
\label{gauss-reference-constant}
Let $P\in\C[v]$ be nonconstant and $c\in\C^*$.
Assume that all finite zeros of $dx$ for
\[
 x(v)=P(v)+\frac{c}{v},\qquad y(v)=v
\]
are simple.  With $B=B_0$, recursion at those zeros, and the
convention \eqref{mom-kernel-convention},
\begin{equation}\label{gauss-reference-value}
 F_g(P(v)+c/v,v,B_0)=C_gc^{2-2g},\qquad
 C_g=\frac{B_{2g}}{2g(2g-2)},\quad g\geq2.
\end{equation}
In particular, $F_g(X_N,v,B_0)=C_g$ for every $N\geq2$.
\end{proposition}

\begin{proof}
Write $r=\deg P\geq1$. For $x=P+c/v$ with the stated simple
critical points the one-output unramified-$y$ swap computes the
full reference vacuum. We derive the residue formula in our sign
convention. Here $v$ is the curve coordinate, $u$ is an auxiliary
coefficient variable and $\hbar$ grades the expansion.
Put $\mathcal A=u(\mathcal S(\hbar u\partial_v)-1)x$. Explicitly,
\[
 \mathcal S(z)-1=\sum_{k\geq1}\frac{z^{2k}}{2^{2k}(2k+1)!},
 \qquad
 \mathcal A=\sum_{k\geq1}
 \frac{\hbar^{2k}u^{2k+1}x^{(2k)}(v)}{2^{2k}(2k+1)!}
 =\frac{\hbar^2u^3x''}{24}
    +\frac{\hbar^4u^5x^{(4)}}{1920}+\cdots .
\]
The polynomial and pole parts give
\[
 \mathcal A=
 \sum_{k\geq1}\frac{\hbar^{2k}u^{2k+1}P^{(2k)}(v)}
                         {2^{2k}(2k+1)!}
 +c\sum_{k\geq1}
       \frac{\hbar^{2k}u^{2k+1}v^{-(2k+1)}}{2^{2k}(2k+1)} .
\]
The one-output case of \eqref{mom-xy-formula} is
\[
 \omega_{g,1}=\sum_{m\geq0}D_x^m
 \left([\hbar^{2g}u^{m+1}]e^{-\mathcal A}\,dv\right).
\]
We distinguish the operator $D_x\eta=d(\eta/dx)$ on
differentials from $\partial_x=(x')^{-1}\partial_v$ on functions.
For a meromorphic differential $\eta$ and a local function $f$,
$\Res fD_x\eta=-\Res(\partial_x f)\eta$.  Applying this identity
$m$ times in the vacuum closure replaces $\Phi$ by
$(-1)^m\partial_x^{m-1}v$.  Taking $\ell$ factors means choosing
$(\pm\mathcal A)^\ell/\ell!$ in $\exp(\pm\mathcal A)$.
Its coefficient of $\hbar^{2g}$ selects
$k_1,\ldots,k_\ell\geq1$ with $\sum k_i=g$, so
$1\leq\ell\leq g$ and $m+1=2g+\ell$.
In $e^{-\mathcal A}$ the sign is $(-1)^\ell$;
combined with $(-1)^m$ it is $-1$.  Moving the resulting
rational residue sum from the recursion points to $0$ and
$\infty$ gives a second minus sign.  Consequently
\begin{equation}\label{gauss-residue-formula}
 F_g(x,v)=\frac1{2-2g}\sum_{b=0,\infty}\Res_{v=b}dv
 \sum_{m\geq2}(\partial_x^{m-1}v)
 [\hbar^{2g}u^{m+1}]
 \exp\left[u(\mathcal S(\hbar u\partial_v)-1)x\right].
\end{equation}
This residue is the vacuum defect of the swap in the rational
specialization of \cite[Corollary~1.2, (1.3)]{Hock}.

A term with $\ell$ exponential factors uses derivatives of orders
$2k_1,\ldots,2k_\ell$, where $k_i\geq1$ and $\sum_i k_i=g$.
Its $u$-degree is $2g+\ell=m+1$.  Near zero,
\[
 \partial_x=-\frac{v^2}{c}(1+O(v^2))\partial_v,
 \qquad
 \partial_x^{m-1}v=(-1/c)^{m-1}(m-1)!v^m(1+O(v^2)).
\]
Using the pole part $c/v$ in every derivative gives total exponent
$-(2g+\ell)=-(m+1)$, and therefore
\[
 v^m\prod_i v^{-(2k_i+1)}=v^{-1},\qquad
 c^{\ell-(m-1)}=c^{2-2g}.
\]
Replacing any pole derivative by a nonzero
polynomial derivative strictly raises this exponent; so do the
correction terms in $\partial_x^{m-1}v$.  Only the pure pole terms
with the displayed leading derivative can contribute a residue.
Their total power of $c$ is $\ell-(m-1)=2-2g$.

At infinity, $\partial_x=v^{1-r}O(1)\partial_v$, hence
\[
 \partial_x^{m-1}v=O(v^{1-r(m-1)}),\qquad
 x^{(2k_i)}=O(v^{r-2k_i}).
\]
The second bound remains valid if the polynomial derivative vanishes,
since the remaining pole term has smaller degree.  Every complete
integrand in \eqref{gauss-residue-formula} is therefore
\[
 O\bigl(v^{1-r(m-1)+r\ell-2g}\bigr)\,dv
 =O\bigl(v^{1+2r-2g(r+1)}\bigr)\,dv.
\]
For $g\geq2$ and $r\geq1$ this exponent is at most $-5$, so the
residue at infinity is zero.  The remaining residue is independent
of $P$ and equals $c^{2-2g}$ times its value for $c=1$.

We evaluate this common residue to fix its normalization.  Set
\[
 E(\hbar,z)=\exp\left(\sum_{k\geq1}
 \frac{\hbar^{2k}z^{2k+1}}{2^{2k}(2k+1)}\right)
 =\exp\left(\frac2\hbar\operatorname{arctanh}(\hbar z/2)-z\right).
\]
For $c=1$, the residue in \eqref{gauss-residue-formula}, before
division by $2-2g$, is the finite sum
\begin{equation}\label{gauss-factorial-sum}
 S_g=\sum_{m\geq2}(-1)^{m-1}(m-1)!
 [\hbar^{2g}z^{m+1}]E(\hbar,z).
\end{equation}
Using $\int_0^\infty e^{-\tau}\tau^j d\tau=j!$, this is the coefficient
of $\hbar^{2g}$ in the coefficientwise formal integral
\[
 \int_0^\infty\frac{e^{-\tau}}{\tau^2}
 \bigl(E(\hbar,-\tau)-1\bigr)d\tau.
\]
Every positive-$\hbar$ coefficient is an ordinary convergent
integral of a polynomial times $e^{-\tau}$.  In the first term make
the formal substitution
$\xi=2\operatorname{arctanh}(\hbar\tau/2)/\hbar$, equivalently
$\tau=2\tanh(\hbar\xi/2)/\hbar$.  It gives
\[
 e^{-\tau}E(\hbar,-\tau)=e^{-\xi},\qquad
 \frac{d\tau}{\tau^2}=\frac{\hbar^2}{4}
 \operatorname{csch}^2(\hbar\xi/2)d\xi.
\]
To justify the substitution coefficientwise, first work on
$[\delta,R]$, $0<\delta<R<\infty$, and extract one fixed
positive power of $\hbar$.  The substitution is then an
ordinary analytic identity for sufficiently small $\hbar$.
Replacing its transformed limits by $\delta,R$ gives upper
boundary coefficients that are polynomials in $R$ times
$e^{-R}$, hence vanish as $R\to\infty$.  The lower-limit
change is $O(\hbar^2\delta^3)$ against a leading singularity
$\delta^{-2}$.  More precisely the coefficient of
$\hbar^{2g}$ in the lower boundary contribution is
$O(\delta^{2g-1})$: each order-$2j$ endpoint shift begins in
degree $2j+1$ in $\delta$, while differentiating the leading
$\delta^{-2}$ kernel lowers the degree by the number of
derivatives.  Thus every positive-order boundary
coefficient vanishes as $\delta\to0$.  This proves the
coefficientwise identity without assigning a value to the
divergent degree-zero integral.

Finally,
\[
 \frac{\hbar^2}{4}\operatorname{csch}^2(\hbar\xi/2)
 =\frac1{\xi^2}-\sum_{g\geq1}
 \frac{(2g-1)B_{2g}}{(2g)!}\hbar^{2g}\xi^{2g-2}.
\]
Integration of the coefficient of $\hbar^{2g}$ multiplies it
by $\Gamma(2g-1)=(2g-2)!$, giving
\[
 S_g=-\frac{(2g-1)B_{2g}}{(2g)!}(2g-2)!
     =-\frac{B_{2g}}{2g}.
\]
Division by $2-2g$ and restoration of $c^{2-2g}$ prove the claim.
For instance, at genus two the evaluation reads
\[
 [\hbar^4]E=\frac{z^5}{80}+\frac{z^6}{288},\qquad
 S_2=-\frac{3!}{80}+\frac{4!}{288}=\frac1{120},
 \qquad F_2=-\frac1{240}\quad(c=1).
\]
\end{proof}

\begin{remark}\label{gauss-sign-check}
For $X_N$ the root count $N$ determines the number of recursion
points. The coefficient $C_g$ comes from the residue at the single
finite pole of $X_N$, with sign $(-1)^{m-1}$ from the derivative
at zero, independently of $N$.

If $P$ is constant, $dx=-c\,dv/v^2$ has no recursion points and
the infinity contribution cancels the residue at zero, giving zero
vacuum. For nonconstant $P$ the evaluation holds under the simple-zero
assumption of Proposition~\ref{gauss-reference-constant}. The homogeneous
moment argument above uses the particular background $v^{N-1}/(N-1)$.
\end{remark}

\begin{proof}[Completion of the proof of Theorem~\ref{xy-local-gap}]
\emph{Formal cancellation.}
Corollary~\ref{mom-weighted-gap} and Proposition~\ref{gauss-reference-constant}
give
\[
 \widehat F_g-C_g\in
 \varepsilon^{N(2g-2)}\mathscr A[[\varepsilon]].
\]
Thus, for some $\widehat H_g\in\mathscr A[[\varepsilon]]$,
\[
 F_g-C_gt^{2-2g}
 =\varepsilon^{-N(2g-2)}u^{2-2g}
       \varepsilon^{N(2g-2)}\widehat H_g
 =u^{2-2g}\widehat H_g\in\mathscr A[[\varepsilon]].
\]
We used $F_g=\lambda^{2-2g}\widehat F_g$, the exact identity
$t=-\lambda$, and the even exponent $2-2g$.  Negative integer
powers of the formal unit $u$ are still formal units.

\emph{From meromorphicity to holomorphy.}
The meromorphic function in the analytic hypothesis is the physical
$F_g$ whose coefficients are computed by the residue recursion.
Its Laurent expansion therefore has the formal cancellation just
proved. To deduce joint holomorphy, put $\mathscr R=\C\{\varepsilon,s-s_0\}$ and
write the meromorphic remainder as $P/Q$ with $P,Q\in\mathscr R$,
$Q\ne0$.  Its formal expansion $H^{\mathrm{for}}$ belongs to
$\mathscr A[[\varepsilon]]$ and satisfies $P=QH^{\mathrm{for}}$.
If $H_m$ is its truncation modulo $\varepsilon^m$, then
$H_m\in\mathscr R$ and $P-QH_m\in\varepsilon^m\mathscr R$.
The class of $P$ in $\mathscr R/(Q)$ therefore lies in
$\bigcap_m\varepsilon^m(\mathscr R/(Q))=0$, by the Krull
intersection theorem for a finite module over a Noetherian
local ring.  Hence $P\in Q\mathscr R$ and the remainder is
jointly holomorphic. The argument uses both holomorphy of each
coefficient in the spectators and nonnegative $\varepsilon$ order,
and allows an arbitrary local polar denominator $Q$.

\emph{Descent.}
Choose a holomorphic root of the unit $-u$ and set
\[
 \eta=\varepsilon(-u(\varepsilon,s))^{1/N},\qquad t=\eta^N.
\]
The new variable is a holomorphic coordinate on the root cover.
With $\zeta_N=e^{2\pi i/N}$ the descent hypothesis is invariance
under $\eta\mapsto\zeta_N\eta$. It retains precisely the powers
$\eta^{Nm}$ in the convergent series and hence gives a joint
holomorphic germ in $(t,s)$. For example, the term $\eta$ itself
is holomorphic on the cover and transforms by $\zeta_N$.
\end{proof}

\begin{remark}
\label{xy-weight-counterexample}
A genus-two example illustrates the effect of the degree condition.
Take $N=5$, $D=\varepsilon^5$, $\widehat y=v+Dv^{11}$,
$y=D\widehat y$ and $B=B_0$, so $t=-D$.  The residue of
$\widehat y\,dX_5$ is unchanged,
but
\[
 \widehat F_2=-\frac1{240}+\frac{693}{640}D+O(D^2).
\]
Here is a direct check.  The genus-two one-output swap gives
\[
 \omega^0_{2,1}=-\frac1{1920}D_x^4(x_0^{(4)}dv)
 +\frac1{1152}D_x^5((x_0'')^2dv)
 =\left(\frac{2079}{128}v^{-16}+O(v^{-21})\right)dv.
\]
The first variation is
$(\mathcal C_{14}-\mathcal C_9)\omega^0_{2,1}$, since
$v^{11}dx_0=(v^{14}-v^9)dv$.  The second moment vanishes
by Lemma~\ref{mom-vanishing}; the first is
$2079/(128\cdot15)=693/640$.  Scaling the one-form by $D$
therefore gives
\[
 F_2=-\frac{1}{240D^2}+\frac{693}{640D}+O(1).
\]
In the notation of Theorem~\ref{mom-filtered-graph}, this source
has $R=5$, $k=1$, $q=5$, so its required weight upper bound
would be $R+qk=10$.  Its $\mathcal C_{14}$ term has weight
$15$, exactly the lower bound $5\chi$ of the $(2,1)$ vertex
with $\chi=3$. Here $[D](\widehat y-v)=[\varepsilon^5](\widehat y-v)=v^{11}$
has degree $11$, exceeding the bound $5+1=6$ of
Corollary~\ref{mom-weighted-gap}. At weight $15$ a subleading pole survives.
\end{remark}

\subsection{Coupling to regular recursion points}
\label{xy-regular-section}
Theorem~\ref{xy-local-gap} accounts for a distinguished block in
isolation. When other recursion points remain regular, the new
terms are mixed edges. Their distinguished endpoints must satisfy
a degree bound, while their regular endpoints are measured by local
contours. This gives the following extension of the local result.
\begin{theorem}\label{xy-regular-extension}
Retain the distinguished block of Theorem~\ref{xy-local-gap}.
Add finitely many simple recursion points with holomorphic
local data in $(\varepsilon,s)$.  In the local coordinate
$x=x(a)+z^2$, write
$y=y(a)+h_1(\varepsilon,s)z+\cdots$ and assume
$h_1(0,s_0)\ne0$ at every such point, so that $dy/dz$ is a unit.
Include all their internal bidifferential data in this regular
block. Suppose the mixed bidifferential has the polynomial presentation
\begin{equation}\label{xy-mixed-edge}
 B_{\mathrm{dist,reg}}(v,p)
 =\sum_{r\geq1}\varepsilon^r
 \sum_{0\leq a\leq r-1}v^a\,dv\,\alpha_{r,a}(p),
\end{equation}
where the $\alpha_{r,a}$ are holomorphic local one-forms on
the regular block, including holomorphic spectator dependence.
Then the full connected vacuum satisfies
\eqref{xy-gap-conclusion}.  Under the analytic scale,
meromorphicity and descent hypotheses of
Theorem~\ref{xy-local-gap}, it satisfies
\eqref{xy-gap-analytic}.
\end{theorem}

\begin{proof}
Use as reference the disconnected union of
$(X_N,\lambda v,B_0)$ and the actual parameter-dependent
regular block, whose reference bidifferential is
\[
 B_{\mathrm{ref}}=
 \begin{pmatrix} B_0&0\\0&B_{\mathrm{reg}}(\varepsilon,s)\end{pmatrix}.
\]
Here disconnectedness describes the reference used for the expansion.
In particular $F_g^{\mathrm{reg}}(\varepsilon,s)$ is computed at the
current parameters from all the internal regular data.
On the distinguished block the relative expansion uses the
polynomial cycles
\eqref{mom-functional}.  On each regular disk with coordinate
$z$, represent a holomorphic differential $\alpha$ by a
holomorphic primitive $\Psi_\alpha$ and the contour functional
\[
 \mathcal C_\alpha\eta=
 \frac1{2\pi i}\oint\Psi_\alpha(z)\eta(z),
\]
with the output points inside the contour.  In each disk the
reference bidifferential is its Cauchy singularity plus a
holomorphic form $B^{\mathrm{hol}}$.  With $p$ inside the
contour, Cauchy reproduction gives
\[
 \frac1{2\pi i}\oint\Psi_\alpha(z)
 \left(\frac{dz\,dp}{(z-p)^2}+B^{\mathrm{hol}}(z,p)\right)
 =\Psi_\alpha'(p)\,dp=\alpha(p).
\]
The holomorphic part contributes zero.  Such a cycle annihilates
holomorphic differentials, including the contraction with an
output in a different disk. The holomorphic bidifferentials between
regular disks themselves remain part of the regular reference.
For stable correlators these contours equal the local residue
contractions, since their only poles in the disks are the
recursion points.

Together with $\mathcal C_a e_b=0$ on the distinguished
block, these identities show that all ordinary-output
corrections in the bidifferential variation vanish after
taking the required moments.  They also eliminate unstable
two-point vertices.  Thus the proof of
Lemma~\ref{mom-relative}, now with cycles on both blocks,
gives graphs stable after the source leaves are removed. Their
vertices are distinguished or regular reference correlators with
moments taken at their full valences.  The
marked edges are the distinguished and mixed changes of
$B$, and the marked leaves are the distinguished changes of
the one-point form. Lemma~\ref{lem:vacuum-closing} fixes the
vacuum normalization on both blocks.

We now apply Theorem~\ref{mom-filtered-graph} with $q=N$ and
$\delta=0$.  Lemma~\ref{mom-vanishing} gives the vertex bound.
As in Corollary~\ref{mom-weighted-gap}, a distinguished leaf of
order $r$ has weight at most $r+N$ and a distinguished edge has
total endpoint weight at most $r$.  Equation~\eqref{xy-mixed-edge}
gives weight $a+1\leq r$ at the distinguished end of a mixed edge.
The regular vertices are holomorphic because their local
recursion uses finitely many jets at fixed type and inverse
powers of the unit slopes $h_1$.  Each marked order has finite
mode support, there are finitely many regular disks, and the
completion argument in Theorem~\ref{mom-filtered-graph} applies
to mixed graphs. Their physical valuation thus satisfies
\begin{equation}\label{xy-mixed-valuation}
 R+Nk-N\sum_{v\,\mathrm{dist}}\chi_v\geq0.
\end{equation}
The reference constant is given by
Proposition~\ref{gauss-reference-constant}.  The isolated regular
vacuum is holomorphic, so the formal conclusion follows.  The
analytic upgrade is exactly the meromorphicity and descent argument
in Theorem~\ref{xy-local-gap}.
The general bound in \eqref{xy-mixed-valuation} permits terms
of order zero from graphs with distinguished vertices.
\end{proof}

\begin{remark}\label{xy-regular-scope}
To apply this extension to a geometric curve one must verify
the mixed degree bound \eqref{xy-mixed-edge} for the bidifferential
in the chosen polarization.
\end{remark}

\section{The formal quintic}
\label{sec:quintic}

\subsection{The conifold potential}
\label{sec:statement}

We apply the local gap theorem to the equivariant Euler-twisted theory
of $\mathcal O(5)\to\mathbb P^4$.  In the specialization called the
\emph{formal quintic} by Guo, Janda and Ruan, the weights on the five
homogeneous coordinates are $h_\alpha=\zeta^\alpha$ for
$0\leq\alpha\leq4$, with $\zeta=e^{2\pi i/5}$, and the additional
equivariant weight of the twist is zero \cite[Introduction]{GJR}.
Let $H$ be the equivariant hyperplane class.  The classical state
space $\mathcal H$ and its twisted pairing are
\begin{equation}
 \mathcal H=\C[H]/(H^5-1),\qquad
 (H^i,H^j)=5\,\delta_{i+j\equiv3\pmod5},\qquad 0\leq i,j\leq4.
 \label{eq:state-and-pairing}
\end{equation}
The congruence in the pairing comes from the Euler factor $5H$.
The quantum product varies with the parameter $q$.  We take the
higher-genus theory in its semisimple reconstruction, including the
translation that restores the unit \cite[Section~4.1, Theorem~4.1]{GJR}.
To specify its conifold potential we must choose a period frame and
express the calibrated reconstruction in that frame.

The one-parameter mirror-quintic family comes from the Dwork pencil
$\sum_i Z_i^5-5\psi\prod_i Z_i=0$ by taking the diagonal symmetry
quotient and a crepant resolution. Write $\mu_5=\{\xi\in\C^*:\xi^5=1\}$.
In the stack compactification
$\mathbb P(1,5)$, the affine $q$-line and the quotient chart
$[\mathbb A^1_\psi/\mu_5]$ are glued away from their origins by
$q=(5\psi)^{-5}$, where $\mu_5$ acts by multiplication on $\psi$
\cite[Section~1, p.~174]{LiLiu}.  The coarse space is $\mathbb P^1$.
Li and Liu denote this algebraic coordinate $q$ by $z$.  We reserve $z$ for
the loop parameter.  This one parameter varies the complex structure of the mirror
family. The moduli space of smooth quintic hypersurfaces allows the defining
quintic to vary up to projective equivalence, and the full Frobenius
manifold allows deformations along the state space. The spectral
data constructed below are formal local data near the conifold point
of this parameter line.

At the large-complex-structure point $q=0$ ($\psi=\infty$), we fix the
large-radius calibration.  The conifold point $q=5^{-5}$ has five lifts,
$\psi^5=1$, forming one $\mu_5$-orbit. Here a three-cycle in the
mirror fiber vanishes.
At the Landau--Ginzburg (orbifold) point $q=\infty$, the lift $\psi=0$
has stabilizer $\mu_5$.  In Morrison's coordinate $\psi^{-5}$ the three
points are $0,1,\infty$, respectively \cite[Sections~3--4]{Morrison}.
We work near the conifold in the transverse coordinate $D=1-5^5q$,
whose values at large radius and at the conifold are $1$ and $0$.
Its fifth root $\epsilon$, the logarithmic derivative $\theta$, and the
period operator $L_4$ are given by
\begin{equation}
 D=1-5^5q,\qquad \epsilon^5=D,\qquad
 \theta=q\partial_q=-(1-D)\partial_D,
 \qquad
 L_4=\theta^4-5q\prod_{j=1}^4(5\theta+j).
 \label{eq:basic-parameters}
\end{equation}
Take fractional powers on a fixed simply connected sector of the
punctured $D$-disc.  We write $\C[[D]]$ for formal series and
$\C\{D\}$ for holomorphic germs at zero, with the same convention
for other variables.

The Landau--Ginzburg (LG) mirror description uses coordinates
$x=(x_0,\ldots,x_4)$ on $(\C^*)^5$ and a phase with equivariant
logarithmic terms,
\begin{equation}\label{per-LG-phase}
 W_q(x)=\sum_{i=0}^4\bigl(x_i+\zeta^i\log x_i\bigr)
 -\left(q^{-1}\prod_i x_i\right)^{1/5}.
\end{equation}
Choose local branches of the logarithms and the fifth root at each
saddle.  With loop parameter $z$, the scalar integral at the saddle
of index $\alpha\in\{0,\ldots,4\}$ is
\[
 \mathcal I^{\mathrm{osc}}_\alpha(q,z)
 =\int_{\Gamma_\alpha(q,z)}e^{W_q(x)/z}
       \bigwedge_{j=0}^4\frac{\dd x_j}{x_j}.
\]
Here $\Gamma_\alpha(q,z)$ is an oriented thimble through the saddle,
a local steepest-descent cycle used through its formal stationary-phase
expansion.  Here LG describes the oscillatory mirror model. Its
calibration is Gamma-normalized at large radius and continued to the
sector at $D=0$ to recover the five rows.

Choose the geometric vanishing cycle of the mirror quintic, locally
the Morse three-sphere of Lemma~\ref{per-morse-period}.  Normalize its
period in the standard holomorphic-volume frame by
$w_{\mathrm{van}}=D+O(D^2)$.  Next fix a log-free period $\Pi$, a
solution of $L_4\Pi=0$ holomorphic at zero with $\Pi(0)=1$.
It gives a nonvanishing period with which to normalize the volume
form.  Taking the ratio of the vanishing period to a regular period
is the conifold mirror-coordinate convention illustrated in
\cite[Section~3.5, equation~(3.73)]{HKQ}.  The resulting flat coordinate, its Jacobian, and the physical
period in our residue convention are
\begin{equation}
 T=\frac{w_{\mathrm{van}}}{\Pi},\qquad J=\theta T,
 \qquad t=-i\sqrt5\,T.
 \label{eq:flat-conifold-coordinate}
\end{equation}
We have $J(0)=-1$ and $t/D\in\C\{D\}^{\times}$.  The pair $(\Pi,J)$
is our period frame.  Its first entry divides the volume and its
second converts $\theta$ to a derivative in $T$.  Thus the first two
row operators, applied to a scalar section $s$, are
\[
 U_0s=s/\Pi,\qquad U_1s=J^{-1}z\theta(s/\Pi)=z\partial_T(s/\Pi).
\]
The frame $(\Pi,J)$ is a pair of function germs. Once the vanishing
period and $\Pi$ are chosen, their ratio determines the scalar
Jacobian $J$.  Reconstruction in this frame also uses the GJR
Gamma calibration, the twisted pairing, the unit $H^0$, and the
choices of branches at the saddles.

\subsubsection{The calibration and the unmarked potential}

The five rows are obtained by differentiating the same scalar
solution.  The fourth-order period factorization of
Lemma~\ref{per-factorization} gives the successive divisors
\begin{equation}
 I_{1,1}=J,\quad I_{2,2}=\frac{D^{-1}}{\Pi^2J^2},\quad
 I_{3,3}=J,\quad I_{4,4}=\Pi.
 \label{eq:cyclic-frame-factors}
\end{equation}
The fifth-order scalar equation closes the row system.
For row index $0\leq i\leq4$ let $m_i$ be its normalized flat scale,
with the product empty for $i=0$.  The operators and scales are
\begin{equation}
 U_0=\Pi^{-1},\qquad
 U_{i+1}=I_{i+1,i+1}^{-1}z\theta U_i\quad(0\leq i\leq3),
 \qquad
 m_i=\Pi I_{1,1}\cdots I_{i,i}\epsilon^{i+1}.
 \label{eq:frame-jet-operators}
\end{equation}
Compositions act from right to left.  Let $M_{\Pi,J}(D,z)$ be the
matrix whose $i$th row expresses $m_iU_i$ in the jet basis
$(1,z\theta,(z\theta)^2,(z\theta)^3,(z\theta)^4)$.  This matrix is
lower triangular with diagonal entries $\epsilon,\ldots,\epsilon^5$.
For example,
\[
 m_0U_0s=\epsilon s,\qquad
 m_1U_1s=\epsilon^2\bigl(z\theta s-z(\theta\log\Pi)s\bigr).
\]
Derivatives of the period factors enter below the diagonal and
therefore contribute to a change of frame.

The corresponding large-radius (LR) frame is
$(\Pi_{\mathrm{LR}},J_{\mathrm{LR}})=(I_0,I_{1,1}^{\mathrm{LR}})$.
Here $I_0,I_1$ are the scalar coefficients of $z\,1$ and $H$ in the
quintic $I$-function of \cite[Introduction and Section~5.1]{GJR}.
With the large-radius logarithm fixed, the flat coordinate and its
Jacobian are
\[
 T_{\mathrm{LR}}=\log q+I_1/I_0,\qquad
 I_{1,1}^{\mathrm{LR}}=\theta T_{\mathrm{LR}}=1+\theta(I_1/I_0).
\]
The constant one comes from differentiating $\log q$.
We continue the large-radius frame and its Gamma-normalized
calibration $R_{\mathrm{LR}}(q,z)$ to the same sector
\cite[Sections~5.2 and~7]{GJR}.  By a calibration we mean the
symplectic formal matrix in the loop variable that specifies the
semisimple reconstruction in the chosen normalized canonical basis.
The prescribed Gamma series fixes the stationary normalization at
every loop order.

With their conifold period frame fixed, Huang, Klemm and Quackenbush
take the antiholomorphic modulus to its conifold value with the
holomorphic modulus held independent. The resulting amplitude is a
scalar function of their period ratio
\cite[Section~3.5, equations~(3.73) and~(3.76)]{HKQ}.
The gap prescribes its polar part. For the formal quintic, the
following frame change and unmarked graph sum specify the full local
potential, including its vacuum normalization.

Both jet matrices act on the same scalar solutions.  Their ratio
$\mathsf N$ changes the normalized flat rows.  Write $\Psi$ for the
matrix with normalized flat row index $i$ and orthonormal canonical
column index $\alpha$.  In these conventions the conifold calibration
is given by
\begin{equation}
 \mathsf N=M_{\Pi,J}M_{\Pi_{\mathrm{LR}},J_{\mathrm{LR}}}^{-1},\qquad
 R_c=\Psi^{-1}\mathsf N\Psi R_{\mathrm{LR}},\qquad
 \Psi_{i\alpha}=\zeta^{\alpha(i-3/2)}.
 \label{eq:defined-conifold-calibration}
\end{equation}
The signs of the square roots in $\Psi$ agree with the chosen
normalized idempotents.  Proposition~\ref{per-frame-pairing} shows
that $\mathsf N$ is symplectic and polynomial in $z$, with
$\mathsf N(D,0)=I$.  Changing the flat rows thus acts on the left of
$R_{\mathrm{LR}}$ by $G=\Psi^{-1}\mathsf N\Psi$.  The period volume
also rescales the canonical metric.  These two choices fix all the
data of a Givental graph sum: each vertex carries the rescaled
metric, each edge uses the inverse calibration, and each auxiliary
marking carries the translation restoring the unit.  With no
prescribed output marking, the connected graph sum gives the
genus-$g$ free energy in this polarization.

\begin{definition}\label{def:conifold-potential}
Let $\Delta_\alpha$ denote the inverse squared norm of the canonical
idempotent of color $\alpha$, $\mathbf u_c$ the coordinates of the
unit $H^0$ in the orthonormal canonical basis, and $P$ the inverse
calibration.  In the chosen period frame these are
\begin{equation}
 \Delta_\alpha=\zeta^{3\alpha}\Pi^2\epsilon^2,\qquad
 \mathbf u_c=(\Delta_\alpha^{-1/2})_{\alpha=0}^4,\qquad P=R_c^{-1}.
 \label{eq:defined-conifold-metric}
\end{equation}
The \emph{conifold Givental potential} $F_g^c$, $g\geq2$, is the sum
over connected unmarked stable graphs of genus $g$ in this
reconstruction.  At a vertex of color $\alpha$, genus $g_v$, and
valence $n_v$, the factor is $\Delta_\alpha^{g_v-1+n_v/2}$ times the
intersection number of the incident descendants.  The edge and
translation series in the formal variables $z,w$ are
\begin{equation}
 E(z,w)=\frac{I-P(z)P(w)^T}{z+w},\qquad
 \mathsf T(z)=z\bigl(\mathbf u_c-P(z)\mathbf u_c\bigr).
 \label{eq:defined-conifold-graph-data}
\end{equation}
For an edge with colors $\alpha,\beta$, the coefficient of $z^pw^q$
in $E_{\alpha\beta}$ supplies $\psi^p,\psi^q$ at its ends.  At a
translation marking of color $\alpha$, the coefficient of $z^d$ in
$\mathsf T_\alpha$ supplies $\psi^d$.  Such markings have degree
$d\geq2$ because $P(0)=I$.  They count toward $n_v$, together with
internal half-edges.  Ordinary leaves would carry the output
variables of a marked correlator, so their number here is zero.
Each decorated graph $\Gamma$ has weight $1/|\operatorname{Aut}\Gamma|$.
\end{definition}

The mirror geometry fixes a scale for this graph sum.  Integrating
the holomorphic residue three-form of \eqref{per-geometric-residue}
over the vanishing three-sphere gives $w_{\mathrm{van}}$ once its
constant is fixed by $w_{\mathrm{van}}=D+O(D^2)$. Dividing the form
by $\Pi$ gives the normalized period $T=w_{\mathrm{van}}/\Pi$.  The same transverse volume density occurs on both
sides of the mirror calculation.  Its spherical average on the
vanishing cycle gives the geometric period
(Lemma~\ref{per-morse-period}), while its Gaussian moments in the
reduced LG integral determine the unit row.  Proposition~\ref{per-exact-unit}
and Lemma~\ref{per-unit-normalization} identify the physical period $t$ to all orders as the residue
of the reconstructed spectral one-form in \eqref{per-t-residue}.  The full Gamma comparison of
the five rows and the polynomial bidifferential recover the
calibration, the unit translation and the edge in
\eqref{eq:defined-conifold-graph-data}.  Closing an ordinary marked
output by Lemma~\ref{lem:vacuum-closing} then gives the entire
unmarked potential of Definition~\ref{def:conifold-potential}.

To compare with large radius, put $\Lambda=\Pi/I_0$ and let
$F_g^{G\cdot\mathrm{LR}}$ be the unmarked potential obtained from
the large-radius calibration by $G$ and its unit-restoring translation,
using the large-radius canonical metric.  Then
\begin{equation}
 F_g^c=\Lambda^{2g-2}F_g^{G\cdot\mathrm{LR}}.
 \label{eq:scope-volume-scaling}
\end{equation}
Both reconstructions use $R_c=G R_{\mathrm{LR}}$. Since
$\Delta_c=\Lambda^2\Delta_{\mathrm{LR}}$ and
$\mathbf u_c=\Lambda^{-1}\mathbf u_{\mathrm{LR}}$, a connected graph
with $M$ translation markings acquires $\Lambda^{2g-2+M}$ from its
vertices and $\Lambda^{-M}$ from its translations. Here
$\sum_v(2g_v-2+n_v)=2g-2+M$, and the edge weights are the same.
Their product proves \eqref{eq:scope-volume-scaling}. The action on
the calibration and the unit-restoring translation, together with this
change of volume, determines the transformed potential. We then
express it in the coordinate $t$.

\subsubsection{The local spectral datum and the gap}

We specify the spectral representative by its construction.  Its
reference coordinate $v$ lies on $\mathbb P^1$, with reference phase
$x_0=X_5$ and Cauchy bidifferential
$B_0(v,u)=\dd v\,\dd u/(v-u)^2$.  Let $a(D)\in1+D\C[[D]]$ be the
critical-value ratio in Lemma~\ref{per-flattening}, with
$a^{1/2}(0)=1$.  Flatten the phase and transport the five calibrated
one-forms by \eqref{ker-finalforms}.  Write the zeroth, or unit, form
as $\beta_0=r(D,v)\,\dd v$.  Here $r\in\C[v][[D]]$,
$r(0,v)=1$, and $r_*(D)=r(D,0)$ is a formal unit.  Define
\[
 \widehat y(D,v)=\frac1{r_*(D)}\int_0^v r(D,s)\,\dd s,\qquad
 B_D(v,u)=B_0(v,u)+\sum_{j\geq1}D^j b_j(v,u)\,\dd v\,\dd u .
\]
The integral is taken coefficientwise.  The $b_j$ are the unique
symmetric polynomial representatives of the prescribed two-point
difference \eqref{ker-target} for these five forms, as constructed in
Proposition~\ref{ker-polynomial} and Section~\ref{ker-application}.
Recursion uses the local expansions at the five simple zeros $v^5=1$
of $\dd x_0$. At each order in $D$, the same polynomials in the
reference coordinates determine the expansions at all five points
and all pairs of points, subject to the degree bounds below.
The reference curve $\mathbb P^1$ has genus zero. In
$\mathcal F_g(D)=F_g(x_0,\widehat y,B_D)$, the vacuum defined by
the residue closure \eqref{mom-kernel-convention}, $g$ is the
recursion genus, or equivalently the total genus of the contributing
stable graphs. A compact surface carrying actual $x,y,B$ at fixed
nonzero $D$ would be additional data. Its genus is undetermined by
these formal representatives.

On a compact Riemann surface with a chosen $A$-cycle polarization,
the normalized fundamental bidifferential (Bergman kernel) is
symmetric, is holomorphic off the diagonal, and has principal part
$\dd\xi_1\,\dd\xi_2/(\xi_1-\xi_2)^2$ there in a local coordinate
$\xi$. Its $A$-periods vanish in either variable.
For $B_D$, the Cauchy term supplies the local diagonal singularity,
and the regular Taylor coefficients at pairs of recursion points
supply the two-point data of the local graph correspondence.
The global pole and period conditions require a compact curve and
its polarization, as in Section~\ref{sec:xy-toric-statement}.

\begin{theorem}[Conifold gap in the specified period frame]
\label{thm:conifold-gap}
For the frame $(\Pi,J)$ above, the normalized local formal spectral
datum realizing the conifold graph potential is
\[
 \widehat{\mathcal S}_D=
 \left(x_0(v)=\frac{v^4}{4}+\frac1v,\ \widehat y(D,v),\ B_D(v,u)\right).
\]
Its polynomial coefficients satisfy
\[
 \widehat y=v+\sum_{j\geq1}D^jf_j(v),\qquad
 f_j\in v^2\C[v],\quad \deg f_j\leq5j+1,\quad \deg b_j\leq5j-2.
\]
The corresponding physical data have the same bidifferential and
\[
 x=A(D)\epsilon^4 x_0,\qquad y=C(D)\epsilon\widehat y,\qquad
 A=-2a,\quad C=-\frac{i\sqrt5\,a^{1/2}}{2\Pi}r_*,\quad -ACD=t .
\]
For each $g\geq2$, $F_g^c=(-t)^{2-2g}\mathcal F_g(D)$, and the
potential of Definition~\ref{def:conifold-potential} satisfies
\begin{equation}
 F_g^c(t)=\frac{B_{2g}}{2g(2g-2)}t^{2-2g}+H_g(t),
 \qquad H_g\in\C\{t\}.
 \label{eq:main-gap}
\end{equation}
The Bernoulli numbers are defined by
$u/(e^u-1)=\sum_{n\geq0}B_nu^n/n!$, so $B_4=-1/30$.
\end{theorem}

To apply the moment estimate, the local graph data of
\cite[Theorem~4.1]{DOSS} must have common polynomial representatives
with the degree bounds above. Once the physical unmarked potential
has been identified, the estimate and the reference constant give
$\mathcal F_g(D)-C_g\in D^{2g-2}\C[[D]]$ with
$C_g=B_{2g}/(2g(2g-2))$. At each fixed loop order, local stationary
phase bounds the pole of the same calibration. This makes the
fixed-genus graph sum meromorphic, so its formal gap gives the
holomorphic remainder in \eqref{eq:main-gap}.

\subsection{The exact period in the scalar calibration}\label{per-sec-scalar}

Throughout this subsection,
\begin{equation}\label{per-c-delta}
 D=1-5^5q,\qquad \epsilon^5=D,\qquad
 c=\frac{q^{-1/5}}5=(1-D)^{-1/5},\qquad \delta=5(c-1).
\end{equation}
We choose $c$ to equal $1$ at $D=0$. For $\epsilon$ we
continue the branch of $D^{1/5}$ with value $1$ at $q=0$ along
the path used for the large-radius calibration to the chosen
conifold sector. Thus $L=\epsilon^{-1}$ in the saddle formulas below.
We have $\theta=q\partial_q=(D-1)\partial_D$ and $\theta\delta=-c$.

We compare the spherical and Gaussian moments of the common transverse
Morse density to identify the geometric period with the unit residue
to all orders.

\subsubsection{The local geometric period}

Put
\begin{equation}\label{per-f-K}
 Y=\{(y_0,\ldots,y_4)\in(\C^*)^5:\ \prod_i y_i=1\},\qquad
 f_0(y)=\sum_i y_i-5,\qquad
 K(y)=\sum_i\zeta^i\log y_i,
\end{equation}
where logarithms are taken near $y_i=1$, and let
$\Omega_Y=\dd\log y_1\wedge\cdots\wedge\dd\log y_4$.
The Hessian of $f_0$ in these four logarithmic coordinates is the matrix
$I_4+\mathbf1\mathbf1^T$.  It has determinant $5$.
Choose analytic Morse coordinates such that
\begin{equation}\label{per-morse-coordinates}
 f_0=Q(x)=\frac12\sum_{\nu=1}^4x_\nu^2,
 \qquad \Omega_Y=\rho(x)\,\dd x_1\cdots\dd x_4,
 \qquad \rho(0)=\frac1{\sqrt5}.
\end{equation}
The choice of the last square root fixes the orientation normalization below.

\begin{lemma}\label{per-morse-period}
The vanishing-cycle period normalized by $w_{\mathrm{van}}=D+O(D^2)$ is
\begin{equation}\label{per-morse-period-formula}
 w_{\mathrm{van}}
 =\sqrt5\,c\sum_{k\geq0}
 \frac{\delta^{k+1}}{2^k k!(k+1)!}
 (\Delta_x^k\rho)(0).
\end{equation}
The series converges near $D=0$.
\end{lemma}

\begin{proof}
The affine torus of the Dwork quintic
\[
 \sum_{i=0}^4 Z_i^5-5c\prod_{i=0}^4Z_i=0
\]
maps to $Y$ by $y_i=Z_i^5/(\prod_jZ_j)$, and its equation becomes
$f_0(y)=\delta$.  The finite torus quotient is the usual quotient by
the order-$125$ diagonal symmetry group.  Up to a fixed nonzero constant,
the normalized holomorphic residue form is therefore
\begin{equation}\label{per-geometric-residue}
 \Res_{f_0=\delta}
 \frac{\Omega_Y}{1-q^{1/5}\sum_i y_i}
 =5c\,\Res_{f_0=\delta}\frac{\Omega_Y}{\delta-f_0}.
\end{equation}
The constancy of the comparison factor is explicit: in the chart
$Z_0=1$, the logarithmic Jacobian of $(Z_1,\ldots,Z_4)\mapsto
(y_1,\ldots,y_4)$ is $\det(5I_4-\mathbf1\mathbf1^T)=125$.
Writing $P=\prod_i Z_i$ and $Q=\sum_iZ_i^5-5cP$, the pullback of the
rational form on the left is $-625c\,\dd Z_1\cdots\dd Z_4/Q$.
This identifies the local cycle at $y_i=1$ with the geometric vanishing
cycle.  The pullback also identifies the holomorphic-volume frames up to a
constant independent of the deformation.

For this normalization of the residue form, every geometric period is
annihilated by the operator $L_4$ in \eqref{eq:basic-parameters}.  A precise de Rham
calculation is \cite[Section~3, equation~(6); Section~4, equation~(7),
Table~2, and equation~(8)]{Morrison}.  There the form is
$\psi\Omega/Q$, with $\psi=c$, and the base coordinate is
$z_{\mathrm M}=\psi^{-5}=5^5q$.  The quintic row of that table gives
the monic operator
\[
 \theta^4+\frac{z_{\mathrm M}}{z_{\mathrm M}-1}
 \left(2\theta^3+\frac75\theta^2+\frac25\theta+\frac{24}{625}\right)
 =\frac{L_4}{1-z_{\mathrm M}}.
\]
The calculation is modulo exact rational differential forms, so it
applies to every transported cycle, including the Morse vanishing cycle.

In the Morse coordinates \eqref{per-morse-coordinates}, the vanishing
cycle in $Q(x)=\delta$ is represented by $x=\sqrt{2\delta}\,\xi$,
$\xi\in S^3\subset\mathbb R^4$. Under this dilation the volume element
scales as $\delta^2$ and the denominator $\delta-Q(x)$ as $\delta$.
Including the factor $5c$ in \eqref{per-geometric-residue}, we obtain,
up to a constant independent of $\delta$, $c\delta$ times the normalized
spherical average
\[
 \operatorname{av}_{\xi\in S^3}\rho(\sqrt{2\delta}\,\xi)
 =\sum_{k\geq0}
 \frac{\delta^k}{2^k k!(k+1)!}(\Delta_x^k\rho)(0).
\]
For completeness, the odd homogeneous Taylor terms have zero average;
on homogeneous polynomials of degree $2k$, rotational invariance makes
the average a multiple of $\Delta_x^k$.  Evaluation on
$x_1^{2k}$, using
$\operatorname{av}_{S^3}x_1^{2k}=(2k)!/(4^k k!(k+1)!)$, gives the displayed
coefficient after the radius is scaled to $\sqrt{2\delta}$.
Analyticity of $\rho$ implies convergence of the spherical average.
Finally $c(0)=1$, $\delta=D+O(D^2)$ and $\rho(0)=1/\sqrt5$ fix the
remaining constant, giving \eqref{per-morse-period-formula}.
\end{proof}

\subsubsection{Reduction of the Gamma-normalized scalar integral}

We now compute the stationary expansion of
$\mathcal I^{\mathrm{osc}}_\alpha$ for the phase \eqref{per-LG-phase}.
We separate the critical exponential, the Gaussian factor and the
Gamma calibration before carrying out the four transverse integrations.

\emph{The two critical values and the scalar conventions.}
Put $h_\alpha=\zeta^\alpha$, $L=(1-5^5q)^{-1/5}$ and
$L_\alpha=h_\alpha L$.  The critical points are
$x_j=L_\alpha-\zeta^j$.  Write
\[
 U^{\mathrm{LG}}_\alpha=W_q(x_\alpha(q)),\qquad
 u^{\mathrm{can}}_\alpha
   =h_\alpha\int_0^q(L-1)\frac{\dd q}{q}.
\]
The second expression is the canonical coordinate of
\cite[Section~5.1, equation~(12)]{GJR}.  The critical equations and
the envelope theorem give
\[
 \theta U^{\mathrm{LG}}_\alpha=L_\alpha,\qquad
 \theta u^{\mathrm{can}}_\alpha=L_\alpha-h_\alpha,\qquad
 U^{\mathrm{LG}}_\alpha=u^{\mathrm{can}}_\alpha
                    +h_\alpha\log q+\kappa_\alpha.
\]
Here $\kappa_\alpha$ is fixed by the logarithms of the original
phase and their continuation to the chosen sector.  Thus $e^{\kappa_\alpha/z}$ belongs to the critical exponential.
The constant phase associated with the oriented Hessian enters the
amplitude separately.

Denote the scalar five-dimensional Gaussian factor by
$\mathfrak g(z)$.  With compatible branches, set
\[
 \mathfrak g(z)=(-2\pi z)^{5/2},\quad
 \mathcal J_\alpha=\mathfrak g^{-1}\mathcal I^{\mathrm{osc}}_\alpha,\quad
 \chi_\alpha=h_\alpha^{-5/2}=(-1)^\alpha,\quad
 d_\alpha=i\chi_\alpha.
\]
The literal leading stationary amplitude is $d_\alpha$; the
square roots are those fixed in Lemma~\ref{per-unit-normalization}
and \eqref{ker-saddle-signs}.  Thus
$d_\alpha^{-1}e^{-U^{\mathrm{LG}}_\alpha/z}\mathcal J_\alpha$
has constant term one.  The common phase $-i$ used below satisfies
$-id_\alpha=\chi_\alpha$ and is independent of $q,z$.

To keep the overall powers of $z$ explicit, define the source series
by their hypergeometric expressions:
\[
 \begin{split}
 \widetilde I^{\mathrm{hyp}}_\alpha
 &=z\sum_{d\geq0}q^d
 \frac{\prod_{r=0}^{5d-1}(5h_\alpha+rz)}
      {\prod_{r=1}^d((h_\alpha+rz)^5-1)},\\
 I^{\mathrm{std}}_\alpha
 &=z\sum_{d\geq0}q^d
 \frac{\prod_{r=1}^{5d}(5h_\alpha+rz)}
      {\prod_{r=1}^d((h_\alpha+rz)^5-1)}.
 \end{split}
\]
The first is exactly the specialization of
\cite[equation~(23), Remark~7.2]{GJR}; both series start with $z$.
The Euler expression denoted by $I$ in the second part of
\cite[equation~(24)]{GJR} is
\[
 I^E_\alpha:=(h_\alpha+z\theta)\widetilde I^{\mathrm{hyp}}_\alpha
       =h_\alpha I^{\mathrm{std}}_\alpha.
\]
The last equality follows coefficientwise by cancelling the first
and last numerator factors.  In particular the Euler expression
starts with $zh_\alpha$.  To relate these series to the oscillatory integral we must match the
normalization of its saddle expansion.

\emph{The complete scalar normalization.}
At $q=0$ the phase separates into one-variable Gamma integrals.  Their
Stirling series fixes all scalar loop coefficients.  We first compute
the $q$-expansion there and then continue the coefficient germs to
the chosen sector at $D=0$.

Let $C_\alpha(z)$ be precisely the full series in
\cite[Lemma~5.2, equation~(17)]{GJR}:
\[
 \log C_\alpha(z)=\sum_{k\geq1}\frac{B_{2k}z^{2k-1}}{2k(2k-1)}
 \left(\sum_{\beta\ne\alpha}
       \frac1{(h_\alpha-h_\beta)^{2k-1}}
       +\frac1{(-5h_\alpha)^{2k-1}}\right).
\]
In our literal integral convention the normalization is
\[
 C_\alpha(z)e^{-(h_\alpha\log q+\kappa_\alpha)/z}
       d_\alpha^{-1}\mathcal J_\alpha
       =\frac{\widetilde I^{\mathrm{hyp}}_\alpha}{z}.
\]
The overall factor of $z$ is fixed by the leading term of the
hypergeometric series in \cite[Remark~7.2]{GJR}.  Keeping it explicit
allows the Gamma calculation to be compared directly with the Euler
row.

Fix $\alpha$, abbreviate $h=h_\alpha$, and set
$v=(q^{-1}\prod_jx_j)^{1/5}$, eliminating
$x_\alpha=qv^5/\prod_{j\ne\alpha}x_j$.
Here $v$ serves as an integration variable for the large-radius
Gamma calculation.  Below we use $v$ again as a coordinate on the
scaled reference model.

The logarithmic Jacobian is a constant of absolute value $5$, with
its sign included in the fixed orientation.  The phase becomes
\[
 h\log q+\sum_{j\ne\alpha}x_j-v+5h\log v
       +\sum_{j\ne\alpha}(h_j-h)\log x_j
       +\frac{qv^5}{\prod_{j\ne\alpha}x_j}.
\]
At $q=0$ the remaining saddle is nondegenerate, at
$v=5h$, $x_j=h-h_j$.  Its separated Gamma integrals are, with
the transported branches and orientation,
\[
 5z^{5h/z}\Gamma(5h/z)
    \prod_{j\ne\alpha}(-z)^{(h_j-h)/z}
                         \Gamma((h_j-h)/z).
\]
Their complete Stirling expansion is
$d_\alpha\mathfrak g(z)e^{\kappa_\alpha/z}C_\alpha(z)^{-1}$.
Indeed the coefficient of $z^{2k-1}$ in its logarithmic tail is
\[
 \frac{B_{2k}}{2k(2k-1)}
 \left((5h)^{1-2k}+\sum_{j\ne\alpha}(h_j-h)^{1-2k}\right)
       =-[z^{2k-1}]\log C_\alpha(z)
\]
for every $k\geq1$.  The exponential constant is
\[
 \kappa_\alpha=5h\log(5h)
       +\sum_{j\ne\alpha}(h_j-h)\log(h-h_j),
\]
with the induced logarithms; the linear Stirling terms cancel.
The square-root prefactor uses
$\prod_{j\ne\alpha}(h-h_j)=5h^4$ and equals
$d_\alpha=i h^{-5/2}$ in our orientation.

Expanding the last term of the phase gives, at order $q^d$, a
factor $v^{5d}\prod_{j\ne\alpha}x_j^{-d}/(d!z^d)$.
Gamma recurrence, or integration by parts for these stationary
moments, gives its ratio to the $q^0$ term as
\[
 \frac{\prod_{r=0}^{5d-1}(5h+rz)}
 {z^d d!\prod_{j\ne\alpha}\prod_{r=1}^d(h-h_j+rz)}
 =\frac{\prod_{r=0}^{5d-1}(5h+rz)}
        {\prod_{r=1}^d((h+rz)^5-1)}.
\]
The saddle is nondegenerate at $q=0$ in these coordinates, so we
may extract each $q^d$ coefficient under stationary integration.
After cancelling $q^{h_\alpha/z}e^{\kappa_\alpha/z}$, this proves
the normalization identity in $\C((z))[[q]]$ with the full Stirling
series. Since $u_\alpha^{\mathrm{can}}=O(q)$, we can multiply both
sides in this ring by $e^{-u_\alpha^{\mathrm{can}}/z}$ to remove the
remaining critical exponential. We then continue the resulting
amplitude coefficients along the chosen path to the conifold sector,
one loop order at a time.

For the Euler derivative we use the normalization identity before
this last cancellation. Since $C_\alpha,d_\alpha,\kappa_\alpha$ are
independent of $q$, we obtain
\[
 z\theta(d_\alpha^{-1}\mathcal J_\alpha)
 =C_\alpha^{-1}e^{(h_\alpha\log q+\kappa_\alpha)/z}
       \frac{I^E_\alpha}{z}.
\]
The row scalar is $\mathfrak s_\alpha=-i z\theta\mathcal J_\alpha$.
Lemma~\ref{per-unit-normalization} will identify all five rows
obtained from this scalar with the already specified calibration.
We now return to the conifold sector with the scalar normalization
fixed.  A change of variables separates the longitudinal coordinate
from four transverse directions.  Stationary integration in those
directions leaves the one-form amplitude needed for the spectral
construction.

Make the change of variables $x_i=u y_i$ with $\prod_i y_i=1$, and set
$w=u^{-1}$.  Since $\sum_i\zeta^i=0$,
\begin{equation}\label{per-phase-first-reduction}
 W_q=\frac{f_0(y)-\delta}{w}+K(y).
\end{equation}

The coordinate $w$ and the four independent coordinates of $Y$ still
account for all five variables.  The nondegenerate transverse Hessian
allows us to integrate along $Y$ at fixed $w$.

The analytic parametric Morse lemma gives coordinates $\xi$ such that
\[
 Q(x)+wK(x)=P(w)+\frac12\sum_{\nu=1}^4\xi_\nu^2.
\]
Write $V(w)=P(w)/w$ and
\begin{equation}\label{per-reduced-X}
 X(w,\delta)=-\frac\delta w+V(w).
\end{equation}

The Morse change makes the transverse phase exactly quadratic.  Its
Jacobian places the higher-order information in the transformed
volume density, whose Gaussian moments supply every coefficient
$a_k$ of the reduced formal amplitude.

The transverse
critical equations, with the constraint $\prod y_i=1$, give
\begin{equation}\label{per-transverse-critical}
 y_i=A(w)-w\zeta^i,\qquad A(w)^5=1+w^5,\qquad A(0)=1.
\end{equation}
The envelope theorem applied to \eqref{per-phase-first-reduction} yields
\begin{equation}\label{per-X-derivative}
 X'(w,\delta)=\frac\delta{w^2}
 -\frac5{w^2}\big((1+w^5)^{1/5}-1\big),
\end{equation}
and hence
\begin{equation}\label{per-V-series}
 V(w)=-5\sum_{m\geq1}
 \frac{\binom{1/5}{m}}{5m-1}w^{5m-1}
 =-\frac{w^4}{4}+\frac{2w^9}{45}-\frac{3w^{14}}{175}+\cdots.
\end{equation}
In particular $V\in w^4\C\{w^5\}$.
The leading balance already explains the appearance of the reference
phase $X_5$.  Indeed,
\[
 X(w,\delta)=-\frac{\delta}{w}-\frac{w^4}{4}+O(w^9),
 \qquad \delta(D)=D+O(D^2),\qquad D=\epsilon^5.
\]
Temporarily putting $w=\epsilon v$ gives
\[
 \epsilon^{-4}X(\epsilon v,\delta(D))
 =-\frac{\delta(D)/D}{v}-\frac{v^4}{4}+O(D)
 =-\left(\frac1v+\frac{v^4}{4}\right)+O(D).
\]
The remainder $O(D)$ is taken coefficientwise among Laurent
expressions in $v$.  The balance of the pole and quartic terms
explains both the model $-X_5$ and the weights $(1,5,4)$ of
$(w,\delta,z)$: the leading phase has weight four, and the
integration-by-parts operator below raises weight by at least four.

The saddle equation \eqref{per-X-derivative} gives
$1+w^5=c^5$, hence $w^5=Dc^5$.  In geometric root order the five
saddles are $w^{(j)}=\epsilon c\,\zeta^j$ for $0\leq j\leq4$.
They coalesce at $w=0$ on the original scale and separate at the
fixed fifth roots upon writing $v=w/(\epsilon c)$.  For the canonical
column $\alpha$, differentiation of the critical value gives
$c/w=L_\alpha=\zeta^\alpha/\epsilon$.  Thus this column corresponds
to $j\equiv-\alpha\pmod5$, or $v=\zeta^{-\alpha}$, as in
\eqref{ker-saddle-signs}.  Lemma~\ref{per-flattening} determines
the full formal phase in this scaled coordinate.

The rescaling here has a feature in common with the auxiliary family
of Section~\ref{sec:local} and the toric neck of Section~\ref{sec:toric}.
In each case the approaching critical points occupy
distinct positions in the reference coordinate, and the spectral
one-form carries a vanishing scalar factor. In
Lemma~\ref{mom-vanishing} that factor is $\rho$ in an auxiliary
family used to compute reference moments. Here the five saddles
come from the reduced LG phase, and restoring the physical scale
gives $y\,\dd x=-t\,\widehat y\,\dd x_0$ in
Theorem~\ref{thm:conifold-gap}. On the toric curve the two points
come from the smoothing of an ordinary node. Its uniformization
\eqref{eq:xy-toric-uniformization} extracts a factor of order
$\epsilon^2$ from the odd one-form on the neck.

In logarithmic coordinates on $Y$, the transverse Hessian at
\eqref{per-transverse-critical} has determinant
\[
 \left(\prod_i y_i\right)\sum_i\frac1{y_i}
 =5A(w)^4.
\]
The four transverse Gaussian integrations thus give a scalar amplitude
\begin{equation}\label{per-transverse-amplitude}
 \sum_{k\geq0}z^k w^k a_k(w),\qquad
 a_0(w)=\frac1{\sqrt5(1+w^5)^{2/5}},
 \qquad a_k\in\C\{w^5\}.
\end{equation}
Each coefficient $a_k$ is a convergent germ in $w$ at fixed $k$.
The sum in $z$ is a stationary-phase series.

To see the
root character, cyclically permute the five $y_i$.  This preserves $f_0$
and $\Omega_Y$, multiplies $K$ by a fifth root of unity, and is compensated
by the inverse fifth-root change in $w$.  The Gaussian parameter is
$zw$ and is held fixed.  Thus each coefficient $a_k$ is invariant under
$w\mapsto\zeta w$.
At $w=0$, the ordinary Gaussian expansion in the fixed Morse coordinates
\eqref{per-morse-coordinates} gives
\begin{equation}\label{per-ak-zero}
 a_k(0)=\frac{(-1)^k}{2^k k!}(\Delta_x^k\rho)(0).
\end{equation}
The first coefficient can be checked without choosing explicit Morse
coordinates.  At $w=0$, use five logarithmic variables $\ell_i$ subject
to $\sum_i\ell_i=0$.  Their constrained inverse Hessian is
$C_{ij}=\delta_{ij}-1/5$.  The quartic and paired-cubic Wick contractions
give
\[
 \frac{a_1(0)}{a_0(0)}
 =\frac18\sum_iC_{ii}^2
 -\frac18\sum_{i,j}C_{ii}C_{jj}C_{ij}
 -\frac1{12}\sum_{i,j}C_{ij}^3
 =\frac18\frac{16}5-0-\frac1{12}\frac{12}5=\frac15.
\]

The longitudinal measure can also be tracked without approximation.
The coordinate Jacobian is
\[
 \bigwedge_{i=0}^4\dd\log x_i
 =5\,\dd\log u\wedge\Omega_Y
 =-5\frac{\dd w}{w}\wedge\Omega_Y.
\]
Since $\theta W_q=c/w$, the positive Euler derivative contributes
another factor $c/w$.  The four Gaussian factors contribute
$(-2\pi z)^2w^2$.

Their product with the longitudinal Jacobian is
\[
 \left(-5\frac{\dd w}{w}\right)\frac{c}{w}
 (-2\pi z)^2w^2=-5c(-2\pi z)^2\dd w.
\]
The powers of $w$ cancel. The Jacobian factor $-5$ combines with
$-i$ in $\mathfrak s_\alpha=-iz\theta\mathcal J_\alpha$ to give $5i$.
We place this scalar outside the Gaussian transform in
\eqref{per-F-calibration}. After removing the transverse Gaussian
factor and dividing by $\Pi$, we are left with the amplitude
\begin{equation}\label{per-longitudinal-amplitude}
 \frac c\Pi\sum_{k\geq0}z^kw^ka_k(w)\,\dd w.
\end{equation}

\subsubsection{A representative independent of the loop variable}

For a holomorphic function $f$ whose indicated primitive exists, put
\begin{equation}\label{per-L-operator}
 \mathcal L_\delta f
 =-X'(w,\delta)\int_0^w f(s)\,\dd s.
\end{equation}
Stationary integration by parts gives
\begin{equation}\label{per-IBP}
 \int e^{X/z}zf(w)\,\dd w
 =\int e^{X/z}\mathcal L_\delta f(w)\,\dd w.
\end{equation}
This identity holds for the formal stationary functional at each
nondegenerate saddle.

Indeed, if $F(w)=\int_0^wf(s)\,\dd s$, then
\[
 z\,\dd(e^{X/z}F)=e^{X/z}(zf+X'F)\,\dd w.
\]
Its formal stationary integral is zero, giving \eqref{per-IBP}.
Iterating this equality of stationary classes absorbs the explicit
powers of $z$ into a single one-form representative.  Its Gaussian
transform will carry the loop dependence.  At $w=0$ the same
construction singles out a convergent specialization that we can
compare with the geometric period.

\begin{proposition}\label{per-exact-unit}
The series
\begin{equation}\label{per-phi-definition}
 \phi(w,\delta)=\sum_{k\geq0}
 \mathcal L_\delta^k\bigl(w^ka_k(w)\bigr)
\end{equation}
is an element of $\C[[\delta,w^5]]$. The one-form
$\frac c\Pi\phi(w,\delta)\,\dd w$ represents the full amplitude
\eqref{per-longitudinal-amplitude} under stationary integration
at each saddle. Moreover,
\begin{equation}\label{per-exact-period}
 w_{\mathrm{van}}=\sqrt5\,c\delta\phi(0,\delta).
\end{equation}
\end{proposition}

\begin{proof}
Give $w,\delta,z$ weights $1,5,4$.  Equation
\eqref{per-X-derivative} shows that $\mathcal L_\delta$ raises the weight
of a monomial by at least $4$.  Starting from $w^ka_k(w)$, each of its
first $k$ applications is defined by a holomorphic primitive: after
$j\leq k$ applications the smallest possible exponent of $w$ is $k-j$.
The $k$th summand consequently has no negative power of $w$ and has
weight at least $5k$.  This proves existence in the weighted completion,
and the root character in \eqref{per-transverse-amplitude} proves that
all powers of $w$ are divisible by five.  Applying
\eqref{per-IBP} $k$ times gives the stationary identity for the
$k$th summand after removing the common factor $c/\Pi$.
More precisely, for the normalized Gaussian functional introduced in
\eqref{per-Gaussian-transform},
\[
 \mathcal G_X\!\left(
 \mathcal L_\delta^k(w^ka_k(w))\,\dd w\right)
 =z^k\mathcal G_X\!\left(w^ka_k(w)\,\dd w\right).
\]
Consequently the coefficient of loop degree $m$ receives contributions
only from $k\leq m$.  After $w=\epsilon cv$, the left-hand series is
also well defined $D$-adically by the weight estimate.  These two finiteness properties justify the comparison in the formal
loop and $D$-adic expansions.

Only the repeated $-\delta w^{-2}$ part of $-X'$ can contribute at $w=0$.
Indeed, every use of the remaining part raises the $w$ exponent rather
than lowering it by one.  Thus
\[
 \phi(0,\delta)=\sum_{k\geq0}
 \frac{(-\delta)^k}{(k+1)!}a_k(0),
\]
and substitution of \eqref{per-ak-zero} gives
\[
 \delta\phi(0,\delta)=\sum_{k\geq0}
 \frac{\delta^{k+1}}{2^k k!(k+1)!}(\Delta_x^k\rho)(0).
\]
Lemma~\ref{per-morse-period} proves \eqref{per-exact-period}.
\end{proof}

\newpage
\subsection{The conifold cyclic frame}\label{per-sec-frame}

\subsubsection{Scalar factorization and its pairing}

The saddle index specifies a column, one for each of the five
scalar solutions.  The row index records a successive differentiation
of each solution.  Two operators enter the construction.  The
fourth-order equation for the periods factors in the chosen frame
and has a concomitant controlling the pairing.  The fifth-order
equation for the Euler-twisted scalar solution then closes the rows.

The geometric periods satisfy $L_4f=0$ by the de Rham calculation
in Lemma~\ref{per-morse-period}.  The operator $L_4$ of
\eqref{eq:basic-parameters} has the self-adjoint expression

\begin{equation}\label{per-self-adjoint}
 L_4=\theta^2D\theta^2-\frac25\theta(1-D)\theta
 -\frac{24}{625}(1-D),\qquad \theta^*=-\theta.
\end{equation}

The adjoint is formal, with no complex conjugation.  To check the
operator identity one must move all differentiations to the right,
using $\theta\circ M_f=M_f\circ\theta+M_{\theta(f)}$, where
$M_f$ denotes multiplication by $f$.  Indeed
\[
 \prod_{k=1}^4(5\theta+k)
 =625\theta^4+1250\theta^3+875\theta^2+250\theta+24,
\]
so the normal-ordered coefficients of $L_4$ are
\[
 D\theta^4-2(1-D)\theta^3-\frac75(1-D)\theta^2
 -\frac25(1-D)\theta-\frac{24}{625}(1-D).
\]
Since $\theta D=D-1$, expansion of $\theta^2D\theta^2$ and
$\theta(1-D)\theta$ gives exactly these coefficients.
With primes denoting $\theta$ derivatives, define its Lagrange concomitant
by
\begin{equation}\label{per-concomitant}
 \begin{split}
 \mathcal C(f,g)={}&D(fg'''-f'''g-f'g''+f''g')\\
 &+(\theta D)(fg''-f''g)
 -\frac25(1-D)(fg'-f'g).
 \end{split}
\end{equation}
Direct differentiation gives
\begin{equation}\label{per-lagrange-identity}
 \theta\mathcal C(f,g)=fL_4g-(L_4f)g.
\end{equation}

For the fixed period frame of \eqref{eq:flat-conifold-coordinate}, put
\begin{equation}\label{per-T-J-K}
 K=D\Pi^2J^2=I_{2,2}^{-1}.
\end{equation}

\begin{lemma}\label{per-factorization}
One has $\mathcal C(\Pi,w_{\mathrm{van}})=0$ and
\begin{equation}\label{per-factorization-formula}
 L_4=\Pi^{-1}\theta J^{-1}\theta
 (D\Pi^2J^2)\theta J^{-1}\theta\Pi^{-1}.
\end{equation}
\end{lemma}

\begin{proof}
Geometrically, a log-free period is fixed by the Picard--Lefschetz
transvection along the vanishing cycle.  The concomitant gives the
orthogonality directly in our normalization.  The Morse calculation gives

\begin{equation}\label{per-van-first-terms}
 w_{\mathrm{van}}=D+\frac7{10}D^2+O(D^3),
 \qquad w_{\mathrm{van}}'(0)=-1,
 \qquad w_{\mathrm{van}}''(0)=\frac25.
\end{equation}
For example, the first stationary coefficient is
$a_1(0)=1/(5\sqrt5)$, so \eqref{per-exact-period} immediately gives
the coefficient $7/10$. At $D=0$, \eqref{per-concomitant} reduces to
$(\theta D)\Pi w_{\mathrm{van}}''-\tfrac25\Pi w_{\mathrm{van}}'
=(-1)(2/5)-(2/5)(-1)=0$, since $w_{\mathrm{van}}(0)=0$.
Both arguments solve $L_4f=0$, so \eqref{per-lagrange-identity} makes
this value constant.

Set $A=\theta J^{-1}\theta\Pi^{-1}$.  The right side of
\eqref{per-factorization-formula} is $B_4=A^*KA$.
With $p=\Pi^{-1}$ and $j=J^{-1}$, write
$A=a_A\theta^2+b_A\theta+(jp')'$, where $a_A=jp$ and
$b_A=j'p+2jp'$.  Its leading coefficient gives $Ka_A^2=D$ for $B_4$.
In a self-adjoint fourth-order operator the coefficient of $\theta^3$
equals $2\theta(a_4)$ when $a_4$ is the leading coefficient. Moving
multipliers to the left in the adjoint gives $4\theta(a_4)-a_3=a_3$.
Thus $B_4-L_4$ has order at most two.

Also $A\Pi=0$ and $Aw_{\mathrm{van}}=\theta(J^{-1}\theta T)=0$.
The concomitant of $B_4$ vanishes on this pair: integration by parts gives
\[
 fA^*h-(Af)h
 =\theta\bigl(f(a_Ah)'-f'a_Ah-fb_Ah\bigr),
\]
and antisymmetrizing with $h=KAg$ makes every term contain $Af$, $Ag$,
or their derivatives. Write the self-adjoint difference as
$b\theta^2+(\theta b)\theta+d$.  Its concomitant on the
two functions is
\[
 b\bigl(\Pi\theta w_{\mathrm{van}}-(\theta\Pi)w_{\mathrm{van}}\bigr)
 =b\Pi^2J.
\]
Both concomitants vanish and $\Pi^2J$ is a unit, so $b=0$.
Applying the difference to $\Pi$ then gives $d=0$.
\end{proof}

The positive Euler-twisted scalar solution $s(q,z)$ satisfies
\begin{equation}\label{per-scalar-fifth-order}
 (z^5\theta L_4-1)s=0.
\end{equation}
This can be read directly from the hypergeometric mirror solution, and
fixes the scalar operator independently of any normalization convention.
For a fixed point $h$ with $h^5=1$, the coefficients of
\[
 q^{h/z}\sum_{d\geq0}q^d
 \frac{\prod_{r=1}^{5d}(5h+rz)}
 {\prod_{r=1}^{d}((h+rz)^5-1)}
\]
satisfy the recurrence associated to
\[
 (z\theta)^5-1-q\prod_{r=1}^5(5z\theta+rz).
\]
This operator is $z^5\theta L_4-1$.  Multiplication by the Gamma factor
and the fixed scalar normalization does not change it, since those
factors are independent of $q$.

For a scalar function $s$, denote the $i$th scalar row by
$\alpha_i(s)=U_i s$, with $U_i$ as in \eqref{eq:frame-jet-operators}.
Lemma~\ref{per-factorization} identifies the fourth derivative row,
\begin{equation}\label{per-fourth-row}
 \alpha_4(s)=z^4L_4s.
\end{equation}
For a solution of \eqref{per-scalar-fifth-order} the final row thus
closes the system with the fifth coefficient
\begin{equation}\label{per-cyclic-coefficients}
 z\theta\alpha_4(s)=s=I_{5,5}\alpha_0(s),\qquad I_{5,5}=\Pi .
\end{equation}

\begin{proposition}
\label{per-frame-pairing}
The cyclic frame \eqref{eq:frame-jet-operators} is obtained from the original
Gamma-normalized formal-quintic calibration by an explicit symplectic
change of frame.  In particular it has no new diagonal calibration
ambiguity.
\end{proposition}

\begin{proof}
In this proof and in the Gaussian dictionary below,
$\eta_{\mathrm{flat}}$ denotes the physical flat pairing: its entries are
$5$ when $i+j=3$ or $(i,j)=(4,4)$, and zero otherwise.
This notation distinguishes it from any rescaled reference pairing
used for the five monomial Gaussian forms.
For two scalar functions $f,g$, evaluated at $z,-z$ respectively,
telescoping in \eqref{eq:frame-jet-operators} gives
\begin{equation}\label{per-pairing-identity}
 \begin{split}
 &\sum_{i+j=3}\alpha_i(f;z)\alpha_j(g;-z)
   +\alpha_4(f;z)\alpha_4(g;-z)\\
 &\hspace{1cm}=-z^3\mathcal C(f,g)+z^8(L_4f)(L_4g).
 \end{split}
\end{equation}
The sum over $i+j=3$ is $-z^3$ times the concomitant of the factorized
operator.  The last term uses \eqref{per-fourth-row}.
The right side is independent of $\Pi,J$.

Here $\mathcal C$ pairs scalar functions, while the left side pairs
their five row vectors at opposite loop parameters.  The subsequent
change by $\Psi$ expresses this row pairing in canonical coordinates.
For the constancy check, the fifth-order equations give
$\theta L_4 f=z^{-5}f$ and $\theta L_4 g=-z^{-5}g$;
the derivative of $z^8(L_4f)(L_4g)$ is therefore
$z^3(fL_4g-(L_4f)g)$, cancelling the concomitant derivative.
Consequently the constant pairing is inherited from the original
Gamma-normalized scalar solutions.

Up to the common factor $1/5$, the left side is the flat inverse pairing
in \cite[Section~5.1]{GJR}.

The same factorization applies at large radius. The periods
$I_0$ and $I_0T_{\mathrm{LR}}=I_0\log q+I_1$ solve $L_4f=0$, so
their concomitant is constant by \eqref{per-lagrange-identity}.
Since $I_0=1+O(q)$ and $I_1=O(q)$, each term of
\eqref{per-concomitant} tends to zero as $q\to0$.
Thus the concomitant vanishes. Since
$I_0^2J_{\mathrm{LR}}=1+O(q)$ is a unit, the argument of
Lemma~\ref{per-factorization} gives the large-radius factorization
and hence \eqref{per-pairing-identity} for the large-radius rows.

In the frame of \eqref{eq:cyclic-frame-factors}, the normalizing
multipliers of \eqref{eq:frame-jet-operators} become
\begin{equation}\label{per-normalized-factors}
 (m_0,m_1,m_2,m_3,m_4)
 =\left(\Pi\epsilon,\Pi J\epsilon^2,
 \frac{\epsilon^{-2}}{\Pi J},\frac{\epsilon^{-1}}\Pi,1\right).
\end{equation}
In the jet matrix $M_{\Pi,J}$, each differentiation of a period
coefficient introduces a power of $z$.  Thus its $(i,j)$ entry is
$z^{i-j}a_{ij}(q)$ for $j\leq i$, and zero for $j>i$.
Its diagonal entries $\epsilon^{i+1}$ agree with those of the continued
large-radius jet matrix.  Their ratio $\mathsf N$ in
\eqref{eq:defined-conifold-calibration} is therefore lower triangular,
polynomial in $z$, and satisfies $\mathsf N(D,0)=I$ on the punctured
$D$-sector.

The diagonal normalization $m_i$ preserves the flat pairing because
$m_0m_3=m_1m_2=m_4^2=1$.  Equation~\eqref{per-pairing-identity} therefore
proves $\mathsf N(z)^T\eta_{\mathrm{flat}}^{-1}\mathsf N(-z)=\eta_{\mathrm{flat}}^{-1}$.
Conjugation by the constant normalized-flat-to-canonical transition
matrix $\Psi_{\mathrm{nf}}=\Psi$ gives the symplectic left factor of
$R_{\mathrm{LR}}$ in \eqref{eq:defined-conifold-calibration}. It changes
the flat rows of the same Gamma-normalized saddle columns. The volume
normalization multiplies the canonical unit by $\Pi_{\mathrm{LR}}/\Pi$.
Its inverse squared components therefore give the $\Delta_\alpha$ of
\eqref{eq:defined-conifold-metric}.

\end{proof}

\subsubsection{One-form representatives and the fixed marginal residue}

We use $\alpha_i$ without a scalar argument for a one-form whose
oscillatory integral realizes the scalar row $\alpha_i(s)=U_i s$
in the chosen normalization.  For the zeroth
row Proposition~\ref{per-exact-unit} gives

\begin{equation}\label{per-unit-form}
 \alpha_0=\frac c\Pi\phi(w,\delta)\,\dd w.
\end{equation}
Since $\theta X=c/w$, the reduced Gauss--Manin operator is
\begin{equation}\label{per-GM}
 \nabla=z\theta+\frac c w.
\end{equation}
Here $\theta$ differentiates at fixed $w$.  Applying $z\theta$ to
$e^{X/z}f\,\dd w$ gives $e^{X/z}(z\theta f+(\theta X)f)\,\dd w$,
which explains the term $c/w$.
The null forms for stationary integration are the twisted exact forms
\[
 d_{X,z}h=(z\partial_wh+X'h)\,\dd w,
 \qquad e^{X/z}d_{X,z}h=z\,\dd(e^{X/z}h).
\]
An ordinary exact form $\dd h$ need not be null.  Compatibility with
the quotient follows from the explicit commutator
\[
 [z\theta+\theta X,z\partial_w+X']
 =z(\theta X'-\partial_w\theta X)=0.
\]
Thus $\nabla d_{X,z}h=d_{X,z}(\nabla h)$, and
\eqref{eq:frame-jet-operators} is represented by replacing $z\theta$ with
$\nabla$ and reducing by \eqref{per-IBP}.  This makes the successive
row construction independent of the chosen stationary representatives.

\begin{lemma}\label{per-constant-residue}
There are representatives of the form
\begin{equation}\label{per-holomorphic-rows}
 \begin{aligned}
 \alpha_0&=f_0(w^5,D)\,\dd w,\\
 \alpha_1&=\left(-\frac1{\sqrt5w}+w^4f_1(w^5,D)\right)\dd w,\\
 \alpha_2&=w^3f_2(w^5,D)\,\dd w,\qquad
 \alpha_3=w^2f_3(w^5,D)\,\dd w,\qquad
 \alpha_4=wf_4(w^5,D)\,\dd w,
 \end{aligned}
\end{equation}
with $f_i\in\C[[D,w^5]]$.
\end{lemma}

\begin{proof}
Write $\alpha_0=f(w,D)\,\dd w$.  Replacing $z\theta f$ with
$\mathcal L_\delta(\theta f)$ shows that
\[
 \Res_{w=0}\alpha_1
 =\frac{cf(0,D)-\delta\theta f(0,D)}J
 =-\frac{\theta(\delta f(0,D))}J.
\]
Proposition~\ref{per-exact-unit} says
$\delta f(0,D)=T/\sqrt5$.  Consequently
\begin{equation}\label{per-marginal-residue}
 \Res_{w=0}\alpha_1=-\frac1{\sqrt5}.
\end{equation}
The regular part starts at $w^4$ by the root character.  Since the
residue is constant, $\theta\alpha_1$ has a power-series primitive.
This is precisely what the next application of $\mathcal L_\delta$
requires.

Before reduction the only pole in
$\alpha_2=K\nabla\alpha_1$ is a multiple of $D\,\dd w/w^2$.
The identity
\[
 \frac\delta{w^2}\,\dd w=\dd X-V'(w)\,\dd w
\]
removes this pole, because $\dd X=d_{X,z}1$ is twisted exact and $D/\delta$ is a unit.
More explicitly, its polar coefficient is
$-Kc/(\sqrt5w^2)$; multiplying the displayed identity by
$-Kc/(\sqrt5\delta)$ is allowed since $K/\delta$ is holomorphic.
The term that remains involves $V'=O(w^3)$.  The remaining
terms begin with $w^3$ and have the stated root character.  For a form
beginning with $w^m$, $m\geq1$, both $c/w$ multiplication and
$\mathcal L_\delta\theta$ yield forms beginning with $w^{m-1}$.
The last two differentiations are therefore holomorphic and give the
last two rows of \eqref{per-holomorphic-rows}.
\end{proof}

In the DOSS coordinate $x-x_\alpha=s_\alpha^2$, the slope of $y$
sets the vertex metric and its higher odd coefficients supply the
unit translation \cite[Section~3.3 and Theorem~4.1]{DOSS}.  The
slope fixes a constant in $\dd y$.  To identify \emph{all} the unit
coefficients we compare the complete five-row matrix with $R_c$,
then apply the resulting identity to the unit row.  Finally the
residue at the origin recovers the exact period, which will set the
physical scale.  The regular even coefficients of the bidifferential
supply the remaining datum, the edge.  We construct that
bidifferential in Section~\ref{ker-section}.

\begin{lemma}\label{per-unit-normalization}
Put $x_{\mathrm{TR}}=2X$, use the local coordinate
$s_\alpha^2=x_{\mathrm{TR}}-x_{\mathrm{TR}}(w_\alpha)$, and choose the
Gaussian square roots compatibly with \eqref{eq:defined-conifold-metric}.
Then the DOSS spectral form is
\begin{equation}\label{per-dy}
 \dd y=-\frac{5i}{2}\alpha_0.
\end{equation}
With $y(0)=0$ it satisfies
\begin{equation}\label{per-t-residue}
 \Res_{w=0}y\,\dd x_{\mathrm{TR}}
 =-i\sqrt5\frac{w_{\mathrm{van}}}\Pi=t.
\end{equation}
\end{lemma}

\begin{proof}
\emph{Slope and metric.}
At the saddle labeled by the root $1$,
\begin{equation}\label{per-critical-normalizations}
 w_c=\epsilon c,\qquad
 \phi(w_c,\delta)=\frac1{\sqrt5c^2},\qquad
 \frac{\dd s}{\dd w}(w_c)=\frac{i\sqrt5\epsilon}{c}.
\end{equation}
The first and third identities follow from
\eqref{per-X-derivative}. For the middle identity substitute
$w_c=\epsilon c$ and $\delta=5(c-1)$ in the formal expansion
\eqref{per-phi-definition} on the root cover. The $k$th summand has
weight at least $5k$. The outer factor $X'$
in every positive-$k$ term vanishes under this substitution, leaving
$a_0(w_c)$ from \eqref{per-transverse-amplitude}.
Thus
\[
 \left.\frac{\alpha_0}{\dd s}\right|_{w_c}
 =\frac1{5i\Pi\epsilon}=\frac1{5i\sqrt{\Delta_0}}.
\]
The other saddles follow by the root character, with
$w_\alpha=\epsilon c\,\zeta^{-\alpha}$ in canonical column order.  The DOSS convention
$x-x_\alpha=s_\alpha^2$ requires
$(\dd y/\dd s_\alpha)(0)=-1/(2\sqrt{\Delta_\alpha})$;
see \cite[equations~(3-1), (4-3)]{DOSS}.  This fixes the constant in
\eqref{per-dy}.

To specify the loop convention at every order, define
\begin{equation}\label{per-Gaussian-transform}
 \mathcal G_{X,\alpha}(\gamma)(z)
 =\frac{e^{-X(w_\alpha)/z}}{\sqrt{-2\pi z}}
 \int_{\Gamma_\alpha}e^{X/z}\gamma,
 \qquad [z^0]\mathcal G_{X,\alpha}(\gamma)
 =\left.\frac\gamma{\dd s_\alpha}\right|_{w_\alpha}.
\end{equation}
Since $X-X(w_\alpha)=s_\alpha^2/2$, this is a Gaussian of variance $-z$.

If $\gamma=(\sum_{j\geq0}c_js_\alpha^j)\,\dd s_\alpha$, odd
terms integrate to zero and integration by parts gives
$\langle s^{2k}\rangle=-(2k-1)z\langle s^{2k-2}\rangle$.
Starting with $\langle1\rangle=1$ gives
\[
 \mathcal G_{X,\alpha}(\gamma)
 =\sum_{k\geq0}(2k-1)!!(-z)^k c_{2k}.
\]
These double factorials are therefore the same coefficients that
appear in the DOSS unit series, with the loop sign displayed explicitly.
For the formal one-forms of \eqref{per-holomorphic-rows}, the
scaled coordinate $w=\epsilon cv$ places each saddle at
$v=\zeta^{-\alpha}$. Expanding there on the root cover and taking
the Gaussian moments defines the formal matrix
$F^{\mathrm{osc}}=F\in\operatorname{Mat}_5(\C((\epsilon))[[z]])$
with entries
\begin{equation}\label{per-F-calibration}
 F_{i\alpha}(z)=5i\,\mathcal G_{X,\alpha}(\alpha_i)(z).
\end{equation}
The longitudinal Jacobian and Euler insertion in
\eqref{per-longitudinal-amplitude} give $-5c$ before period
normalization. The factor $-i$ in the scalar
$\mathfrak s_\alpha=-iz\theta\mathcal J_\alpha$ thus gives the
$5i$ in \eqref{per-F-calibration}, with the square roots fixed by the
oriented logarithmic Hessian of $W_q$, whose determinant is $-1$.
At the saddle labeled by $1$,
$5i\,m_0(\alpha_0/\dd s)(w_c)=1$, since $m_0=\Pi\epsilon$.

\emph{From the scalar solution to the specified five-row matrix.}
Fix the punctured conifold sector $S$ with the chosen branch
$\epsilon^5=D$, continued logarithms and oriented Gaussian square
roots. Start with the stationary expansion of the original
five-variable scalar and form the normalized rows
\[
 \mathfrak s_\alpha=-iz\theta\mathcal J_\alpha,\qquad
 \mathcal F^{\mathrm{an}}_{i\alpha}
     =m_i e^{-U_\alpha^{\mathrm{LG}}/z} U_i\mathfrak s_\alpha
 \qquad (0\le i,\alpha\le4).
\]
The operators $U_i$ in \eqref{eq:frame-jet-operators} act before
removal of the full critical exponential. On the chosen logarithmic
branches the reduced phase has critical value $X(w_\alpha)=U^{\mathrm{LG}}_\alpha$.
At each nonzero $D$ in
$S$ the saddles are nondegenerate. Each loop coefficient is a finite
sum of Gaussian contractions of analytic jets there, so
$\mathcal F^{\mathrm{an}}\in\operatorname{Mat}_5(\mathcal O(S)[[z]])$,
where $\mathcal O(S)$ denotes the holomorphic functions on $S$.
Here $z$ is formal.

First use the large-radius operators $U_i^{\mathrm{LR}}$.
Put $E_\alpha=I^E_\alpha/z$ and form the five candidates
\[
 S^{\mathrm{cand}}_{i\alpha}
 =\chi_\alpha e^{-h_\alpha\log q/z}
     U_i^{\mathrm{LR}}
       \bigl(e^{h_\alpha\log q/z}E_\alpha\bigr).
\]
The hypergeometric coefficient recurrence gives
\eqref{per-scalar-fifth-order} for the scalar in parentheses.
The cyclic equations, including
$z\theta U_4^{\mathrm{LR}}s=I_0U_0^{\mathrm{LR}}s$, therefore
give all five equations (15) of \cite[Lemma~5.2]{GJR}.
At $q=0$ all the cyclic factors are one, so the complete initial
values are
\[
 S^{\mathrm{cand}}_{i\alpha}(0,z)
   =\chi_\alpha h_\alpha^{i+1}=h_\alpha^{i-3/2}.
\]
They equal the initial values of GJR's $S$-matrix in its fixed
normalized-canonical columns at $q=0$; see its Section~4.1 and
the basis conversion in the proof of Lemma~5.3.  These columns
must be distinguished from the moving canonical columns of $R$.
For completeness, define the system matrix $\mathcal A(q)$ by
\[
 \mathcal A_{i,i+1}(q)=I_{i+1,i+1}^{\mathrm{LR}}\quad(0\leq i\leq3),
 \qquad \mathcal A_{4,0}(q)=I_0,
\]
with all other entries zero.  The last entry is the closing
coefficient $I_{5,5}^{\mathrm{LR}}=I_0$ at the specialization
$\lambda=1$.  For a fixed column $\alpha$, let
$\mathbf s=(S_{i\alpha})_{i=0}^4$; these entries have had the
factor $q^{h_\alpha/z}$ removed, as in $S^{\mathrm{cand}}$ above.
The five equations therefore read
\[
 (z\theta+h_\alpha)\mathbf s=\mathcal A(q)\mathbf s,
 \qquad \mathcal A(q)=\mathcal A_0+\sum_{j\geq1}\mathcal A_jq^j,
 \qquad \mathbf s=\sum_{d\geq0}\mathbf s_d(z)q^d.
\]
Equating coefficients of $q^d$ gives
\[
 \bigl((h_\alpha+dz)I-\mathcal A_0\bigr)\mathbf s_d
 =\sum_{j=1}^d\mathcal A_j\mathbf s_{d-j},\qquad d\geq1.
\]
At $q=0$ the five nonzero entries of $\mathcal A_0$ are one.
Thus its eigenvalues are the fifth roots $h_\beta$, and
\[
 \begin{aligned}
 \det\bigl((h_\alpha+dz)I-\mathcal A_0\bigr)
 &=\prod_{\beta=0}^4(h_\alpha+dz-h_\beta)\\
 &=(h_\alpha+dz)^5-1\ne0\quad\text{in }\C(z).
 \end{aligned}
\]
For each $d\geq1$ the determinant is a nonzero rational function
of $z$, so the recurrence is invertible over $\C(z)$.  Its initial
column $\mathbf s_0(z)$ is given separately by the $q=0$
normalization.  Equality of the complete initial columns gives
equality of all $\mathbf s_d(z)$ by induction, proving
$S^{\mathrm{cand}}=S$ in $\C(z)[[q]]$.

Now apply the Birkhoff identity in the proof of
\cite[Lemma~5.2]{GJR}, using its full Gamma series (17),
\[
 S_{i\alpha}C_\alpha^{-1}
 =e^{u^{\mathrm{can}}_\alpha/z}R^{\mathrm{flat}}_{i\alpha}.
\]
The full scalar Gamma identity of Section~\ref{per-sec-scalar}
and $-id_\alpha=\chi_\alpha$ give
\[
 e^{-U^{\mathrm{LG}}_\alpha/z}U_i^{\mathrm{LR}}\mathfrak s_\alpha
 =e^{-u^{\mathrm{can}}_\alpha/z}C_\alpha^{-1}S_{i\alpha}
 =R^{\mathrm{flat}}_{i\alpha}.
\]
The terms $h_\alpha\log q$ and $\kappa_\alpha$ cancel against the
same full critical exponential on both sides.  In particular,
$\theta u^{\mathrm{can}}_\alpha=L_\alpha-h_\alpha$, so removing
$e^{u^{\mathrm{can}}_\alpha/z}$ converts the left operator in the
column equation from $z\theta+h_\alpha$ to $z\theta+L_\alpha$.
This gives (16) from (15) in \cite[Lemma~5.2]{GJR}, with the Gamma
factor (17) constant in $q$.  The loop variable
here is GJR's $z$.  Expressing a series in the powers $(-z)^k$
multiplies its degree-$k$ coefficient by $(-1)^k$.

After the critical exponentials cancel, these equalities identify
the complete coefficient germs at $q=0$ computed in
Section~\ref{per-sec-scalar}. Continue them along the fixed path to
$S$. In the normalized flat rows the large-radius matrix is
$\operatorname{diag}(m_i^{\mathrm{LR}})R^{\mathrm{flat}}
=\Psi_{\mathrm{nf}}R_{\mathrm{LR}}$. Both period frames act on
the same scalar jets before the common column exponentials are
removed. Their ratio $\mathsf N$ in \eqref{eq:defined-conifold-calibration} gives
\[
 \mathcal F^{\mathrm{an}}=\mathsf N\Psi_{\mathrm{nf}}R_{\mathrm{LR}}
    =\Psi_{\mathrm{nf}}R_c
 \qquad\text{in }\operatorname{Mat}_5(\mathcal O(S)[[z]]).
\]
The complete Gamma initial series and the five-row uniqueness
determine every column factor in this analytic coefficient identity.

\emph{Laurent expansion of the calibrated rows.}
Let $\mathscr K=\operatorname{Frac}(\C\{\epsilon\})$ on the root cover.
Fix a column $\alpha$ and write $a_\alpha=\zeta^{-\alpha}$,
$w_\alpha=\epsilon c a_\alpha$. By \eqref{per-reduced-X} all
$w$-derivatives of the phase at $w_\alpha$ belong to $\mathscr K$.
Equation~\eqref{per-X-derivative} gives
$X''(w_\alpha)=-5\epsilon^2a_\alpha^2/c^2$, whose chosen square
root also belongs to $\mathscr K$. In the original amplitude
\eqref{per-longitudinal-amplitude}, degree $m$ uses only the
transverse terms $z^kw^ka_k(w)\,\dd w$ with $k\le m$. Each
$a_k$ is a convergent germ by \eqref{per-transverse-amplitude}.
The remaining longitudinal Gaussian contractions use finitely many
derivatives of these amplitudes and of $X$, with denominators given
by powers of the Hessian and its square root. Thus
$\mathcal F^{\mathrm{an}}_{0\alpha}\in\mathscr K[[z]]$.

We can now take its Laurent expansion at $\epsilon=0$.
By \eqref{per-IBP}, the $k$th term has the same stationary integral
as $\mathcal L_\delta^k(w^ka_k(w))\,\dd w$. Its new coefficient
has weight at least $5k$ by Proposition~\ref{per-exact-unit}.
After $w=\epsilon c v$ it is divisible by $D^k$, as are its
$v$-derivatives near $a_\alpha$. At fixed loop order the longitudinal
Gaussian acts by finitely many such derivatives with multipliers
in $\mathscr K$ independent of $k$. Its loss of $\epsilon$-order is therefore
bounded independently of $k$, so it commutes with the sum in the
weighted completion. The resulting one-form, including $c/\Pi$, is
$\alpha_0$ by \eqref{per-unit-form}. With the scalar factor $5i$ in
\eqref{per-F-calibration} this gives
$\operatorname{Laur}_{\epsilon=0}\mathcal F^{\mathrm{an}}_{0\alpha}
 =m_0 F^{\mathrm{osc}}_{0\alpha}$.

The other four rows follow by applying the cyclic operators
\eqref{eq:frame-jet-operators} to the scalar with its critical
exponential restored. After removal of that exponential, the
derivative contributes $\theta U_\alpha^{\mathrm{LG}}=
\zeta^\alpha/\epsilon$. The period factors are meromorphic on the
cover, and $\theta=(D-1)(5\epsilon^4)^{-1}\partial_\epsilon$
preserves $\mathscr K$ and commutes with Laurent expansion. At the level of
amplitudes the same derivative acts by $\nabla=z\theta+\theta X$
at fixed $w$, as in \eqref{per-GM}. Lemma~\ref{per-constant-residue}
represents each successive row modulo twisted exact forms, whose
Gaussian transform vanishes. Hence all five rows have meromorphic
coefficients and
\[
 \operatorname{Laur}_{\epsilon=0}(\mathcal F^{\mathrm{an}})
    =\operatorname{diag}(m_i)F^{\mathrm{osc}}
 \qquad\text{in }\operatorname{Mat}_5\bigl(\C((\epsilon))[[z]]\bigr).
\]
Taking Laurent expansions commutes with transposition and finite
products, and hence with $z$-adic inversion when the constant term
is invertible. Writing $R_c$ and the period factors for their
coefficientwise Laurent expansions in this ring, we obtain
\[
 F(z)=\Psi_{\mathrm{flat}}R_c(z),\qquad
 \Psi_{\mathrm{flat}}=\operatorname{diag}(m_i)^{-1}\Psi_{\mathrm{nf}}.
\]

\emph{The full unit translation.}
Here $\Psi_{\mathrm{flat}}$ depends on $D$, while $\Psi_{\mathrm{nf}}$ is
constant. Both preserve the flat pairing by
Proposition~\ref{per-frame-pairing}.  The vector $\mathbf1_c$ below is the canonical
coordinate vector of the actual unit $H^0$, namely
$\mathbf1_c=(\Psi_{\mathrm{flat}})_{0,\bullet}^{T}=\mathbf u_c$;
its components are the inverse square roots in
\eqref{eq:defined-conifold-metric}.

Write $F_{0,\bullet}$ for the zeroth row of $F$, so that
$F_{0,\bullet}(-z)^T$ is a column vector indexed by the canonical
saddles.  This row notation is distinct from the full reference
Gaussian matrix $F_0(z)$ in Section~\ref{ker-section}.
Symplecticity gives $P(z)=R_c(z)^{-1}=R_c(-z)^T$.  Therefore
\begin{equation}\label{per-loop-dictionary}
 F_{0,\bullet}(-z)^T=P(z)\mathbf1_c,
 \qquad F(-z)^T\eta_{\mathrm{flat}}^{-1}F(-w)=P(z)P(w)^T.
\end{equation}
In particular the DOSS unit series, with its double-factorial
convention, is
\[
 2\mathcal G_X(\dd y)(-z)
 =-F_{0,\bullet}(-z)^T=-P(z)\mathbf u_c,
\]
where $\mathcal G_X(\dd y)$ denotes the column of Gaussian transforms
indexed by the critical points.  To read off the auxiliary translation,
write $y=\sum_{j\geq0}h_j^\alpha s_\alpha^j$ in the same coordinate
$x_{\mathrm{TR}}-x_{\mathrm{TR}}(w_\alpha)=s_\alpha^2$, so that
$X-X(w_\alpha)=s_\alpha^2/2$.  Differentiating the series for $y$ gives
\[
 \dd y=\sum_{j\geq1}j h_j^\alpha s_\alpha^{j-1}\,\dd s_\alpha.
\]
Applying \eqref{per-Gaussian-transform} at $-z$ therefore gives
\[
 \begin{aligned}
 2\mathcal G_{X,\alpha}(\dd y)(-z)
 &=\sum_{k\geq0}2(2k+1)!!\,h_{2k+1}^\alpha z^k\\
 &=2h_1^\alpha+6h_3^\alpha z+30h_5^\alpha z^2+\cdots.
 \end{aligned}
\]
Indeed differentiation supplies $2k+1$, and the even Gaussian moment
supplies $(2k-1)!!$.  Substitution of $-z$ makes the loop-variable factor $z^k$;
the variance convention in \eqref{per-Gaussian-transform} is unchanged.
The slope normalization already proved is
\[
 2h_1^\alpha=-\Delta_\alpha^{-1/2}=-u_{c,\alpha}.
\]
The DOSS auxiliary leaf of degree $d\geq2$ has weight
$2(2d-1)!!h_{2d-1}^\alpha$, also appearing in the closure
calculation \eqref{eq:closing-residue}.  Thus the translation read
from these spectral data is
\[
 \begin{aligned}
 (\mathsf T_{\mathrm{TR}})_\alpha(z)
 &:=\sum_{d\geq2}2(2d-1)!!\,h_{2d-1}^\alpha z^d\\
 &=z\bigl(u_{c,\alpha}
       +2\mathcal G_{X,\alpha}(\dd y)(-z)\bigr).
 \end{aligned}
\]
Thus the coefficients of the spectral unit form determine
$\mathsf T_{\mathrm{TR}}$.
In column-vector form the preceding identities give
\[
 \begin{aligned}
 \mathsf T_{\mathrm{TR}}(z)
 &=z\bigl(\mathbf u_c+2\mathcal G_X(\dd y)(-z)\bigr)\\
 &=z\bigl(\mathbf u_c-P(z)\mathbf u_c\bigr)=\mathsf T(z).
 \end{aligned}
\]
The constant term inside the parentheses cancels because
$2h_1^\alpha=-u_{c,\alpha}$.  Multiplication by $z$ shifts Gaussian
order $k$ to auxiliary marking degree $d=k+1$: the $k=1,2$ terms
give $6h_3^\alpha z^2$ and $30h_5^\alpha z^3$.
Thus every translation coefficient agrees with
\eqref{eq:defined-conifold-graph-data}.

\emph{The exact period.}
Since $y(0)=0$, equations \eqref{per-unit-form} and \eqref{per-dy} give
\[
 y(w)=-\frac{5i\,c}{2\Pi}\phi(0,\delta)\,w+O(w^6).
\]
Only this linear term contributes to the residue against
$\dd x_{\mathrm{TR}}=2(\delta/w^2+V'(w))\,\dd w$. Hence, by
\eqref{per-exact-period},
\[
 \Res_{w=0} y\,\dd x_{\mathrm{TR}}
 =-\frac{5i\,c\delta}{\Pi}\phi(0,\delta)
 =-i\sqrt5\,\frac{w_{\mathrm{van}}}{\Pi}=t,
\]
as asserted in \eqref{per-t-residue}.

This residue is taken at $w=0$, whereas the unit slopes were
evaluated at the five branch points $w_\alpha$.  They fix different
data: the branch-point values fix the canonical unit, and the origin
residue fixes the exact physical scale.
\end{proof}

\begin{remark}\label{per-loop-sign-check}
The sign in \eqref{per-F-calibration} can be checked against the Gamma
normalization at a nonzero coefficient.  At a general transverse
critical point, the same constrained Wick calculation gives
\[
 a_1(w)=\frac{6-5w^5}{30\sqrt5(1+w^5)^{8/5}}.
\]
In this local calculation let $H=X''(w_c)$ be the longitudinal
Hessian, and evaluate all derivatives below at $w_c$.

Here primes are ordinary $w$-derivatives at fixed $\delta$,
taken before imposing the saddle equation.  Put
$\sigma=w_c^5$ and $T_c=1+\sigma$ (this temporary $T_c$ is not the
period quotient $T$).  Directly from \eqref{per-X-derivative},
\[
 \begin{aligned}
 H&=-5w_c^2T_c^{-4/5},& X'''&=20w_c^6T_c^{-9/5},\\
 X''''&=-30(1-2\sigma+3\sigma^2)T_c^{-14/5},&
 a_0'/a_0&=-2w_c^4/T_c,\\
 a_0''/a_0&=2w_c^3(3\sigma-4)/T_c^2,&
 a_1/a_0&=(6-5\sigma)/(30T_c^{6/5}).
 \end{aligned}
\]
The first term below is the transverse correction.  The other four
come, respectively, from the quadratic amplitude, the product of its
linear term with the cubic phase, the quartic phase, and the square
of the cubic phase.  The moments are $-z/H$, $3z^2/H^2$, and
$-15z^3/H^3$.
The relative first stationary coefficient of the scalar unit is
\[
 \frac{w_ca_1}{a_0}-\frac{a_0''}{2Ha_0}
 +\frac{a_0'X'''}{2H^2a_0}
 +\frac{X''''}{8H^2}-\frac{5(X''')^2}{24H^3}
 =-\frac{3(1+w_c^5)^{4/5}}{20w_c^4}.
\]

For the saddle labeled by $1$ this is $-3/(20\epsilon^4)$, and at
large radius it is $-3/20$.  On the other hand, the coefficient of $z$
in the logarithm of the Gamma factor in
\cite[equation~(17)]{GJR} is
\[
 \frac1{12}\left(\sum_{\beta\neq0}\frac1{1-\zeta^\beta}-\frac15\right)
 =\frac3{20}.
\]
Thus its inverse has coefficient $-3/20$, exactly as the Gaussian
calibration above.  This comparison detects the loop sign at first order.  The
all-order identity follows from the scalar normalization in
Section~\ref{per-sec-scalar} and the five-row comparison in
Lemma~\ref{per-unit-normalization}.  The argument $-z$ enters when
\eqref{per-loop-dictionary} converts the calibrated rows to the
edge and the unit translation.

\end{remark}

\subsection{Polynomial scaling and flattening of the phase}\label{per-sec-flatten}

The polynomial-kernel argument needs all five rows for one fixed
reference phase.  Two distinct changes achieve this.  First the scaling
$s_D(v)=\epsilon cv$ separates the vanishing physical scale from the
spectral variable.  Define the scaled phase in the $v$ coordinate by
\[
 X_D(v):=\epsilon^{-4}X(\epsilon cv,\delta(D)).
\]
This extracts the overall phase scale $\epsilon^4$; the five
amplitudes must still be transformed simultaneously.
Define the preflattened forms, already in the
normalization to be used in Section~\ref{ker-application}, by
\[
 \beta_i^{\mathrm{pre}}=\sqrt5\epsilon^{-2}m_i s_D^*\alpha_i.
\]
Second, a formal spectral coordinate $\widetilde v=h_D(v)$ will make
the phase a scalar multiple of $x_0$.  If $k_D=h_D^{-1}$, the final
forms will be
\[
 \beta_i(D,\widetilde v)=a(D)^{-1/2}k_D^*\beta_i^{\mathrm{pre}}.
\]
In the new coordinate the deformation is carried by the transported
forms, the critical-value factor $a(D)$, and the two-point
bidifferential.  Equations \eqref{ker-preforms} and
\eqref{ker-finalforms} determine the Gaussian and row scales.

After multiplication by \eqref{per-normalized-factors}, substitution
$w=\epsilon c v$, and removal of the common longitudinal Gaussian scale
$\epsilon^2$, the forms in \eqref{per-holomorphic-rows} have the shape
\begin{equation}\label{per-polynomial-rows}
 v^{n_i}\sum_{r\geq0}D^rp_{i,r}(v^5)\,\dd v,
 \qquad (n_0,n_1,n_2,n_3,n_4)=(0,-1,3,2,1),
 \qquad \deg p_{i,r}\leq r.
\end{equation}
Indeed every monomial $D^a w^{5b}$ becomes
$D^{a+b}c^{5b}v^{5b}$;
the analytic factors $c,\Pi,J$ do not increase degree in $v$.  The
prefactors in \eqref{per-normalized-factors} cancel exactly the five
different initial powers of $\epsilon$.  Their normalized saddle
evaluations are constant because the normalized-flat-to-canonical
matrix is constant.

To compute the scaled phase, use $\delta=5(c-1)$ in
\eqref{per-X-derivative}.  The chain rule gives
$X_D'=\epsilon^{-3}c\,X'(\epsilon cv,\delta)$.
Since $1+Dc^5v^5=c^5(1+D(v^5-1))$, the fifth root with value one
at $D=0$ gives
\begin{equation}\label{per-XD}
 \begin{aligned}
 X_D'(v)
 &=\frac5{Dv^2}\left[1-\bigl(1+D(v^5-1)\bigr)^{1/5}\right]\\
 &=-5\sum_{r\geq0}\binom{1/5}{r+1}D^r
                \frac{(v^5-1)^{r+1}}{v^2}.
 \end{aligned}
\end{equation}
The numerator is divisible by $D$. Near each fixed root $a^5=1$,
$X_D$ itself is holomorphic in $(D,v)$. In \eqref{per-reduced-X}
the scaled pole term is $-\delta/(Dcv)$ and the analytic part
$V(w)\in w^4\C\{w^5\}$ contributes a convergent germ after scaling.
For $x_0(v)=v^4/4+1/v$, the constant term of $X_D'$ is $-x_0'$, and
the first correction is $(2/5)D(v^5-1)^2/v^2$. Every term of positive
$D$-order vanishes to order at least two at every fifth root. Consequently,
\begin{equation}\label{per-Hessian-XD}
 X_D'(a)=0,\qquad X_D''(a)=-x_0''(a)=-5a^2,\qquad a^5=1 .
\end{equation}

At order $D^r$ the exponents in the derivative are $5j-2$,
$0\leq j\leq r+1$.  None equals $-1$, so integration introduces no
logarithm and yields powers $v^{-1},v^4,\ldots,v^{5r+4}$.
The normalization \eqref{per-reduced-X} and the character of $V$
give $X_D(\zeta v)=\zeta^{-1}X_D(v)$, fixing the integration
constant to zero at every order. In particular $X_0=-x_0$,
and the five critical values differ only by this root character.

A coordinate fixing the saddles preserves their critical values.
We must therefore extract their common ratio $a(D)$ before flattening
the phase.  With $\widetilde v=h_D(v)$ the desired identity becomes
$X_D(h_D^{-1}(\widetilde v))=-a(D)x_0(\widetilde v)$.
After this change we write $v$ for the flattened coordinate.

\begin{lemma}\label{per-flattening}
There are unique formal series of the form
\begin{equation}\label{per-a-h}
 a(D)\in1+D\C[[D]],\qquad
 h_D(v)=v+\sum_{r\geq1}D^rvh_r(v^5),\qquad \deg h_r\leq r,
\end{equation}
such that $h_D(v)=v$ at every fifth root of unity and
\begin{equation}\label{per-phase-flattened}
 X_D(v)=-a(D)x_0(h_D(v)).
\end{equation}
Pushing forward \eqref{per-polynomial-rows} by $h_D$ and restoring their
constant Gaussian leading values preserves the degree bounds and the
condition of at most a simple pole at zero.
\end{lemma}

\begin{proof}
The critical values uniquely determine $a(D)$.  Suppose the coordinate
has been constructed to order $D^{r-1}$.  Subtract the previously
determined contributions and the order-$r$ multiple of $x_0$ from
\eqref{per-phase-flattened}.  The remaining Laurent polynomial has
exponents $-1$ modulo $5$, degree at most $5r+4$, and a pole of order at
most one at zero.  It vanishes at the five critical points because the
critical values agree.  Its first derivative also vanishes there:
the original phase is critical there and the already constructed
coordinate fixes those points.  Dividing this remainder by
\[
 x_0'(v)=\frac{v^5-1}{v^2}
\]
therefore gives a polynomial $vh_r(v^5)$ of degree at most $5r+1$,
vanishing at all five roots.  This constructs the next coefficient and
proves existence and uniqueness inductively.  In particular, division
by a critical-point factor is used only on a numerator known to have
the necessary zeros.

At first order, integration of \eqref{per-XD} gives
\[
 X_D=-x_0+DX_1+O(D^2),\qquad
 X_1=\frac{2v^9}{45}-\frac{v^4}{5}-\frac{2}{5v}.
\]
At $v^5=1$, $X_1/x_0=-4/9$, so $a(D)=1+4D/9+O(D^2)$.
The residual after matching critical values is
\[
 X_1+\frac49x_0=\frac{2}{45}v^{-1}(v^5-1)^2,
 \qquad
 [D]h_D=-\frac{X_1+(4/9)x_0}{x_0'}
       =-\frac{2}{45}v(v^5-1).
\]
The numerator has double zeros; division removes one factor and leaves
the coordinate correction zero at every critical point.  In the
general induction the same double-zero argument is applied to the
residual $[D^r](X_D+a x_0\circ h_D^{<r})$, with its negative
quotient giving the next correction.

Write $k_D(u)=u\,U(D,u^5)$ for the inverse coordinate.  Recursive
inversion preserves the bound $\deg_{u^5}[D^r]U\leq r$. In a
composition the degrees of the factors add and their orders sum
to $r$.  In the pullback
$f(k_D(u))k_D'(u)\,\dd u$, the Jacobian $k_D'=U+5u^5\partial_{u^5}U$
satisfies the same bound.  Each $D^r$ coefficient of a transported row
therefore has degree at most $n_i+5r$. For $n_1=-1$ the extra factor
$U^{-1}$ obeys the same estimate and the pole at zero remains simple.

At a fifth root $a$, differentiating \eqref{per-phase-flattened} twice
and using \eqref{per-Hessian-XD} gives $h_D'(a)=a(D)^{-1/2}$ on the
branch with constant term one. The inverse Jacobian at each saddle is
therefore $a(D)^{1/2}$. Multiplying the pullback by $a(D)^{-1/2}$
restores the original saddle evaluations in every row.

\end{proof}

\begin{remark}\label{per-checks}
The exact formulas above yield
\[
 a(D)=1+\frac49D+\frac27D^2+O(D^3),\qquad
 h_D(v)=v-\frac{2D}{45}v(v^5-1)
 +\frac{D^2}{4725}v(v^5-1)(67v^5-132)+O(D^3).
\]
For example, writing $\Pi=1+p_1D+O(D^2)$, the flattened rows in the normalization fixed above are
\[
 \begin{aligned}
 \beta_0&=\bigl(1-\tfrac D{30}(v^5-1)\bigr)\,\dd v+O(D^2),\\
 \beta_1&=v^{-1}\bigl(1+D(p_1-\tfrac8{45})(v^5-1)\bigr)\,\dd v+O(D^2),\\
 \beta_2&=v^3\,\dd v+O(D^2),\\
 \beta_3&=v^2\bigl(1+\tfrac D4(p_1-\tfrac8{45})(v^5-1)\bigr)\,\dd v+O(D^2),\\
 \beta_4&=v\bigl(1-\tfrac D{45}(v^5-1)\bigr)\,\dd v+O(D^2).
 \end{aligned}
\]
In particular the order-$D$ correction of $\beta_2$ vanishes.  The
displayed coefficients exhibit the first polynomial and symplectic
cancellations in the construction.

\end{remark}

\subsection{Polynomial kernels for arbitrary \texorpdfstring{$N$}{N}}
\label{ker-section}

The quintic target is a bidifferential
\[
 B_D(v,u)=\frac{\dd v\,\dd u}{(v-u)^2}
       +\sum_{r\geq1}D^rb_r(v,u)\,\dd v\,\dd u,
 \qquad \deg b_r\leq5r-2,
\]
whose double stationary expansion is the edge prescribed by $R_c^{-1}$.
The five rows prescribe the double Gaussian transform of the
bidifferential at every pair of saddles.  For the moment estimate we
also need a single polynomial representative of bounded total degree
at each order of $D$.  We construct it for the reference phase $X_N$
for arbitrary $N\geq2$, then specialize to the five quintic rows.
In the algebraic construction $D$ is a formal parameter, $v,u$ are
spectral coordinates, and $z,w$ are loop variables.

Fix $N\geq2$ and put
\[
 x_0(v)=X_N(v)=\frac{v^{N-1}}{N-1}+\frac1v,
 \quad A=\{a\in\C:a^N=1\},
 \quad\mathcal L=v^{-1}\C[v]\,\dd v,
 \quad\mathcal P=\C[v]\,\dd v.
\]
The degree of a form is the largest exponent of its coefficient;
the differential itself has degree zero.  Let
$(n_0,\ldots,n_{N-1})$ be any ordering of $-1,0,\ldots,N-2$, and set
$g_i=v^{n_i}\,\dd v$.

Their Gaussian transforms will serve as reference vectors.  Higher
Laurent monomials reduce to them with coefficients polynomial in
$z$.  The polynomial forms $\mathcal P$ constitute the subspace of
$\mathcal L$ regular at the origin.

At each $a\in A$ fix a Morse coordinate
$s_a$ with $x_0(v)=x_0(a)+s_a^2/2$.  Its square-root sign may be
chosen arbitrarily and is then held fixed.
If
$f(v)\,\dd v=\sum_{m\geq0}f_{a,m}s_a^m\,\dd s_a$ near $a$, define
\begin{equation}
 \mathcal G_a(f\,\dd v;z)
 =\sum_{k\geq0}(2k-1)!!(-z)^k f_{a,2k}.
 \label{ker-gaussian}
\end{equation}
Thus $\mathcal G_a$ is the formal stationary-phase integral for
$\exp(x_0/z)$, with its critical exponential and universal Gaussian factor
removed.  Its constant term is $f(a)/\sqrt{x_0''(a)}$.

The coefficients $f_{a,m}$ already include the Jacobian
$\dd v/\dd s_a$.  The square-root denominator in the constant term
is its value at the saddle, so it cannot be dropped when comparing
the metric or choosing signs.  Write
$\mathcal G(f;z)=(\mathcal G_a(f;z))_{a\in A}$ as a column vector.
The integration-by-parts identity in this convention is
\begin{equation}
 \mathcal G(x_0'h\,\dd v;z)=-z\mathcal G(h'\,\dd v;z).
 \label{ker-ibp}
\end{equation}
It holds for every function $h$ meromorphic away from the critical points
and holomorphic at them.

Let $F_0(z)$ have rows indexed by $i$ and columns indexed by $a$, with
entries $\mathcal G_a(g_i;z)$.  Define
\begin{equation}
 (\eta_{\mathrm{ref}})_{ij}=\begin{cases}1,&n_i+n_j=N-3,\\0,&\text{otherwise.}\end{cases}
 \label{ker-pairing}
\end{equation}
Since $x_0''(a)=Na^{N-3}$, the root-of-unity sum gives
\[
 F_0(0)F_0(0)^T=\eta_{\mathrm{ref}}.
\]

Explicitly, its $(i,j)$ entry is
\[
 \frac1N\sum_{a^N=1}a^{n_i+n_j-(N-3)}
 =\begin{cases}1,&n_i+n_j=N-3,\\0,&\text{otherwise}.
 \end{cases}
\]
The possible exponents lie strictly between $-N$ and $N$, so the
root sum is nonzero precisely at equality.  This computes the
pairing of the constant terms of $F_0(z)$.
In particular, $F_0(0)$ is invertible and $\eta_{\mathrm{ref}}^{-1}=\eta_{\mathrm{ref}}$.
\subsubsection{The reference Cauchy kernel and the sign of the edge}

For a bidifferential regular at a pair of critical points, its double
Gaussian transform means applying \eqref{ker-gaussian} in each variable.
For $B_0(v,u)=\dd v\,\dd u/(v-u)^2$, at equal critical points we first
subtract the universal local singularity
$\dd s\,\dd t/(s-t)^2$.  Denote the resulting matrix of formal series by
$\mathcal B_0(z,w)$.

\begin{lemma}
\label{ker-reference}
With the preceding conventions,
\begin{equation}
 (z+w)\mathcal B_0(z,w)
 =F_0(z)^T\eta_{\mathrm{ref}}^{-1}F_0(w)-I.
 \label{ker-cauchy-transform}
\end{equation}
Consequently,
\begin{equation}
 F_0(z)^T\eta_{\mathrm{ref}}^{-1}F_0(-z)=I.
 \label{ker-reference-symplectic}
\end{equation}
\end{lemma}

\begin{proof}
The global identity needed for integration by parts is
\begin{align}
 \frac{x_0'(v)-x_0'(u)}{v-u}
 &=\sum_{j=0}^{N-3}v^{N-3-j}u^j+v^{-1}u^{-2}+v^{-2}u^{-1}.
 \label{ker-divided-difference}
\end{align}
The sum is empty for $N=2$.  Since $\mathcal G(x_0'\,\dd v;z)=0$, we may replace $v^{-2}\,\dd v$
by $v^{N-2}\,\dd v$ in a Gaussian transform.  Thus the double transform of
\eqref{ker-divided-difference}, multiplied by $\dd v\,\dd u$, is precisely
$F_0(z)^T\eta_{\mathrm{ref}}^{-1}F_0(w)$.

Each monomial in the divided difference contributes one transform in
each variable, paired according to its exponents.

Here is a local calculation which also fixes the diagonal term.  At the
same critical point write $v=p(s)$, $u=p(t)$ in Morse coordinates, and put
\[
 b(s,t)=\frac{p'(s)p'(t)}{(p(s)-p(t))^2}-\frac1{(s-t)^2},
\]
\[
 A(s,t)=\frac{p'(t)}{p(s)-p(t)}-\frac1{s-t},
 \qquad
 C(s,t)=\frac{p'(s)}{p(s)-p(t)}-\frac1{s-t}.
\]
All three functions are holomorphic.  Moreover,
$\partial_s A=-b$, $\partial_t C=b$, and
\[
 sA-tC
 =\frac{x_0'(p(s))-x_0'(p(t))}{p(s)-p(t)}p'(s)p'(t)-1.
\]
The formal Gaussian identities
$\mathcal G_s(sh)=-z\mathcal G_s(\partial_s h)$ and
$\mathcal G_t(th)=-w\mathcal G_t(\partial_t h)$ give the diagonal entry
of \eqref{ker-cauchy-transform}.  At distinct critical points the same
calculation omits the terms $1/(s-t)$ and $1/(s-t)^2$; the denominator
$p_a(s)-p_b(t)$ is already a unit.  This proves the off-diagonal entries.

The $-I$ in \eqref{ker-cauchy-transform} thus comes exactly from
subtracting the universal same-saddle Cauchy singularity.  At distinct
saddles there is no singular local diagonal to subtract.
Substitution $w=-z$ is legitimate in a formal series in $z,w$ and gives
\eqref{ker-reference-symplectic}.
\end{proof}

Here is the exact conversion to the local TR convention.  DOSS uses
$x_0-x_0(a)=s^2$, whereas \eqref{ker-gaussian} uses $u^2/2$; hence
$u=\sqrt2s$.  If the regular bidifferential has coefficients $b_{kl}$
in $(u,t)$ coordinates, its even coefficients in the DOSS coordinates
are $2^{p+q+1}b_{2p,2q}$.  By the definition of the DOSS edge weights,
\begin{equation}
 E_{\mathrm{DOSS}}(Z,W)=2\mathcal B(-2Z,-2W).
 \label{ker-doss-conversion}
\end{equation}
In particular, if $F(z)$ is a Gaussian calibration with
$F(0)=F_0(0)$ and $\mathcal B=(F(z)^T\eta_{\mathrm{ref}}^{-1}F(w)-I)/(z+w)$, then
\begin{align}
 P_{\mathrm{DOSS}}(Z)&=F(-2Z)^TF_0(0)^{-T},
 \label{ker-doss-P}\\
 E_{\mathrm{DOSS}}(Z,W)
 &=\frac{I-P_{\mathrm{DOSS}}(Z)P_{\mathrm{DOSS}}(W)^T}{Z+W}.
 \label{ker-doss-edge}
\end{align}
Thus both the sign and the factor two are accounted for: the factor two
from the bidifferential Jacobian cancels the factor $-2$ in the Gaussian
denominator.  The polynomial bidifferential itself is not rescaled.
For the even edge coefficients see \cite[(3-31)]{DOSS}; for their
Laplace transform and factorization see \cite[(3-61), (3-66)]{DOSS};
and for the metric, edge, and unit dictionary see
\cite[Theorem~4.1, (4-1)--(4-4)]{DOSS}.

\subsubsection{Reduction and its strict filtration}

Although each Gaussian transform is usually an infinite series,
a Laurent polynomial form has a finite polynomial coordinate vector
relative to the reference transforms.  Formal invertibility of $F_0$
alone only gives a vector in $\C[[z]]^N$; the recurrence below proves
that it lies in $\C[z]^N$.  Its strict weight estimate will then turn
a matrix bound into a spectral total-degree bound.

\begin{lemma}
\label{ker-reduction}
Every $f\in\mathcal L$ has a unique polynomial vector
$\rho(f)\in\C[z]^N$ satisfying
\[
 \mathcal G(f;z)=F_0(z)^T\rho(f).
\]
Here uniqueness refers to the vector, and existence is asserted for
$f\in\mathcal L$.  Give the $i$th standard vector weight $n_i$, and give
$z$ weight $N-1$.  If $f\in\mathcal P$ is nonzero of degree $m$, then
\begin{equation}
 \deg_{\mathrm{wt}}\rho(f)=m.
 \label{ker-strict}
\end{equation}
The map $\rho$ is injective on $\mathcal L$, as a map of complex vector
spaces, and its tensor square is strict for total degree on
$\mathcal P\otimes_\C\mathcal P$.
\end{lemma}

\begin{proof}
Using \eqref{ker-ibp} with $h=v^{d-N+2}$ gives, for $d\geq N-1$,
\begin{equation}
 \mathcal G(v^d\,\dd v)
 =\mathcal G(v^{d-N}\,\dd v)
  -z(d-N+2)\mathcal G(v^{d-N+1}\,\dd v).
 \label{ker-recurrence}
\end{equation}
Together with the $N$ initial exponents $-1,0,\ldots,N-2$, this proves
existence.  Invertibility of $F_0(z)$ over $\C[[z]]$ proves uniqueness
of the polynomial vector.

For example, for $N=5$, let $e_j$ denote the vector for exponent
$j$ rather than the row number.  The recurrence gives
\[
 \begin{aligned}
 \rho(v^4\,\dd v)&=e_{-1}-ze_0,\\
 \rho(v^8\,\dd v)&=e_3-5z\rho(v^4\,\dd v)
                   =e_3-5ze_{-1}+5z^2e_0.
 \end{aligned}
\]
The last term has weight eight; the other terms have weight three.
In general the branch carrying $z$ preserves weight, whereas the
other branch loses $N$ units of weight.

For $d=(N-1)k+j$, $0\leq j\leq N-2$, the unique highest-weight term of
$\rho(v^d\,\dd v)$ is
\begin{equation}
 (-1)^k\!\left(\prod_{r=0}^{k-1}(d-N+2-(N-1)r)\right)z^k e_j,
 \label{ker-leading}
\end{equation}
where $e_j$ denotes the vector corresponding to the reference exponent
$j$.  The empty product is $1$.  Every factor is a positive integer;
the other term in each use of \eqref{ker-recurrence} has weight $N$
less.  Hence \eqref{ker-leading} is nonzero and proves
\eqref{ker-strict}.  A possible multiple of $v^{-1}\,\dd v$ has weight
$-1$ and cannot cancel the leading term of a polynomial.  This proves
injectivity on $\mathcal L$.

For the tensor assertion, distinct monomials $v^m u^n$ have distinct
leading vectors $z^k w^\ell e_j\otimes e_h$, where
$m=(N-1)k+j$ and $n=(N-1)\ell+h$, $0\leq j,h\leq N-2$.  Thus terms of the same
total degree cannot cancel after applying the leading-term map.
\end{proof}

The distinction between Laurent and polynomial preimages already
appears at $N=5$, where
\[
 \rho\bigl((v^{-1}-v^4)\,\dd v\bigr)=ze_0.
\]
Injectivity on $\mathcal L$ makes this the unique Laurent preimage,
and it has a pole.  Thus $ze_0$ has no preimage in $\mathcal P$.
Uniqueness of coordinates, injectivity on forms, and existence of a
polynomial preimage are distinct statements.  The next proof must
establish the last one for its specific two-point target.

\subsubsection{The kernel theorem}

The correction to $B_0$ must have the double Gaussian transform of
the calibrated edge minus the reference edge.  Symplecticity
divides their matrix difference by $z+w$.  We must then realize the
quotient by polynomial forms in both variables and transfer the
weight estimate to a total-degree bound.  The construction is
coefficientwise in $D$ and preserves the diagonal Cauchy pole.

\begin{proposition}
\label{ker-polynomial}
Suppose that $\beta_i(D)\in\mathcal L[[D]]$, $0\leq i\leq N-1$, satisfy
\begin{align}
 \beta_i(0)&=g_i, &
 \beta_i(D)|_{v=a}&=g_i|_{v=a}\quad(a\in A),
 \label{ker-hyp-values}\\
 \deg [D^r]\beta_i&\leq n_i+Nr \quad(r\geq0).
 \label{ker-hyp-degree}
\end{align}
In particular, every coefficient in $D$ is a Laurent polynomial with
pole order at most one at $0$.  Let $F(D,z)$ be the matrix of their
Gaussian transforms, with forms indexing rows and saddles indexing
columns.  Assume
\begin{equation}
 F(D,z)^T\eta_{\mathrm{ref}}^{-1}F(D,-z)=I.
 \label{ker-hyp-symplectic}
\end{equation}
Then there is a unique symmetric series
\[
 b(D;v,u)\,\dd v\,\dd u
 \in D\bigl(\mathcal P\otimes_\C\mathcal P\bigr)[[D]]
\]
whose double Gaussian transform is
\begin{equation}
 \frac{F(D,z)^T\eta_{\mathrm{ref}}^{-1}F(D,w)
       -F_0(z)^T\eta_{\mathrm{ref}}^{-1}F_0(w)}{z+w}.
 \label{ker-target}
\end{equation}
Its coefficients satisfy
\begin{equation}
 \deg [D^r]b(D;v,u)\leq Nr-2 \qquad(r\geq1).
 \label{ker-bound}
\end{equation}
Consequently $B_0+b\,\dd v\,\dd u$ represents the prescribed calibrated
two-point function in the convention of \eqref{ker-cauchy-transform}.
No root-character assumption on the $\beta_i$ is needed.
\end{proposition}

\begin{proof}
\emph{Matrix divisibility.}
Polynomial reduction gives
\[
 F(D,z)=Q(D,z)F_0(z),
 \qquad Q\in\operatorname{Mat}_N(\C[z][[D]]).
\]
The value assumptions imply $Q(D,0)=I$ and $Q(0,z)=I$.

These are different specializations: equality of the saddle values
fixes $Q(D,0)$, while $\beta_i(0)=g_i$ fixes the entire series
$Q(0,z)$.  Since the forms index rows, their coefficient matrix acts
on the left in $F=QF_0$.  Combining
\eqref{ker-hyp-symplectic} and \eqref{ker-reference-symplectic} gives
\[
 Q(D,z)^T\eta_{\mathrm{ref}}^{-1}Q(D,-z)=\eta_{\mathrm{ref}}^{-1}.
\]
Therefore
\begin{equation}
 K(D;z,w)=\frac{Q(D,z)^T\eta_{\mathrm{ref}}^{-1}Q(D,w)-\eta_{\mathrm{ref}}^{-1}}{z+w}
 \in\operatorname{Mat}_N(\C[z,w][[D]]).
 \label{ker-K}
\end{equation}
Indeed, coefficientwise in $D$, the numerator is a polynomial vanishing
on $w=-z$, so ordinary polynomial division applies.

\emph{Interpolation preserves polynomial forms.}
To construct polynomial preimages, expand the quotient in the second loop variable $w$.
Its coefficients will require successive divisions by $z$ after
Gaussian transformation.
To realize the required division on spectral forms, first subtract a
form with the same values at every critical point.  The difference
can then be divided by $\dd x_0$ without introducing critical-point
poles, and taking its differential implements the operation by
integration by parts.  We use $\Pi_\beta$ for interpolation and
$\mathcal D_\beta$ for the resulting operator in the spectral
variable $v$.  For $f\in\mathcal P[[D]]$, let $\Pi_\beta f$ be the unique
combination of the $\beta_i$ taking the same values as $f$ at the $N$
critical points.  Its coefficients lie in $\C[[D]]$.

To see uniqueness explicitly, the value matrix is
$E_{ai}=a^{n_i}$.  Multiplying its $a$th row by $a$ gives the
root-of-unity Vandermonde matrix with exponents $0,\ldots,N-1$
in some order, hence an invertible matrix.  Since the $\beta_i$
have these same values for every $D$, the interpolation coefficients
are $E^{-1}(f(a))_{a\in A}$, where $f(a)$ denotes the coefficient
of $\dd v$ at $a$.  Define
\begin{equation}
 \mathcal D_\beta f
 =\dd\left(\frac{f-\Pi_\beta f}{\dd x_0}\right).
 \label{ker-interpolation}
\end{equation}
This lies in $\mathcal P[[D]]$.  To see this coefficientwise, write
$f-\Pi_\beta f=h(v)\,\dd v$.  Then $v^2h(v)$ is a polynomial vanishing
at every root of $v^N-1$, and
\[
 \frac{f-\Pi_\beta f}{\dd x_0}
 =\frac{v^2h(v)}{v^N-1}
\]
is polynomial.

Take $p\in\mathcal P[[D]]$.
For $h=(p-\Pi_\beta p)/\dd x_0$, integration by parts gives
\[
 z\mathcal G(\mathcal D_\beta p;z)
 =-\mathcal G(x_0'h\,\dd v;z)
 =\mathcal G(\Pi_\beta p-p;z).
\]
Thus the transform of this interpolation difference has an explicit
polynomial preimage after division by $z$.  Each step of the column
recursion below produces such a difference.

\emph{One column at a time.}
The interpolation operator supplies a polynomial preimage of each
successive column coefficient of the quotient.  This is where the
special numerator in \eqref{ker-target} is used.

Write $Q(D,w)=\sum_{\ell\geq0}Q_\ell(D)w^\ell$ and
$K(D;z,w)=\sum_{\ell\geq0}K_\ell(D;z)w^\ell$.  Each fixed
$D$-coefficient has only finitely many nonzero terms in these sums.
Equation \eqref{ker-K} gives
\begin{align}
 zK_0&=Q(z)^T\eta_{\mathrm{ref}}^{-1}-\eta_{\mathrm{ref}}^{-1},
 \label{ker-K-zero}\\
 zK_\ell&=Q(z)^T\eta_{\mathrm{ref}}^{-1}Q_\ell-K_{\ell-1}
 \qquad(\ell\geq1).
 \label{ker-K-recur}
\end{align}
For the $j$th column set
\[
 p_{0,j}
 =-\dd\left(\frac{\sum_i(\eta_{\mathrm{ref}}^{-1})_{ij}(\beta_i-g_i)}{\dd x_0}\right)
 \in\mathcal P[[D]].
\]
The minus sign follows from \eqref{ker-ibp}.  Equation
\eqref{ker-K-zero} and integration by parts give
\[
 z\mathcal G(p_{0,j};z)
 =F_0(z)^T\bigl(Q(z)^T\eta_{\mathrm{ref}}^{-1}
                    -\eta_{\mathrm{ref}}^{-1}\bigr)e_j
 =zF_0(z)^TK_0(z)e_j.
\]
Cancellation of $z$ in formal series proves the claimed polynomial
preimage of this column.

Suppose the $j$th column of $F_0(z)^TK_{\ell-1}(z)$ equals
$\mathcal G(p_{\ell-1,j};z)$ for a polynomial-form series.  Evaluating
\eqref{ker-K-recur} at $z=0$ shows that
\[
 \sum_i\beta_i(\eta_{\mathrm{ref}}^{-1}Q_\ell)_{ij}
   =\Pi_\beta p_{\ell-1,j}.
\]
Both sides belong to the free span of the $N$ interpolating forms
over $\C[[D]]$.  Their critical values agree, so the invertible
value matrix gives equality in this span.

Apply the preceding integration-by-parts
identity with $p=p_{\ell-1,j}$: its last expression is the right-hand side
of \eqref{ker-K-recur} after multiplication by $F_0(z)^T$ and
application to $e_j$.  Cancelling $z$ shows that the $j$th column
of $F_0(z)^TK_\ell(z)$ equals
\[
 \mathcal G(p_{\ell,j};z),
 \qquad p_{\ell,j}=\mathcal D_\beta p_{\ell-1,j}\in\mathcal P[[D]].
\]

\emph{Two-variable representability and uniqueness.}
To recover a bidifferential from the column preimages, put
\[
 V=F_0(z)^T\C[z]^N,
 \qquad U=\mathcal G(\mathcal P;z)\subset V,
\]
both regarded as complex vector spaces of vector-valued formal series.
The natural map from $V\otimes V$ to matrices of bivariate formal
series is injective. Indeed, multiplying on the left by
$F_0(z)^{-T}$ and on the right by $F_0(w)^{-1}$ reduces this map
to the standard inclusion of polynomial tensors.
The preceding induction proves that every $D$-coefficient of
$F_0(z)^TK(z,w)F_0(w)$ lies in $U\otimes_\C V$.  Since
$K(z,w)^T=K(w,z)$, it also lies in $V\otimes_\C U$.  Choose an algebraic
complement $V=U\oplus W$.  The resulting direct-sum decomposition of
$V\otimes V$ proves
\[
 (U\otimes V)\cap(V\otimes U)=U\otimes U.
\]
Only finite tensors are used at each $D$-order; no interchange with an
infinite tensor completion occurs.  Injectivity in
Lemma~\ref{ker-reduction} gives the unique polynomial preimage asserted
in \eqref{ker-target}.  It also implies symmetry of that preimage.

\emph{The strict degree estimate.}
Existence has now been proved in the polynomial image, and uniqueness
and symmetry follow from its injectivity.  The remaining issue is the
degree required by the gap theorem.  Give $z,w$ weight $N-1$ and the
$(j,k)$ tensor basis vector weight $n_j+n_k$.  Reduction and
\eqref{ker-hyp-degree} imply that the $i$th row of $[D^r]Q$ has weight at
most $n_i+Nr$.  Every nonzero pairing entry has $n_i+n_j=N-3$.  Consequently
the numerator of $[D^r]K$ has weight at most $Nr+N-3$.
Multiplication by $z+w$ raises the weight of a nonzero polynomial tensor
by exactly $N-1$: on its highest-weight part it is multiplication by a
nonzero polynomial in an integral domain, separately in each tensor
component.  Thus $[D^r]K$ has weight at most $Nr-2$.  Tensor strictness in
Lemma~\ref{ker-reduction} transfers this bound to its polynomial
preimage.  This is \eqref{ker-bound}.
\end{proof}

\begin{remark}
The bound $Nr-2$ is the pairing weight $N-3$ minus the loop
weight $N-1$, together with the deformation weight $Nr$.
The simple-pole condition at the origin enters interpolation and
injectivity.  Allowing double poles would admit the nonzero form
$\dd x_0=(v^{N-2}-v^{-2})\,\dd v$, whose Gaussian transform
vanishes.  For every $N$ the prescribed one-point forms satisfying
the hypotheses determine the two-point correction.

\end{remark}

\subsubsection{Normalization after the physical-coordinate scaling}
\label{ker-application}

We apply Proposition~\ref{ker-polynomial} to the calibrated quintic
rows.  Before scaling, the Gaussian matrix of $\alpha_i$ at phase
$X$ is $F^{\mathrm{osc}}$ of \eqref{per-F-calibration}, denoted $F$
locally in Lemma~\ref{per-unit-normalization}. Its normalized rows form
the physical matrix $\mathcal F_{\mathrm{phys}}=
\operatorname{diag}(m_i)F^{\mathrm{osc}}$. In these formal coordinates,
Lemma~\ref{per-unit-normalization} identifies this matrix with the
coefficientwise Laurent expansion of $\Psi_{\mathrm{nf}}R_c$.
After scaling, $F(D,z)$ and $F_0(z)$ are the transforms of the
transported forms $\beta_i$ and reference forms $g_i$, respectively,
both at the fixed phase $x_0$.  Their difference in
\eqref{ker-target} determines the polynomial bidifferential.
Restoring the physical scale will identify its edge with that
prescribed by $R_c$.

We now specialize the preceding algebraic theorem to $N=5$,
restore $D=\epsilon^5$, and choose
\[
 (n_0,n_1,n_2,n_3,n_4)=(0,-1,3,2,1),\qquad
 a_\alpha=\zeta^{-\alpha},\quad\zeta=e^{2\pi i/5}.
\]
Fix the Morse-coordinate signs by
\begin{equation}\label{ker-saddle-signs}
 \frac{\dd s_{a_\alpha}}{\dd v}(a_\alpha)
 =(-1)^\alpha\sqrt5\,a_\alpha.
\end{equation}
Fractional powers of $\zeta$ use the displayed exponential.  Then
the leading Gaussian matrix is literally the normalized-flat to
canonical transition matrix divided by $\sqrt5$:
\begin{equation}\label{ker-leading-Psi}
 F_0(0)_{i\alpha}
 =\frac{\zeta^{\alpha(i-3/2)}}{\sqrt5}
 =\frac{\Psi_{i\alpha}}{\sqrt5},\qquad
 \eta_{\mathrm{flat}}=5\eta_{\mathrm{ref}}.
\end{equation}
The chosen branches therefore give the prescribed signs for each
canonical column.

At $w=\epsilon ca$, $a^5=1$, the unit form in
\eqref{per-holomorphic-rows} has value $(\sqrt5\Pi c)^{-1}\,\dd w$
by \eqref{per-critical-normalizations}.
The cyclic equations \eqref{eq:frame-jet-operators} give the remaining
values. We use the multipliers \eqref{per-normalized-factors}, whose
pairing was checked in Proposition~\ref{per-frame-pairing}.

Recall from Section~\ref{per-sec-flatten} that the scaling
$s_D(v)=\epsilon c v$ gives the preflattened forms
\begin{equation}
 \beta_i^{\mathrm{pre}}(D,v)
 =\sqrt5\epsilon^{-2}m_i\,s_D^*\alpha_i.
 \label{ker-preforms}
\end{equation}
The factor $\epsilon^{-2}$ is the Gaussian normalization when the phase
and loop variable are scaled by $\epsilon^4$.  Substitution in the five
forms gives, respectively,
\begin{align*}
 \beta_0^{\mathrm{pre}}
 &=\sqrt5\Pi c f_0(Dc^5v^5,D)\,\dd v,\\
 \beta_1^{\mathrm{pre}}
 &=\left(-\Pi Jv^{-1}
    +\sqrt5\Pi JDc^5v^4f_1(Dc^5v^5,D)\right)\dd v,\\
 \beta_2^{\mathrm{pre}}
 &=\frac{\sqrt5c^4}{\Pi J}v^3f_2(Dc^5v^5,D)\,\dd v,\\
 \beta_3^{\mathrm{pre}}
 &=\frac{\sqrt5c^3}{\Pi}v^2f_3(Dc^5v^5,D)\,\dd v,\\
 \beta_4^{\mathrm{pre}}
 &=\sqrt5c^2vf_4(Dc^5v^5,D)\,\dd v.
\end{align*}
These formulas explicitly show that every $D^r$ coefficient is a Laurent
polynomial of degree at most $n_i+5r$, with at most a simple pole at zero.
The cyclic saddle-value equations imply
\[
 \beta_i^{\mathrm{pre}}|_{v=a}=a^{-i}\,\dd v
 =a^{n_i}\,\dd v.
\]
The leading forms are $g_i$; this also follows from the preceding degree
bound, their root characters, and their saddle values.

By Lemma~\ref{per-flattening}, the inverse coordinate $k_D=h_D^{-1}$
transports all five rows to the phase $-a(D)x_0$. With the
inverse-Jacobian normalization, this recovers the forms of
Section~\ref{per-sec-flatten},
\begin{equation}
 \beta_i(D,u)=a(D)^{-1/2}k_D^*\beta_i^{\mathrm{pre}}(D,u).
 \label{ker-finalforms}
\end{equation}
The lemma preserves the degree bounds and restores the values $g_i$
at the saddles, verifying \eqref{ker-hyp-values} and
\eqref{ker-hyp-degree}.

To identify the pairing after these operations, begin with the
physical pairing of Proposition~\ref{per-frame-pairing}.
By Lemma~\ref{per-unit-normalization} the
physical normalized-flat matrix is
\[
 \mathcal F_{\mathrm{phys},i\alpha}(z)
 =5i\,m_i\mathcal G_{X,\alpha}(\alpha_i;z),
 \qquad
 \mathcal F_{\mathrm{phys}}(z)^T\eta_{\mathrm{flat}}^{-1}
 \mathcal F_{\mathrm{phys}}(-z)=I.
\]
The scalar factors can be followed directly.  Since
$X(s_D(v))=\epsilon^4X_D(v)$, removal of the one-dimensional
Gaussian factor gives
\[
 \mathcal G_{X_D}(s_D^*\alpha_i;z)
 =\epsilon^2\mathcal G_X(\alpha_i;\epsilon^4z).
\]
Multiplication by $\sqrt5\epsilon^{-2}m_i$ cancels this
$\epsilon^2$ and leaves $\sqrt5/(5i)=1/(i\sqrt5)$ times
the physical normalized-flat matrix.  The Gamma-normalized series remains in the physical matrix.

The matrix of the preflattened forms, with phase $X_D$, is
$(i\sqrt5)^{-1}\mathcal F_{\mathrm{phys}}(\epsilon^4z)$; its constant
column pairing satisfies
\[
 F_{\mathrm{pre}}(z)^T\eta_{\mathrm{ref}}^{-1}
 F_{\mathrm{pre}}(-z)=-I.
\]
Equivalently its leading row metric is $-\eta_{\mathrm{ref}}$.  Changing the phase from $-a(D)x_0$ to $x_0$ and
using \eqref{ker-finalforms} multiplies this matrix by the fixed phase
$i$ and replaces its loop variable by $-a(D)z$.  Hence the final matrix
is exactly
\begin{equation}
 F(D,z)=\frac1{\sqrt5}
 \mathcal F_{\mathrm{phys}}\bigl(-a(D)\epsilon^4z\bigr).
 \label{ker-physical-matrix}
\end{equation}
Since $\eta_{\mathrm{flat}}=5\eta_{\mathrm{ref}}$, the two factors
$1/\sqrt5$ cancel the factor five in the inverse pairing.  Thus
\eqref{ker-hyp-symplectic} follows with exactly the reference metric.
Together with the initial forms, the fixed saddle values and the
degree bound, this proves the hypotheses of
Proposition~\ref{ker-polynomial}.  The resulting polynomial
bidifferential realizes the prescribed edge in reference
coordinates.  We now identify its physical loop variable.

Restoring the physical spectral coordinate gives

\[
 x_{\mathrm{phys}}=2X=-2a(D)\epsilon^4x_0.
\]
A constant rescaling $x\mapsto\kappa x$ sends the DOSS loop variable to $Z/\kappa$.
Consequently the physical calibration is
\begin{equation}
 P_{\mathrm{phys}}(Z)
 =P_{\mathrm{DOSS}}\!\left(\frac{Z}{-2a(D)\epsilon^4}\right)
 =F\!\left(\frac{Z}{a(D)\epsilon^4}\right)^TF_0(0)^{-T}.
 \label{ker-physical-loop}
\end{equation}
The same expression is obtained directly from
$\exp(-a(D)\epsilon^4x_0/z_{\mathrm{phys}})$ by setting
$z_{\mathrm{phys}}=-Z$.  Thus there is no residual factor two in the
identification after the physical scaling has been extracted.

Indeed $\mathcal F_{\mathrm{phys}}=\Psi R_c$ and
$F_0(0)=\Psi/\sqrt5$, so substitution in the preceding equation gives
\[
 P_{\mathrm{phys}}(Z)
 =\frac1{\sqrt5}(\Psi R_c(-Z))^T\sqrt5\Psi^{-T}
 =R_c(-Z)^T=R_c(Z)^{-1}.
\]
This identifies the physical series, to all loop orders, with the
inverse of the calibration used in Definition~\ref{def:conifold-potential}.

The coordinate change from $x_0$ to $\kappa x_0$ also contributes
an inverse factor $\kappa^{-1}$ to the edge series; its cancellation
with the rescaled denominator is recorded in Section~\ref{app-completion}.

\begin{remark}
\label{ker-first-order}
In the following scalar expansions the coefficient of $\dd v$ is
displayed for each $\beta_i^{\mathrm{pre}}$.  The scalar expansion
$\sqrt5\phi=1-\delta/10-3w^5/10+O_{\mathrm{wt}}(10)$ gives
$\beta_0^{\mathrm{pre}}=1-\frac3{10}D(v^5-1)+O(D^2)$.
Writing $\Pi=1+p_1D+O(D^2)$ gives
$\Pi J=-1+(p_1-2/5)D+O(D^2)$ and
\[
 \beta_1^{\mathrm{pre}}
 =v^{-1}+(p_1-2/5)D(v^4-v^{-1})+O(D^2).
\]
The cyclic equation and the phase derivative give
\[
 \beta_2^{\mathrm{pre}}
 =v^3-\frac25D(v^8-v^3)+O(D^2).
\]
Indeed, the order-$D$ differentiated term in the normalized equation
for row $1$ vanishes, and
\[
 X_D'=-(v^3-v^{-2})+\frac25D(v^8-2v^3+v^{-2})+O(D^2).
\]
For a reference exponent $n$, the $a$ and $h_D$ of
Remark~\ref{per-checks} give the Jacobian correction in
\eqref{ker-finalforms}.  Specifically,
$k_D(v)=v+(2D/45)v(v^5-1)+O(D^2)$, so
$a(D)^{-1/2}k_D(v)^n k_D'(v)$ adds
$2(n+6)/45$ to the coefficient of $Dv^n(v^5-1)$.
For row $2$, $n=3$ gives $+2/5$, cancelling the preflattened
coefficient $-2/5$.

This is consistent with symplecticity: a nonzero correction of that
shape in this row would produce an unmatched $z^2$ term in the
first-order symplectic identity.
\end{remark}

\emph{The physical spectral curve.}
In the original spectral coordinate $w$ of Lemma~\ref{per-unit-normalization},
write $v(w)=h_D(w/(\epsilon c))$ for the flattened coordinate and
$v_i=v(w_i)$ for its value in each argument. The full local formal
spectral data are
\[
 \begin{aligned}
 x_{\mathrm{TR}}(w,D)
   &=2X(w,\delta)=-\frac{2\delta}{w}+2V(w),\\
 y(w,D)
   &=-\frac{5i\,c}{2\Pi}\int_0^w\phi(\xi,\delta)\,\dd\xi,\\
 B_{\mathrm{phys}}(w_1,w_2)
   &=\left(\frac{1}{(v_1-v_2)^2}
       +\sum_{j\geq1}D^j b_j(v_1,v_2)\right)
       v'(w_1)v'(w_2)\,\dd w_1\,\dd w_2 .
 \end{aligned}
\]
The second line is the coefficientwise primitive of $-5i\alpha_0/2$
with $y(0,D)=0$, by \eqref{per-unit-form} and \eqref{per-dy}.
The last line pulls back $B_D$ in both variables at fixed $D$;
its symmetric polynomials $b_j$ realize the calibrated two-point
difference \eqref{ker-target}. Recursion uses these germs at the
five saddles $w_\alpha=\epsilon c\,\zeta^{-\alpha}$, expanded in
$w/(\epsilon c)-\zeta^{-\alpha}$. In the flattened coordinate
these functions take the form $x_{\mathrm{TR}}=A(D)\epsilon^4x_0(v)$ and
$y=C(D)\epsilon\widehat y(D,v)$ given in Theorem~\ref{thm:conifold-gap}.

\subsection{The vacuum and analytic regularity}
\label{sec:completion}

\subsubsection{The no-leg comparison}

Lemma~\ref{per-unit-normalization} identifies the metric, the unit
and its translation from the calibrated one-forms.  The polynomial
bidifferential realizes the edge in reference coordinates. To compare
the two vacua one must also convert that edge to the physical scale
of both local coordinates. Once the resulting edge agrees with
\eqref{eq:defined-conifold-graph-data}, the marked correspondence of
\cite[Theorem~4.1]{DOSS} identifies the TR one-point differential
with the Givental graph sum with one ordinary leaf. Marked derivatives
alone leave a genus-dependent constant in the unmarked potential.
Lemma~\ref{lem:vacuum-closing} fixes that constant by taking the
residue with the physical primitive of $y\,\dd x$.
Section~\ref{app-completion} checks the edge rescaling and applies
the lemma to the potential of Definition~\ref{def:conifold-potential}.

\subsubsection{Local holomorphy at fixed loop order}

To bound the poles of the specified potential we first bound its
calibration at each loop order. Before integration by parts, the
transverse amplitude has convergent coefficients. After scaling, each
Gaussian coefficient at a fixed saddle uses only finitely many
derivatives of the phase and amplitude.

\begin{proposition}
\label{prop:analytic-calibration}
In the normalized flat and canonical bases, the loop-degree-$k$
coefficients of $R_c$ and $R_c^{-1}$ belong entrywise to
\begin{equation}\label{eq:analytic-R-bound}
 \epsilon^{-4k}\C\{D\}.
\end{equation}
\end{proposition}

\begin{proof}
On the chosen punctured sector $S$, the saddle of column $\alpha$ is
$w_\alpha=\epsilon c a_\alpha$, where $a_\alpha=\zeta^{-\alpha}$.
The four transverse directions at fixed $w$ have a nondegenerate
quadratic form, and the reduced phase $X$ has a nondegenerate saddle
at $w_\alpha$. In the transverse Morse coordinates the phase is
$X(w,\delta)+\sum_\nu\xi_\nu^2/(2w)$. Contracting first in $\xi$
gives \eqref{per-transverse-amplitude}. Contracting these coefficients
in $w$ completes the evaluation of the original five-variable
stationary functional. At degree $m$, only transverse
orders $0\leq k\leq m$ occur, and both contractions use finite Taylor
jets. These are identities of analytic coefficient functions on $S$.

The longitudinal Jacobian and the Euler insertion together give
$-5c$ after removing the transverse Gaussian factor. Multiplication
by $-i$ in $\mathfrak s_\alpha=-iz\theta\mathcal J_\alpha$ and by
$U_0=\Pi^{-1}$ therefore gives, from \eqref{per-longitudinal-amplitude},
\[
 m_0 e^{-U^{\mathrm{LG}}_\alpha/z} U_0\mathfrak s_\alpha
 =5i\,m_0\frac c\Pi
   \sum_{k\geq0} z^k
      \mathcal G_{X,\alpha}\bigl(w^k a_k(w)\,\dd w;z\bigr).
\]
For each $k$ write $a_k(w)=A_k(w^5)$ with
$A_k(\sigma)\in\C\{\sigma\}$, as in \eqref{per-transverse-amplitude}.

With $s_D(v)=\epsilon cv$ and $X\circ s_D=\epsilon^4X_D$, the
critical exponential cancels in the change of variable in
\eqref{per-Gaussian-transform}.  The chosen square roots satisfy
$\sqrt{-2\pi z}=\epsilon^2\sqrt{-2\pi\,\epsilon^{-4}z}$, giving
\[
 \mathcal G_{X,\alpha}(\gamma;z)
 =\epsilon^{-2}\mathcal G_{X_D,\alpha}
                 (s_D^*\gamma;\epsilon^{-4}z).
\]
The pullback of the $k$th amplitude is
\[
 s_D^*(w^ka_k(w)\,\dd w)
   =(\epsilon c)^{k+1}v^k A_k(Dc^5v^5)\,\dd v .
\]
With $m_0=\Pi\epsilon$, the scalar factor apart from $5i$ is
\[
 m_0\,\frac c\Pi\,\epsilon^{-2}(\epsilon c)^{k+1}
     =c^2(\epsilon c)^k.
\]

The scaled phase is holomorphic near $(D,v)=(0,a_\alpha)$. In
\eqref{per-reduced-X} the scaled pole term is $-\delta/(Dcv)$, with
$\delta/D$ holomorphic by \eqref{per-c-delta}, and
$V(w)\in w^4\C\{w^5\}$ by \eqref{per-V-series}. Scaling the direct derivative
formula \eqref{per-X-derivative} gives \eqref{per-XD}, hence $X_D'(a_\alpha)=0$ and
$X_D''(a_\alpha)=-5a_\alpha^2\ne0$, as in \eqref{per-Hessian-XD}.  A local analytic Morse
coordinate, with the square root chosen above, thus depends
holomorphically on $D$.  For $j,k\ge0$ set
\[
 C_{j,k,\alpha}(D)=[\tau^j]\,\mathcal G_{X_D,\alpha}
       \bigl(v^k A_k(Dc^5v^5)\,\dd v;\tau\bigr).
\]
The Gaussian moment of order $j$ uses only the degree-$2j$
Taylor coefficient of the pulled-back amplitude in the Morse
coordinate. It therefore depends on finite jets of the analytic
phase and amplitude, and $C_{j,k,\alpha}\in\C\{D\}$. Extracting
degree $m$ at the physical loop variable $z$ now gives
\begin{equation}\label{eq:analytic-physical-row}
 [z^m]\mathcal F^{\mathrm{an}}_{0\alpha}
 =5i c^2\epsilon^{-4m}
   \sum_{k=0}^m D^k c^k C_{m-k,k,\alpha}(D)
 \in\epsilon^{-4m}\C\{D\}.
\end{equation}
Indeed, $z^k$ leaves degree $m-k$ in the loop variable $\epsilon^{-4}z$,
so $\epsilon^k\epsilon^{-4(m-k)}=\epsilon^{-4m}D^k$.
At degree zero, $a_0(w_\alpha)=1/(\sqrt5 c^2)$ and the chosen
square root is $s_\alpha'(w_\alpha)=i(-1)^\alpha\sqrt5\epsilon
a_\alpha/c$. Thus the leading coefficient is
$5i m_0(c/\Pi)a_0(w_\alpha)/s_\alpha'(w_\alpha)
=(-1)^\alpha/a_\alpha=\zeta^{-3\alpha/2}$, the $(0,\alpha)$ entry of
$\Psi_{\mathrm{nf}}$. In particular it is $1$ in column $\alpha=0$.

For the remaining rows, set
$r_i=e^{-U_\alpha^{\mathrm{LG}}/z}U_i\mathfrak s_\alpha$. The
cyclic operators \eqref{eq:frame-jet-operators} act with the
critical exponential restored. Since $\theta U_\alpha^{\mathrm{LG}}
=\zeta^\alpha/\epsilon$ and $m_{i+1}/(I_{i+1,i+1}m_i)=\epsilon$,
the normalized rows $\bar r_i=m_i r_i=\mathcal F^{\mathrm{an}}_{i\alpha}$
satisfy
\begin{equation}\label{eq:analytic-row-recursion}
 \bar r_{i+1}=\bigl[\zeta^\alpha+
 z\epsilon(\theta-\theta\log m_i)\bigr]\bar r_i,
 \qquad 0\leq i\leq3.
\end{equation}
Each $m_i$ is a power of $\epsilon$ times a holomorphic unit, so
$\theta\log m_i\in D^{-1}\C\{D\}$ and
\begin{equation}\label{eq:analytic-row-bound}
 \epsilon(\theta-\theta\log m_i)
 \bigl(\epsilon^{-4(k-1)}\C\{D\}\bigr)
 \subseteq\epsilon^{-4k}\C\{D\}.
\end{equation}
Induction on $i$ now gives the bound \eqref{eq:analytic-R-bound}
for every coefficient of all five rows. By the analytic scalar and
five-row comparison in Lemma~\ref{per-unit-normalization},
$\mathcal F^{\mathrm{an}}=\Psi_{\mathrm{nf}}R_c$ on $S$.
Multiplication by the inverse of the constant
matrix $\Psi_{\mathrm{nf}}$ gives the asserted bound for $R_c$.
Writing $R_c=I+\sum_{k\geq1}R_kz^k$ and
$P=I+\sum_{k\geq1}P_kz^k$, the finite recursion
$P_k=-R_k-\sum_{j=1}^{k-1}R_jP_{k-j}$ gives the same bound for $P$.

Thus the degree-$m$ Laurent coefficients identified in
Lemma~\ref{per-unit-normalization} for the normalized matrix
$\mathcal F^{\mathrm{an}}=\Psi_{\mathrm{nf}}R_c$ lie in
$\epsilon^{-4m}\C[[D]]$.
\end{proof}

At fixed genus the dimension of the vertex moduli spaces bounds both
the number and degree of these calibration coefficients.

\begin{proposition}
\label{prop:analytic-vacuum}
For every $g\geq2$, the specified conifold graph potential satisfies
\begin{equation}\label{eq:analytic-vacuum-bound}
 F_g^c\in D^{2-2g}\C\{D\}.
\end{equation}
\end{proposition}

\begin{proof}
In normalized canonical coordinates,
$\Delta_\alpha=\zeta^{3\alpha}\Pi^2\epsilon^2$.

A coefficient $z^pw^q$ of the edge quotient uses coefficients of
$P$ with total loop degree $p+q+1$.  A translation coefficient of
degree $d$ uses $P_{d-1}\mathbf u_c$.  Since
$\mathsf T=z(\mathbf u_c-P\mathbf u_c)=O(z^2)$, every translation
marking has $d\geq2$; no degree-zero or degree-one marking remains
to create an unbounded family at fixed dimension.
A vertex contributes $\epsilon^{2g_v-2+n_v}$ times a holomorphic
factor.  By Proposition~\ref{prop:analytic-calibration}, an edge
with descendant degrees $p_e,q_e$ contributes
$\epsilon^{-4(p_e+q_e+1)}\C\{D\}$; a translation marking of degree
$d_\ell\geq2$ contributes
$\epsilon^{-4(d_\ell-1)-1}\C\{D\}$.  The extra $-1$ is the
power of $\epsilon$ in the canonical unit
$\Delta_\alpha^{-1/2}$.

For a graph with $M$ translation markings, sum the vertex dimension
conditions $\sum d=3g_v-3+n_v$ over its vertices. Together with
$\sum_v n_v=2|E|+M$ and $g=\sum_vg_v+|E|-|V|+1$, this gives
\begin{equation}\label{eq:analytic-graph-identities}
 \sum_v(2g_v-2+n_v)=2g-2+M,\qquad
 \sum_e(p_e+q_e+1)+\sum_\ell(d_\ell-1)=3g-3.
\end{equation}
Hence every nonzero graph has the common extracted power
\begin{equation}\label{eq:analytic-total-power}
 \epsilon^{2g-2+M-4(3g-3)-M}
 =\epsilon^{10-10g}=D^{2-2g}.
\end{equation}
Since each edge or translation uses at least one unit of loop degree,
\eqref{eq:analytic-graph-identities} bounds $|E|+M$ by $3g-3$.
Stability bounds the vertices, so the sum ranges over finitely many
decorated graphs and uses only $P_0,\ldots,P_{3g-3}$.  For this
genus the holomorphic factors can therefore be taken on a common
$D$-disc.  After extracting the invariant power
$D^{2-2g}$ in \eqref{eq:analytic-total-power}, their finite sum
proves $D^{2g-2}F_g^c\in\C\{D\}$ for the specified graph potential.
\end{proof}

\subsubsection{Construction of the normalized datum and completion of the proof}
\label{app-completion}

We now assemble the physical spectral data and compare their vacuum
with the specified graph potential.

Write the final unit form in \eqref{ker-finalforms} as
\[
 \beta_0(D,v)=r(D,v)\,\dd v,
 \qquad r(D,v)=1+\sum_{j\geq1}D^j r_j(v),
 \qquad \deg r_j\leq5j.
\]
Set $r_*(D)=r(D,0)$, a formal unit since $r_*(0)=1$, and define
\begin{equation}
 \widehat y(D,v)=\frac{1}{r_*(D)}\int_0^v r(D,s)\,\dd s,
 \qquad
 A(D)=-2a(D),\qquad
 C(D)=-\frac{i\sqrt5\,a(D)^{1/2}}{2\Pi(D)}r_*(D).
 \label{app-normalized-y}
\end{equation}
Integrating coefficientwise, the constant-in-$s$ term $r_*$ gives
exactly $v$ after division by $r_*$. The difference $r(D,s)-r_*$ is
divisible by $s$, so its integral is divisible by $v^2$.
Integration raises the degree by one and scalar division preserves
the resulting bound at each order. Thus
\begin{equation}
 \widehat y=v+\sum_{j\geq1}D^jf_j(v),
 \qquad f_j\in v^2\C[v],\qquad \deg f_j\leq5j+1.
 \label{app-y-bounds}
\end{equation}
Equations \eqref{ker-preforms} and \eqref{ker-finalforms}, with
$m_0=\Pi\epsilon$, give the pushed-forward physical unit form exactly as
\[
 \dd y=-\frac{5i}{2}\alpha_0
 =-\frac{i\sqrt5\,\epsilon a(D)^{1/2}}{2\Pi(D)}\beta_0.
\]
With $y(0)=0$, the physical one-point data are therefore
\begin{equation}
 x=A(D)\epsilon^4x_0(v),\qquad
 y=C(D)\epsilon\widehat y(D,v).
 \label{eq:completion-scaled-data}
\end{equation}
The nonzero leading values $A(0)=-2$ and
$C(0)=-i\sqrt5/2$ show that these are formal scalar units.
Their product is determined below by the exact period.  For the
two-point datum, Proposition~\ref{ker-polynomial} gives

\begin{equation}
 B_D(v,u)=B_0(v,u)+\sum_{j\geq1}D^j b_j(v,u)\,\dd v\,\dd u,
 \qquad \deg b_j\leq5j-2.
 \label{app-B-bounds}
\end{equation}
Thus \eqref{app-y-bounds} and \eqref{app-B-bounds} verify the polynomial
bounds of Theorem~\ref{xy-local-gap}: the only nonzero root orders are
$r=5j$, with $D=\epsilon^5$.

The coordinate changes fix zero and preserve the residue of
$y\,\dd x=ACD\,\widehat y\,\dd x_0$. Here the linear term gives
$\Res_{v=0}v\,\dd x_0=-1$, and the $v^2$-divisible corrections in
\eqref{app-y-bounds} make $f_j(v)(v^3-v^{-2})\,\dd v$ polynomial.
Hence \eqref{per-t-residue} gives
\begin{equation}
 -A(D)C(D)D=t.
 \label{eq:completion-exact-scale}
\end{equation}
The physical scale $\lambda=ACD=-t$ is holomorphic with
$\lambda/\epsilon^5$ a unit, since $t/D$ is a holomorphic unit.

For the comparison with Definition~\ref{def:conifold-potential},
Lemma~\ref{per-unit-normalization} gives the physical metric and
unit slopes, and \eqref{per-loop-dictionary} gives the unit series
in terms of $P=R_c^{-1}$. It remains to convert the two ends of the
reference edge to physical coordinates. Equations
\eqref{ker-saddle-signs} and \eqref{ker-physical-loop} fix its branch
signs and its loop convention.
Put $\kappa=-2a(D)\epsilon^4$ and let $E_0$ denote the
edge series before the physical rescaling.  The local coordinate change
$s_{\mathrm{phys}}=\sqrt\kappa\,s$ multiplies a regular coefficient
of $s^{2p}t^{2q}\,\dd s\,\dd t$ by $\kappa^{-(p+q+1)}$.
Consequently \eqref{ker-doss-conversion} gives
\[
 E_{\mathrm{phys}}(Z,W)=\kappa^{-1}E_0(Z/\kappa,W/\kappa)
 =\frac{I-F\!\left(\frac{Z}{a\epsilon^4}\right)^T
       \eta_{\mathrm{ref}}^{-1}
       F\!\left(\frac{W}{a\epsilon^4}\right)}{Z+W}.
\]
The pairing identity $F_0(0)F_0(0)^T=\eta_{\mathrm{ref}}$
following \eqref{ker-pairing} gives
$\eta_{\mathrm{ref}}^{-1}=F_0(0)^{-T}F_0(0)^{-1}$.
Inserting these factors into the numerator and using
\eqref{ker-physical-loop} gives the physical form of \eqref{ker-doss-edge},
\[
 E_{\mathrm{phys}}(Z,W)
 =\frac{I-P_{\mathrm{phys}}(Z)P_{\mathrm{phys}}(W)^T}{Z+W}
 =\frac{I-P(Z)P(W)^T}{Z+W}.
\]
Thus the inverse scale cancels the rescaled edge denominator exactly.
The unit-restoring translation identified coefficientwise in
Lemma~\ref{per-unit-normalization} is
\[
 \mathsf T(z)=z(\mathbf u_c-P(z)\mathbf u_c),
\]
as prescribed in \eqref{eq:defined-conifold-graph-data}. With all
three local inputs identified, Lemma~\ref{lem:vacuum-closing} applied
to the physical primitive now gives
\[
 F_g^{\mathrm{TR}}=\mathscr G_{g,0}=F_g^c.
\]
Here $\mathscr G_{g,0}$ is the connected unmarked Givental sum in
Definition~\ref{def:conifold-potential}, with its inverse
automorphism weights.

Let $\mathcal F_g(D)$ denote the TR vacuum of
$(x_0,\widehat y,B_D)$.  Homogeneity under scaling $y\,\dd x$, together
with \eqref{eq:completion-exact-scale} and the preceding unmarked
comparison, yields
\begin{equation}
 F_g^c(D)=(A(D)C(D)D)^{2-2g}\mathcal F_g(D)
        =(-t)^{2-2g}\mathcal F_g(D).
 \label{eq:completion-homogeneity}
\end{equation}
By Corollary~\ref{mom-weighted-gap} with $N=5$ and
$\epsilon^{5j}=D^j$, the normalized vacuum differs from its reference
value by an element of $D^{2g-2}\C[[D]]$.
Proposition~\ref{gauss-reference-constant} evaluates the vacuum
of $x_0=v^4/4+v^{-1}$, $y_0=v$ and $B_0$, giving
\[
 \mathcal F_g(D)-\frac{B_{2g}}{2g(2g-2)}
 \in D^{2g-2}\C[[D]].
\]

For example, a genus-two correction $bD$ in the normalized vacuum
would produce $(-t)^{-2}bD$, a simple physical pole since $t/D$ is
a unit.  The moment bound forces $b=0$, just as it removes all
orders $1,\ldots,2g-3$ in genus $g$.  Since $t/D$ is a holomorphic unit and $2-2g$ is even,
\begin{equation}
 F_g^c(t)-\frac{B_{2g}}{2g(2g-2)}t^{2-2g}\in\C[[t]].
 \label{eq:completion-formal-gap}
\end{equation}
Finally Proposition~\ref{prop:analytic-vacuum} supplies a convergent
Laurent expansion with only finitely many negative coefficients.
Equation~\eqref{eq:completion-formal-gap} removes all of them except the
displayed leading term.  The remainder therefore belongs to $\C\{t\}$,
which proves Theorem~\ref{thm:conifold-gap}.

\section{One-node toric mirror curves}
\label{sec:toric}

\subsection{The toric statement and its geometric inputs}
\label{sec:xy-toric-statement}

An ordinary node gives a two-sheeted neck, and its two ramification
points form the distinguished block of the local theory.  The other
recursion disks form the regular block.  Smoothing the node couples
these blocks through the normalized fundamental bidifferential of
the smooth fiber.  To apply Theorem~\ref{xy-regular-extension} we
must put both the neck data and the mixed couplings into its weighted
polynomial form.  The analytic data on the neck have Laurent modes
coming from its two ends.  The residue defining the vacuum permits
a polynomial representative for each such mode, and estimates on
the two plumbing collars relate its degree to its parameter order.

Let $q$ be a coordinate transverse to the nodal divisor and $s$ a
tuple of coordinates along it, centered at $s_0$ in the spectator
directions.  Write $\Sigma_{q,s}$ for the closure of the affine
mirror curve $H(X,Y;q,s)=0$ in the toric surface of its Newton
polygon.  Here $X,Y$ are the coordinates of the dense torus, and
$H$ is a Laurent polynomial with holomorphic parameter coefficients.
The punctures are the marked intersections of $\Sigma_{q,s}$ with
the toric boundary.  Away from the nodal divisor the compactified
fibers are smooth.  On a smooth fiber an integer framing $f$
selects the projection differential $\dd\log X+f\dd\log Y$.
A good framing avoids the finite exceptional sets for puncture
residues and for the limiting projection in
\cite[Proposition~2.1]{CCFZ}.  Thus the differential has nonzero
residue at every puncture, is nonzero on each normalized nodal
tangent branch, and has only simple zeros away from the
node.  Exactly two simple zeros approach the node on the nearby
fibers.  All other zeros remain separated from the neck and the
punctures.  The differential $\dd\log Y$ is regular and nonzero
at every recursion point, so a local branch of $y=\log Y$ has
nonzero slope there in a Morse coordinate.  With these residues at the
punctures, ordinary Eynard--Orantin recursion applies.

A conifold-adapted polarization is the family of $A$-cycle markings
of \cite[Section~2, Proposition~2.4]{CCFZ}.  For a nonseparating node
the oriented vanishing cycle $\gamma$ is the first $A$-cycle.  On
each simply connected parameter chart its dual crosses the neck and
is completed in the exterior.  For a separating node one uses the
limiting componentwise $A$-markings in families.  The associated
bidifferential $B^c_{q,s}$ is symmetric and holomorphic off the
diagonal of the compactified smooth fiber.  In a local coordinate
$\xi$ its diagonal singularity is
$\dd\xi_1\,\dd\xi_2/(\xi_1-\xi_2)^2$, with holomorphic remainder,
and its $A$-periods in either variable vanish.  These conditions
determine the bidifferential on the smooth fiber.

\begin{theorem}[A single toric node]\label{xy-toric-gap}
Let $H(X,Y;q,s)=0$ be a local analytic family of reduced compactified
mirror curves of a smooth toric Calabi--Yau threefold, with fixed
two-dimensional Newton polygon.  Suppose that, at $(q,s)=(0,s_0)$,
the compactified curve has precisely one ordinary node, this node lies
in $(\C^*)^2$, and $H_q$ is nonzero there.  Suppose also that the
compactified central curve is otherwise smooth, the vertex
coefficients are nonzero, and the puncture sections are pairwise
disjoint.  The divisor $q=0$ is the nodal discriminant and $s$ consists
of coordinates along it.

Fix a good integer framing $f$ and a conifold-adapted polarization.
The geometric spectral data on each nearby smooth fiber are
\[
 \mathcal S_{q,s}=
 \bigl(\Sigma_{q,s},\ x_f=\log X+f\log Y,\ y=\log Y,\ B^c_{q,s}\bigr).
\]
Choose logarithm branches on the recursion disks.  Recursion uses
the local functions and their differentials at all the simple zeros
of $\dd x_f$, including the two neck points.  For recursion genus
$g\geq2$ let $F_g^c$ be the free energy of $\mathcal S_{q,s}$ with
the closure \eqref{mom-kernel-convention}.  Orient the collapsing
neck circle $\gamma$ counterclockwise in the annular coordinate of
\eqref{eq:xy-toric-uniformization}, and put
\begin{equation}\label{eq:xy-toric-period}
 t=\frac{1}{2\pi i}\int_\gamma y\,\dd x_f.
\end{equation}
Then $(t,s)$ are holomorphic coordinates near the nodal divisor.
For each fixed $g\geq2$, the EO free energy in this polarization satisfies
\begin{equation}\label{eq:xy-toric-gap}
 F_g^c(t,s)=\frac{B_{2g}}{2g(2g-2)}t^{2-2g}+H_g(t,s),
 \qquad H_g\in\C\{t,s-s_0\}.
\end{equation}
Let $F_g^{\mathrm{reg}}(0,s)$ be the vacuum of the limiting
regular recursion data, obtained by omitting the two neck recursion
points and retaining the entire limiting internal kernel on the
remaining points.  Then
\begin{equation}\label{eq:xy-toric-boundary-value}
 H_g(0,s)=F_g^{\mathrm{reg}}(0,s).
\end{equation}
If there are no regular recursion points, $H_g(0,s)=0$.
The conclusions are locally uniform in the spectator parameters and
hold for either topology of the node.
\end{theorem}

The exact period and the polarization enter at different stages.
The projection-compatible normal form and the marked plumbing
description of \cite[Propositions~2.2--2.4]{CCFZ} identify the neck
and express $t$ in a transverse parameter.  Their collar estimates
\cite[Theorem~3.1 and Corollary~3.3]{CCFZ} control the
bidifferential while the exterior complex structure varies.  Later
their descent theorem \cite[Theorem~4.3]{CCFZ} gives single-valuedness
in the exact period.  Between these geometric steps the moment
inequality supplies cancellation in the vacuum graph sum.

On the square-root cover of the smoothing parameter, with coordinate
$\epsilon$ as in \eqref{eq:xy-toric-normal-form}, the symbol
$F_g^{\mathrm{reg}}(\epsilon,s)$ denotes the vacuum computed on
all the regular recursion disks.  It uses their actual one-point
data and full internal bidifferential at $(\epsilon,s)$.  Its
central value is the quantity in \eqref{eq:xy-toric-boundary-value}.
The following specialization of the moment argument explains why
this value survives in the remainder.

\subsection{The Gaussian moment and the boundary value}

In the neck model the distinguished reference datum is
$(X_2(v),v,B_0)$, with $X_2(v)=v+v^{-1}$. We first compute the
additional vanishing that distinguishes this case of
Lemma~\ref{mom-vanishing}. It applies to the reference moments
before any toric change of coordinates.

\begin{lemma}\label{mom-gaussian-selection}
Let $\omega^0_{h,n}$ be the correlator of the Gaussian reference
datum. For integers $h\geq0$, $n\geq1$ with $\chi=2h-2+n>0$,
and integers $a_i\geq0$, put $W=\sum_{i=1}^n(a_i+1)$. Then
\begin{equation}\label{mom-gaussian-strict}
 \mathcal C_{a_1}\cdots\mathcal C_{a_n}\omega^0_{h,n}\ne0
 \quad\Longrightarrow\quad
 W-2\chi\in2\mathbb Z_{\geq1}.
\end{equation}
\end{lemma}

\begin{proof}
For $N=2$ the auxiliary family of Lemma~\ref{mom-vanishing} is
$x_\rho(w)=w+\rho/w$, $y_\rho=w$. Write $M(\rho)$ for the fixed
moment of its stable correlator. The proof of that lemma gives a
single-valued holomorphic extension to zero with
$M(\rho)=\rho^{-\chi+W/2}M(1)$. We evaluate the extension using
the same finite swap expression on the same distinct circles.
At the endpoint $x_{\rho=0}(w)=w$ the operators of
\eqref{mom-xy-formula} satisfy
\[
 \bigl(\mathcal S(\hbar u\partial_w)-1\bigr)w=0,
 \qquad D_x(f(w)\,dw)=f'(w)\,dw .
\]
At $\rho=0$ the exponential vertex correction vanishes, and $D_x$
has no pole at $w=0$.  Every finite term of the stable swap expression can therefore
have poles only on diagonals $w_i=w_j$.  Integrate first in the
variable on the innermost of the distinct circles.  All its diagonal
poles lie outside its disc, and the polynomial moment primitive adds
no pole inside.  This integral is zero.  For one output the positive
genus coefficient already vanishes because the exponential is $1$.
Thus $M(0)=0$. Whenever $M(1)\ne0$, its exponent $-\chi+W/2$
is a positive integer. This proves \eqref{mom-gaussian-strict}.
\end{proof}

For $(h,n)=(1,1)$ the moment of index $a=1$ vanishes, since its
homogeneity exponent is zero. The index $a=3$ gives exponent one
and lies in the support allowed by the selection rule.

With the extra weight of two at each distinguished vertex, the
general estimate of Theorem~\ref{mom-filtered-graph} leaves only
the isolated regular vacuum at the boundary.
\begin{corollary}
\label{mom-gaussian-boundary}
Under Theorem~\ref{xy-regular-extension} with $N=2$, let
$F_g^{\mathrm{reg}}(\varepsilon,s)$ denote the connected vacuum
computed from the entire actual regular block alone, with its
internal one-point and bidifferential data.  If this block is empty,
set $F_g^{\mathrm{reg}}=0$.  Then
\begin{equation}\label{mom-gaussian-remainder}
 F_g-C_gt^{2-2g}-F_g^{\mathrm{reg}}
 \in\varepsilon^2\mathscr A[[\varepsilon]].
\end{equation}
Under the analytic and descent hypotheses, writing
$H_g=F_g-C_gt^{2-2g}$ gives
\begin{equation}\label{mom-gaussian-boundary-value}
 H_g(0,s)=F_g^{\mathrm{reg}}(0,s).
\end{equation}
For a pure Gaussian block, $H_g\in t\C\{t,s-s_0\}$.
\end{corollary}

\begin{proof}
The strict rule \eqref{mom-gaussian-strict} verifies
Theorem~\ref{mom-filtered-graph} with $q=2$ and $\delta=2$.
Every nonreference graph meeting the distinguished block has at
least one such stable vertex, and therefore at least two extra
powers of $\varepsilon$ after physical scaling.  The only surviving
constant contribution after subtracting the reference pole is the
isolated regular vacuum. Under the analytic hypotheses, $F_g$ is
meromorphic on the cover and $F_g^{\mathrm{reg}}$ is holomorphic by
Theorem~\ref{xy-regular-extension}. Thus
$\varepsilon^{-2}(F_g-C_gt^{2-2g}-F_g^{\mathrm{reg}})$ is
meromorphic. By \eqref{mom-gaussian-remainder} its formal expansion
has nonnegative $\varepsilon$-order and holomorphic spectator
coefficients. Applying the Krull intersection argument in the proof
of Theorem~\ref{xy-local-gap} to this quotient gives
\[
 F_g-C_gt^{2-2g}-F_g^{\mathrm{reg}}
 \in\varepsilon^2\C\{\varepsilon,s-s_0\}.
\]
Evaluation at $\varepsilon=0$ gives \eqref{mom-gaussian-boundary-value}.
The descent hypothesis applies to the full $H_g$. Its value at
$t=0$ is therefore the central value of the actual regular block,
even when that block is given on the root cover. In particular
$H_g$ vanishes there when the regular block is empty. In general,
the descended holomorphic germ satisfies
\[
 H_g(t,s)-F_g^{\mathrm{reg}}(0,s)\in t\C\{t,s-s_0\}.
\]
Indeed $t=-\varepsilon^2u$ with $u$ a unit, so the gain of two in
root order yields one power of the period after subtracting the
central value.
\end{proof}

\subsection{The Gaussian vacuum presentation}
\label{sec:xy-toric-gaussian}

\subsubsection{Projection and exact period}

To bring the toric family into the setting of
Corollary~\ref{mom-gaussian-boundary}, we first identify the
physical scale and the second coordinate on the neck.  In the
normal form the deck involution interchanges the two sheets over
$U$, sending $(U,V)$ to $(U,-V)$.  For a differential $\omega$
write $\omega_{\mathrm{odd}}=(\omega-\sigma^*\omega)/2$ and
$\omega_{\mathrm{even}}=(\omega+\sigma^*\omega)/2$, where
$\sigma$ is this involution.  Completing the square transverse to
the projection and applying the parameter-dependent Morse lemma in
the projection direction gives the following form \cite[Proposition~2.2]{CCFZ}.
\begin{equation}\label{eq:xy-toric-normal-form}
 V^2=U^2-\epsilon^2,\qquad
 x_f=\chi(U;\epsilon^2,s),\qquad
 (y\,\dd x_f)_{\mathrm{odd}}
 =M(U,\epsilon^2,s)V\,\dd U,
 \qquad M(0,0,s_0)\ne0.
\end{equation}
The functions $\chi,M$ are holomorphic and $\chi_U=\partial_U\chi$
is a unit.  The original $q$ is a holomorphic function of
$(\epsilon^2,s)$ with nonzero derivative in $\epsilon^2$.
The geometric plumbing parameter is $\epsilon^2$, denoted
$\lambda$ in the normal form of \cite{CCFZ}.  We reserve $\lambda$
for the physical scale $-t$.  The function $U$ is a projection
with simple ramification.  Its use as first spectral function
requires the simultaneous change of the second function
\[
 \widetilde x=U,\qquad \widetilde y=\chi_Uy .
\]

All differentials in the following calculation keep $(\epsilon,s)$
fixed.  Then
\[
 \dd x_f=\chi_U\dd U,\qquad
 \widetilde y\,\dd\widetilde x=y\,\dd x_f.
\]
The unit $\chi_U$ preserves the simple critical locus, and the
local inverse of $\chi$ identifies the two projection involutions.

For a point $p$ of the neck, $U(p)=U(\sigma p)$ and hence
\[
 (\widetilde y(p)-\widetilde y(\sigma p))\dd U(p)
 =(y(p)-y(\sigma p))\dd x_f(p).
\]
The numerator integral of $B$ along the path between the two
sheets is the same, so \eqref{mom-kernel-convention} gives
identical recursion kernels.  Together with the unchanged regular
data this gives equality of the stable correlators by induction.
Equality of the initial one-forms allows the same closing
primitives and hence proves equality of the free energies.

\emph{Removing the even part.}
Write the transformed second coordinate as
\[
 \widetilde y=E(U,\epsilon^2,s)+M(U,\epsilon^2,s)V.
\]
Here $E$ is the even part and $MV$ the odd part of the function
under sheet exchange.  Only $2MV$ occurs in the difference in
the kernel.  The stable correlators therefore agree after removing
$E$.  To compute its effect on the closing primitive, take a local
holomorphic primitive $Q$ of $E(U)\dd U$.

If
$U-U(a)=z^2$, it is even in $z$.  By the ordinary-leaf principal parts
in \eqref{eq:closing-local-data} and the graph expansion of
\cite[(3-30), Theorem~3.7]{DOSS}, the polar part of a stable
one-form is a sum of $\dd z/z^{2d+2}$, $d\geq0$.
Consequently
\[
 \Res_{z=0}\left(\sum_{j\geq0}Q_jz^{2j}\right)
       \left(\sum_{d\geq0}b_d\frac{\dd z}{z^{2d+2}}
                    +\text{holomorphic}\right)=0:
\]
every exponent $2j-2d-2$ is even.  The residue vanishes at each
recursion point, proving equality of the two vacua.  The same
primitive is single-valued on the normal-form neighborhood, so the
period around the collapsing circle is preserved.  Removing the
even part before extracting the scale $\epsilon^2$ also keeps the
normalized second coordinate regular in the parameter.

For example,
when $M=1$, a constant even term $a$ and $\lambda=\epsilon^2/2$
give, in the coordinate $v$ introduced in
\eqref{eq:xy-toric-uniformization} below,
\[
 (a+V)\dd U
 =\lambda\left(\frac a\epsilon+\frac{v-v^{-1}}2\right)\dd X_2.
\]
The discarded term $a/\epsilon$ makes zero contribution to the
kernel, the closing residues and the period.

Set
\begin{equation}\label{eq:xy-toric-uniformization}
 U=\frac{\epsilon}{2}(v+v^{-1}),\qquad
 V=\frac{\epsilon}{2}(v-v^{-1}),\qquad
 X_2(v)=v+v^{-1}.
\end{equation}
The two zeros of $\dd U$ lie over $U=\pm\epsilon$ and stay at
$v=\pm1$ as the smooth fiber varies. Here the ordinary-node
uniformization supplies the reference model with two recursion points
in the comparison following \eqref{per-X-derivative}. At fixed $\epsilon$,
sheet exchange acts by
$v\mapsto v^{-1}$ and by $z_a\mapsto-z_a$ in a Morse coordinate
at either point.  Changing the square root of the plumbing parameter
acts on the family by $(\epsilon,v)\mapsto(-\epsilon,-v)$, keeping
$(U,V)$ fixed.  This latter action governs descent to $t$.

Orient $\gamma$ by the counterclockwise circle $|v|=1$.  Since
\[
 \dd U=\frac\epsilon2\dd X_2,\qquad
 V\dd U=\frac{\epsilon^2}{4}
          (v-2v^{-1}+v^{-3})\dd v,
\]
the constant term of $M$ contributes $-M(0,0,s)\epsilon^2/2$
to the period.  Terms linear in $U$ have zero $v^{-1}$ coefficient;
more generally, the transformation $(\epsilon,v)\mapsto
(-\epsilon,-v)$ preserves the oriented circle and the initial form,
so the period is even.  We obtain
\begin{equation}\label{eq:xy-toric-leading-period}
 t=-\frac12M(0,0,s)\epsilon^2+O(\epsilon^4).
\end{equation}
Thus $t=\epsilon^2c(\epsilon^2,s)$ with $c$ a holomorphic unit.
Together with the normal-form transverse coordinate, this proves
that $(t,s)$ are coordinates; compare
\cite[Propositions~2.3--2.4]{CCFZ}.  The initial one-form is
holomorphic at the recursion points on the circle.  A homologous
circle in the neck gives the same integral.  Here and below
$\Res_{v=0}$ denotes its Laurent coefficient, or equivalently its
core-circle integral divided by $2\pi i$.  Thus it is defined
on the physical annulus, whose recursion points are $v=\pm1$.

Put $\lambda=-t$.  Transferring $\epsilon/2$ from $\dd U$ to
the second coordinate writes the physical odd initial form as
\[
 (y\,\dd x_f)_{\mathrm{odd}}
   =\lambda\widehat y_{\mathrm L}\dd X_2,
\]
where
\begin{equation}\label{eq:xy-toric-y-laurent}
 \widehat y_{\mathrm L}(v)
 =\frac{\epsilon^2}{4\lambda}
   M(\epsilon X_2(v)/2,\epsilon^2,s)(v-v^{-1}).
\end{equation}
The physical scale $\lambda$ multiplies only the neck initial
one-form. The leading term of $\widehat y_{\mathrm L}$ is $(v-v^{-1})/2$.  To see its degree bound, expand
\[
 M(U,\epsilon^2,s)=\sum_{a,b\geq0}M_{ab}(s)U^a\epsilon^{2b}.
\]
Before multiplication by the scalar unit $\epsilon^2/\lambda$,
each term contributes a constant multiple of
$\epsilon^{a+2b}(v+v^{-1})^a(v-v^{-1})$.  At order
$\epsilon^r$ its exponents have absolute value at most $r+1$.
Multiplication by a scalar power series with nonnegative orders
preserves the bound.  Each parameter coefficient is therefore a
Laurent polynomial.  To reach the reference second coordinate $v$
we next project these coefficients by an operation on the closed
graph sum.

\subsubsection{A projection valid in the vacuum}

The residue closure allows more flexibility in the choice of the
two-point representative than the recursion with ordinary outputs.
On the recursion disks, a sheet-invariant change of $y$ cancels
directly from the kernel.  For a change of $B$, we first identify
the edge and leaf weights affected by the change and then take the
closing residue.  Holomorphy below is local at the recursion points.

\begin{lemma}\label{lem:xy-gaussian-projection}

On the block $X_2=v+v^{-1}$, let $\sigma(v)=v^{-1}$.
The closed vacuum is invariant under addition of a deck-invariant
holomorphic local function to $y$.  It is also invariant under a
symmetric regular bidifferential correction formed from terms each
invariant as a one-form in at least one distinguished variable.
This includes edges joining the neck to a regular recursion point.
\end{lemma}

\begin{proof}
An invariant holomorphic function is locally a holomorphic function
of $X_2$.  Its contribution cancels from $y(q)-y(\sigma q)$,
and the primitive of its product with $\dd X_2$ is even in the
local Morse coordinate.  The kernel and closure calculation above
therefore proves the first assertion.

For the second assertion choose $X_2-X_2(a)=z_a^2$ at each neck
point, with $\sigma(z_a)=-z_a$.  Functions and one-forms have
different parity conventions:
\[
 \sigma^*(f(z_a)\dd z_a)=-f(-z_a)\dd z_a.
\]
An invariant one-form consequently has an odd coefficient, whereas
the polar part $\dd z_a/z_a^{2d+2}$ of a stable one-form is
anti-invariant.  On any pair of recursion disks write the regular
part of the bidifferential as
\[
 B_{\mathrm{reg}}^{ij}(z,z')
   =\sum_{m,n\geq0}b_{mn}^{ij}z^m(z')^n\dd z\,\dd z'.
\]
The local graph formula of \cite[Theorem~3.7, (3-28)--(3-31)]{DOSS}
reads an internal edge through
\[
 b_{2p,2q}^{ij}(2p-1)!!(2q-1)!!,\qquad (-1)!!=1.
\]
A correction invariant as a one-form at one neck endpoint has only
odd powers at that endpoint, hence changes none of these even--even
coefficients.  One such endpoint suffices, including on a mixed
edge whose other endpoint is regular.  Linearity gives the same
conclusion for symmetric sums of terms with different invariant
endpoints.  The vertices here are the local intersection-number
vertices of the DOSS expansion recalled before Lemma~\ref{mom-relative}.

It remains to check what an ordinary output does.  At fixed $x,y$
group the local graph formula by its ordinary-leaf label:
\[
 \omega_{g,1}(p)=\sum_{a,d}T_{a,d}^{(g)}\dd\xi_{a,d}^{B}(p).
\]
The coefficients $T_{a,d}^{(g)}$ contain the internal vertices,
edges and dilaton leaves.  They are unchanged by the present
correction, since the vertex and dilaton data are fixed and all
internal even--even coefficients are unchanged.  In our
$x-x(a)=z_a^2$ convention the ordinary leaf can be written
\[
 \dd\xi_{a,d}^{B}(p)
  =(2d-1)!!\Res_{q=a}\frac{B(q,p)}{z_a(q)^{2d+1}}.
\]
This is the ordinary-leaf formula \eqref{mom-ordinary-leaf}. Its
Cauchy term has the principal part in \eqref{eq:closing-local-data}.

For a regular correction near an input point $a$ and an output
point with coordinate $w$, write
\[
 \Delta B(q,p)=\sum_{m,n\geq0}c_{mn}z_a(q)^m w(p)^n
                     \dd z_a(q)\,\dd w(p).
\]
Then
\[
 \Delta\dd\xi_{a,d}(p)
    =(2d-1)!!\sum_{n\geq0}c_{2d,n}w^n\dd w
\]
is holomorphic at the output recursion point.  Thus
$\Delta\omega_{g,1}=\sum_{a,d}T_{a,d}^{(g)}\Delta\dd\xi_{a,d}$
is holomorphic there as well.  With $\dd\Phi_b=y\,\dd x$ and
$\Phi_b$ holomorphic on each recursion disk, the actual closing
difference is
\[
 \Delta F_g=\frac1{2-2g}\sum_b\Res_{p=b}
                   \Phi_b(p)\Delta\omega_{g,1}(p)=0.
\]
A general regular $\Delta B$ can change the even--even edge
coefficients and hence $T_{a,d}^{(g)}$. The resulting terms
$\Delta T_{a,d}^{(g)}\dd\xi_{a,d}$ can have poles.
\end{proof}

This argument applies to finite truncations or to fixed formal
coefficients with the required finiteness.  Below the one-point
Laurent coefficients are already finite.  For the bidifferential,
we will first prove finite mode support at each parameter order in
Section~\ref{sec:xy-toric-kernels}, and only then apply the lemma
to its complete formal series.

For every $k\geq1$ we therefore have the vacuum replacements
\begin{equation}\label{eq:xy-toric-projection}
 v^{-k}\equiv-v^k\pmod{\C[X_2]},\qquad
 v^{-k-1}\dd v\equiv v^{k-1}\dd v
 \pmod{\text{deck-invariant one-forms}}.
\end{equation}
The equivalence denotes equality of the closed free energies for
$g\geq2$.  It gives local representatives for evaluating this vacuum
in the original geometric polarization.  Ordinary leaves can change
by holomorphic forms, by the ordinary-leaf calculation above.

Let $S_k=v^k+v^{-k}$.  The recurrence
\[
 S_0=2,\qquad S_1=X_2,\qquad S_{k+1}=X_2S_k-S_{k-1}
\]
shows that $S_k\in\C[X_2]$; for example
$S_2=X_2^2-2$ and $S_3=X_2^3-3X_2$.
Thus $v^{-k}-(-v^k)=S_k$ is an allowed invariant function.
Differentiating instead gives
\[
 \dd S_k=k(v^{k-1}-v^{-k-1})\dd v.
\]
Its invariance proves the one-form rule.  Pullback of the
differential accounts for the sign difference between the two rules.
In particular, $(v-v^{-1})/2\equiv v$, obtained by adding
$X_2/2$.  This representative has the reference second coordinate at order zero.

If $\mathcal P$ denotes the one-form replacement on a finite
Laurent sum with no $\dd v/v$ mode, then
\[
 \eta\otimes\xi-\mathcal P\eta\otimes\mathcal P\xi
 =(\eta-\mathcal P\eta)\otimes\xi
       +\mathcal P\eta\otimes(\xi-\mathcal P\xi).
\]
Each summand has an invariant one-form at a neck endpoint, so the
two replacements together lie in the correction space of
Lemma~\ref{lem:xy-gaussian-projection}.  Applying the same rule
to both endpoints preserves symmetry; for a mixed term only the
neck endpoint is changed.  We will apply this rule only to the
regular correction $B-B_0$, never to the Cauchy singular part.
The rule requires $k\geq1$ and does not remove $\dd v/v$;
that zero mode will be excluded by a separate period argument.

\emph{The polynomial second coordinate.}
Write $\mathscr A=\C\{s-s_0\}$.  If
\[
 [\epsilon^r]\widehat y_{\mathrm L}
       =\sum_{j=-(r+1)}^{r+1}a_{r,j}(s)v^j,
\]
the first rule in \eqref{eq:xy-toric-projection}, followed by
removal of the constant, gives
\[
 p_r(v)=\sum_{k=1}^{r+1}(a_{r,k}-a_{r,-k})v^k.
\]
Its degree is at most $r+1$.  To determine its linear coefficient
we use the exact period. The differences
just added are polynomials $R(X_2)$, and
$R(X_2)\dd X_2=\dd Q(X_2)$ for a polynomial $Q$.
They have zero Laurent residue.  Thus these polynomial replacements preserve the integral around
the core circle.

The exact normalization, including the full unit in $t$, gives
\[
 \Res_{v=0}\widehat y_{\mathrm L}\dd X_2
       =\frac t\lambda=-1,
 \qquad
 \Res_{v=0}p(v)\dd X_2=-[v]p(v),
\]
where the second equality follows from
$\dd X_2=(1-v^{-2})\dd v$ and $p$ being polynomial.
The entire formal linear coefficient of the projected coordinate
is therefore exactly one.  We obtain
\begin{equation}\label{eq:xy-toric-y-polynomial}
 \widehat y=v+\sum_{r\geq1}\epsilon^r f_r(v),\qquad
 f_r\in v^2\C\{s-s_0\}[v],\qquad \deg f_r\leq r+1.
\end{equation}
For example, in the local formula
$M(U)=1+\alpha U$ gives $\lambda=\epsilon^2/2$ and
\[
 \widehat y_{\mathrm L}
 =\frac{v-v^{-1}}2+\frac{\alpha\epsilon}{4}(v^2-v^{-2})
 \quad\longmapsto\quad v+\frac{\alpha\epsilon}{2}v^2.
\]

\subsection{Plumbing kernels and completion of the proof}
\label{sec:xy-toric-kernels}

\subsubsection{The two-collar filtration}

The normalized second coordinate satisfies the required degree bound.
For the two-point datum we need bounds in two variables, including
when the other endpoint is on a regular disk.  On the annular neck
the sign of a Laurent mode selects the physical boundary on which
its coefficient can be estimated.  The two boundary coordinates are
\begin{equation}\label{eq:xy-toric-plumbing}
 z_+=U+V=\epsilon v,\qquad
 z_-=U-V=\epsilon/v,
 \qquad z_+z_-=\epsilon^2.
\end{equation}
For fixed small nonzero $\epsilon$, a common plumbing region has
the form
\[
 |\epsilon|/r_0<|v|<r_0/|\epsilon|.
\]
Choose physical collar circles strictly inside the available
$z_+$ and $z_-$ coordinate domains.  For the first variable take
fixed radii $R_{v,+},R_{v,-}$, and for the second take
$R_{w,+},R_{w,-}$.  In the scaled variable their equations are
\[
 |z_+|=R_{v,+}\ \Longleftrightarrow\ |v|=R_{v,+}/|\epsilon|,
 \qquad
 |z_-|=R_{v,-}\ \Longleftrightarrow\ |v|=|\epsilon|/R_{v,-}.
\]
There are four products, according to independently choosing $+$
or $-$ at the two endpoints.  On each same-side product choose
distinct radii, so that it avoids the diagonal.  These choices can
be made on a common small parameter neighborhood.

The fixed-collar statements of
\cite[Theorem~3.1 and Corollary~3.3]{CCFZ} give bounds on all four
physical circle products, locally uniformly in the spectators.
For the regular block, the analytic family and good framing supply
the holomorphic one-point germs and unit slopes.  For its
bidifferential, take fixed contours around the limiting regular
points, avoiding those points themselves.  The cited bounds apply
on these contours.  The bidifferential has no additional poles at
recursion points, so after subtraction of its diagonal Cauchy part,
the Cauchy formula in the point variables extends the holomorphic
parameter dependence and bounds to smaller regular disks and their
finite jets.  This uses the fixed-compact bound on the contours and Cauchy
estimates inside them.  The exterior complex structure varies with
the transverse parameter as in the geometric family.  The bounds
are on differentials in the physical coordinates, including the
coordinate Jacobians.

Put
\[
 B_0=\frac{\dd v\,\dd w}{(v-w)^2},\qquad
 \beta_\epsilon=B_{\mathrm{neck},\mathrm{neck}}-B_0.
\]
The fundamental bidifferential has only its standard diagonal
double pole, with the same principal part as $B_0$.  For each
$\epsilon\ne0$, their difference is holomorphic throughout the
product plumbing annulus, including its diagonal.  A mixed
restriction is likewise holomorphic throughout the neck variable,
since the other variable lies in a disjoint regular region.  This
point-variable holomorphy, for fixed nonzero $\epsilon$, is the
property needed for the next contour deformation.

It is the subtraction of $B_0$ that permits the Laurent contours
to be moved independently.  For example, before subtraction a
weighted contour crossing $v=w$ would pick up
\[
 \Res_{v=w}v^{-k}B_0(v,w)=-k w^{-k-1}\dd w,
\]
which is generally nonzero.  Subtraction removes precisely this
obstruction to independent contour deformation.

\emph{Zero modes.}
The Laurent basis for one-forms is $v^{k-1}\dd v$.
The mode $k=0$ is $\dd v/v$.  It is detected by the core period,
which vanishes for the bidifferential in the adapted polarization.  For a nonseparating
neck the core is a vanishing $A$-cycle, so the adapted normalization
of $B$ makes its integral zero in either variable.  For a separating
neck the core bounds a subsurface of the compactified smooth fiber.
Fixing the other point, $B$ has no puncture poles there; its
possible diagonal double pole has residue zero.  The residue
theorem again makes the boundary integral zero.  This reasoning
also applies to a mixed restriction.

The Cauchy kernel has zero core period, since its possible double
pole has zero residue (or since it is an exact differential in
either variable).  Hence $\beta_\epsilon$ has no zero mode in
either variable.  The argument uses the periods of the fundamental
bidifferential.  The initial logarithmic one-form has the separate
period $t$ computed in \eqref{eq:xy-toric-leading-period}.  All
remaining bidifferential modes now satisfy $|k|-1\geq0$, as
required by the one-form replacement.

\emph{Laurent coefficients and parameter orders.}
We may now write
\begin{equation}\label{eq:xy-toric-B-laurent}
 \beta_\epsilon
 =\sum_{k,l\in\mathbb Z\setminus\{0\}}
 c_{kl}(\epsilon,s)v^{k-1}w^{l-1}\dd v\,\dd w.
\end{equation}
For fixed nonzero $\epsilon$ the series converges normally on
compact subsets of the product annulus.  Its coefficient formula is
\begin{equation}\label{eq:xy-toric-coefficient-integral}
 c_{kl}=\frac{1}{(2\pi i)^2}
 \int\!\int v^{-k}w^{-l}\beta_\epsilon.
\end{equation}
The integrals are over positively oriented circles $\Gamma_v$ and
$\Gamma_w$ in the respective annuli.  The factors $v^{-k},w^{-l}$
are holomorphic on the annuli.  We may thus move the two circles
independently within them.  To estimate a coefficient, move the first circle to
the $+$ collar if $k>0$, and to the $-$ collar if $k<0$:
\[
 \begin{array}{ll}
 k>0:& |v^{-k}|=(|\epsilon|/R_{v,+})^k,\\
 k<0:& |v^{-k}|=(|\epsilon|/R_{v,-})^{|k|}.
 \end{array}
\]
Choose the second circle by the sign of $l$ in the same way.
The inverse coordinate $z_-=\epsilon/v$ reverses circle
orientation.  In an exact transformed integral its differential
and orientation are both retained; in the following absolute
integral estimate this sign has no effect.

We also need a uniform bound for the kernel being subtracted.
For two points on the same $+$ collar, $z=\epsilon v$ and
$\zeta=\epsilon w$ give
\[
 B_0=\frac{\dd z\,\dd\zeta}{(z-\zeta)^2}.
\]
The same expression holds when both coordinates are inverted,
by direct substitution or M\"obius invariance.  The distinct
same-side radii bound its denominator away from zero.  For
opposite collars, $z=\epsilon v$ and $\zeta=\epsilon/w$ give
\[
 B_0=-\frac{\epsilon^2\,\dd z\,\dd\zeta}
                  {(z\zeta-\epsilon^2)^2},\qquad
 |z\zeta-\epsilon^2|\geq R_{v,+}R_{w,-}-|\epsilon|^2.
\]
The latter lower bound is positive after shrinking the common
parameter neighborhood; the other opposite-side case is analogous.
Together with the bounds for $B$, this bounds the absolute
integral of $\beta_\epsilon$ on each physical circle product by
a common constant.  Integration in the fixed physical coordinates
includes the Jacobians of both variable changes.

Keeping the dependence on the mode indices explicit, there is a
constant $C$, independent of $k,l$, such that
\[
 |c_{kl}(\epsilon,s)|\leq
 C\left(\frac{|\epsilon|}{R_{v,\operatorname{sgn}k}}\right)^{|k|}
  \left(\frac{|\epsilon|}{R_{w,\operatorname{sgn}l}}\right)^{|l|}.
\]
The four radii and $C$ may be fixed uniformly on a smaller
spectator neighborhood.  In particular,
\begin{equation}\label{eq:xy-toric-B-filtration}
 c_{kl}=O\bigl(|\epsilon|^{|k|+|l|}\bigr),\qquad
 c_{kl}\in\epsilon^{|k|+|l|}\C\{\epsilon,s-s_0\}.
\end{equation}
To see divisibility in the analytic local ring, define each
coefficient on circles of fixed scaled radii, which belong to the
common annulus for all sufficiently small nonzero $\epsilon$.
Work first on simply connected parameter charts,
where the family and its adapted bidifferential are holomorphic.
The uniqueness and gluing of the adapted $A$-normalized
bidifferential, as used in \cite[Theorem~4.3]{CCFZ}, make these
bidifferentials agree on overlaps of the punctured cover.  The
coefficient integrals are consequently holomorphic in
$(\epsilon,s)$ there.  Contour movement
then gives the estimate above.  The quotient
$c_{kl}/\epsilon^{|k|+|l|}$ is holomorphic off $\epsilon=0$
and locally bounded uniformly in $s$; removable singularities
give a joint holomorphic extension.  The fixed scaled circles
give holomorphic dependence on the parameters, and the movable
collar circles give the order bound.

For a mixed kernel, perform the single coefficient integral in
the neck variable, with the other point in a fixed regular chart:
\[
 c_k(\epsilon,s;p)=\frac1{2\pi i}
                 \int_{\Gamma_v}v^{-k}B_{\mathrm{neck},\mathrm{reg}}(v,p).
\]
The same choice of collar and the zero-period argument give
\begin{equation}\label{eq:xy-toric-mixed-filtration}
 B_{\mathrm{neck},\mathrm{reg}}(v,p)
 =\sum_{k\ne0}c_k(\epsilon,s;p)v^{k-1}\dd v,
 \qquad
 c_k\in\epsilon^{|k|}\mathcal O_{\epsilon,s,p}\,\dd p.
\end{equation}
Thus in a chart $c_k=\epsilon^{|k|}h_k(\epsilon,s,p)\dd p$
with $h_k$ holomorphic.  On a smaller regular chart, Cauchy
estimates in the point variable bound each fixed derivative of
$h_k$ and preserve the displayed power of $\epsilon$.

The divisibility statements have the immediate formal consequence
\[
 [\epsilon^r]c_{kl}\ne0\ \Longrightarrow\ |k|+|l|\leq r,
 \qquad
 [\epsilon^r]c_k\ne0\ \Longrightarrow\ |k|\leq r.
\]
Each parameter coefficient therefore involves only finitely many
neck modes.  For example, a neck--neck correction has no order-one
term; at order two only $|k|=|l|=1$ can occur.  After projection
these four modes all have polynomial degree zero.

\emph{Actual scaled jets.}
The same estimates contain more information than modewise
divisibility.  On fixed neighborhoods of $v=\pm1$ and $w=\pm1$
choose $0<m\leq |v|,|w|\leq M$, and put
$L=\max(M,m^{-1})$ and $R_*$ equal to the smallest of the four
physical radii.  The coefficient of $\dd v\,\dd w$ in an
individual term is bounded by
\[
 C m^{-2}\left(\frac{|\epsilon|L}{R_*}\right)^{|k|+|l|}.
\]
For $|\epsilon|L/R_*<1$ the sum over nonzero $k,l$ is a
product of convergent geometric series, uniformly on smaller
parameter and point-variable neighborhoods.  Since each
coefficient already extends holomorphically, the normally
convergent sum is jointly holomorphic there, including at
$\epsilon=0$.  Fixed orders of point differentiation introduce
only polynomial factors in $|k|,|l|$ and additional fixed powers
of $m^{-1}$; the series still converge normally.  The single-mode
bound for mixed kernels proves the identical statement at their
neck endpoints and, by Cauchy estimates, in the regular charts.

This proves holomorphy of the regular parts of the actual scaled
bidifferentials $B$ and of all their finite jets.  The universal
diagonal Cauchy singularity is kept separately.  On changing from
$v$ to a fixed Morse coordinate its difference from the standard
local Cauchy bidifferential is again holomorphic. The explicit
$\epsilon^{-2}$ in the neck recursion kernel enters through its
denominator, as computed below.

\subsubsection{Application of the local cancellation theorem}

\emph{Polynomial presentation.}
The mirror equation is a finite Laurent polynomial, but the local
coordinate changes, the implicit expansions at the ramification
points and the coefficients of the normalized bidifferential all
have parameter series.  On the graph side the number of deformation
insertions can also grow with parameter order.  The preceding
estimates give the finite support needed to project the neck modes
at each order.  We first identify the resulting polynomial data,
and then compare their vacuum with the geometric free energy at
each fixed genus and Laurent order.

Apply the one-form rule in
\eqref{eq:xy-toric-projection} to each neck endpoint of each
coefficient of \eqref{eq:xy-toric-B-laurent}.  For $k\ne0$ it is
\[
 v^{k-1}\dd v\equiv v^{|k|-1}\dd v.
\]
At order $\epsilon^r$, a neck--neck term consequently has degree
\[
 (|k|-1)+(|l|-1)=|k|+|l|-2\leq r-2,
\]
while the neck degree of a mixed term is $|k|-1\leq r-1$.
Thus
\[
 B_{\mathrm{neck},\mathrm{neck}}
 \equiv B_0+\sum_{r\geq1}\epsilon^r b_r(v,w)\dd v\,\dd w,
 \qquad \deg b_r\leq r-2.
\]
Symmetry is preserved by making the same replacement at both
endpoints.  Only the regular correction is projected; $B_0$ and
all regular--regular data retain their geometric values.  Thus the
one-point bound \eqref{eq:xy-toric-y-polynomial}, the two-point
bounds above and the exact scale $\lambda=-t$ place the distinguished
block in the setting of Theorem~\ref{xy-local-gap}.  At the regular
points good framing supplies unit local slopes, and the Cauchy
estimates from the varying exterior family supply holomorphic jets
of the internal bidifferential.  The mixed degree bound just obtained
is the remaining hypothesis of Theorem~\ref{xy-regular-extension}.

In the block-diagonal reference of Theorem~\ref{xy-regular-extension},
the regular block carries its actual internal data at $(\epsilon,s)$.
Its isolated vacuum is $F_g^{\mathrm{reg}}(\epsilon,s)$ as defined in
Section~\ref{sec:xy-toric-statement}. Every relative insertion
meets the neck, so each nonreference connected graph contains a
distinguished vertex.

\emph{Meromorphicity of the geometric vacuum.}
Let $F_g^{\mathrm{geom}}=F_g^c$ denote the vacuum computed on
$\mathcal S_{q,s}$, and let $F_g^{\mathrm{proj,for}}$ denote the
formal vacuum of the polynomial presentation with its physical
neck scale $\lambda$.  Consider first the geometric data.  After
the diagonal Cauchy singularity is separated off, the preceding
collar estimates give holomorphic jets of the scaled bidifferential
near the neck points $v=\pm1$, jointly in $(\epsilon,s)$.

In a fixed Morse coordinate $X_2-X_2(a)=z_a^2$, the physical
odd second coordinate has the form
\[
 y_{\mathrm{neck,odd}}
 =\epsilon^2\bigl(a_1(\epsilon,s)z_a
                  +a_3(\epsilon,s)z_a^3+\cdots\bigr),
 \qquad a_1(0,s_0)\ne0.
\]
Indeed it is $\epsilon^2M(\epsilon X_2/2,\epsilon^2,s)
(v-v^{-1})/4$; the ratio $(v-v^{-1})/z_a$ has a nonzero
limit at either simple recursion point.  The denominator of the
recursion kernel thus starts with
\[
 (y(z_a)-y(-z_a))\dd X_2
    =4\epsilon^2a_1(\epsilon,s)z_a^2
                 \bigl(1+O(z_a^2)\bigr)\dd z_a.
\]
Thus the recursion kernel $K$ has an explicit $\epsilon^{-2}$
factor at a neck point, although the regular $B$-jets are
holomorphic.  At regular recursion points the corresponding
leading slopes are units by the analytic family and good framing.
The fixed-collar estimates for the varying exterior family,
followed by local Cauchy estimates, give holomorphic regular
$B$-jets there.  Consequently the finite local coefficients of
the regular recursion kernels are holomorphic in the parameters.

For each fixed stable recursion type, the iterated residues use
only finitely many orders of these actual jets.  Expansion of the
inverse local denominator to the order needed for a residue uses
only finitely many inverse powers of the leading slope.  The
finite recursion down to the initial data, followed by closure,
therefore gives a finite expression in holomorphic germs and
inverse slopes.  After shrinking the parameter neighborhood so
that all the leading units stay nonzero, there is an integer
$M_g\geq0$ such that
\[
 \epsilon^{M_g}F_g^{\mathrm{geom}}\in\C\{\epsilon,s-s_0\}.
\]
For the regular vacuum the corresponding slopes are all units,
so $F_g^{\mathrm{reg}}(\epsilon,s)$ is holomorphic.  These assertions
use the analyticity of the input jets on the parameter cover and the
explicit powers of $\epsilon$ in the recursion.

\emph{The Laurent expansion of the geometric vacuum.}
We compare the geometric recursion and the polynomial presentation
at a fixed Laurent order, using the coordinate comparison and the
vacuum projection of Lemma~\ref{lem:xy-gaussian-projection}.

On the actual side, fix $g$ and a Laurent order $m$.  The residue
recursion and closure just used express $F_g^{\mathrm{geom}}$
through finitely many actual holomorphic spectral jets, inverses
of leading units, and explicit powers of $\epsilon$, including
the negative powers extracted from neck slopes.  Formal
expansion in $\epsilon$ commutes with these finite sums,
products, unit inversions and local residues in the fixed local
coordinates.  In particular, for units $a,\widetilde a$,
\[
 a^{-1}-\widetilde a^{-1}
       =\frac{\widetilde a-a}{a\widetilde a},
\]
so sufficiently deep agreement of the units gives the same
agreement of their inverses.  A sufficiently deep truncation of
the input parameter series therefore determines
$[\epsilon^m]F_g^{\mathrm{geom}}$.  Its required depth depends
on $g,m$ and on the explicit negative powers in intermediate
expressions.  In making this choice, factor each neck slope into
$\epsilon^2$ and a unit, and truncate the unit before taking its
inverse.  The explicit intermediate powers then give a sufficient
truncation depth, including when individual terms have higher pole
orders than the final sum.

On the projected relative-graph side, apply the completion
argument of Theorem~\ref{mom-filtered-graph} with $q=2$ to
the polynomial data already obtained above.  If $R$ is the
total marked order, it gives
\[
 \operatorname{ord}_\epsilon\operatorname{Cont}_\Gamma
       \geq R-2(2g-2),\qquad
 [\epsilon^m]\operatorname{Cont}_\Gamma\ne0
       \ \Longrightarrow\ R\leq m+2(2g-2).
\]
This is the general completion estimate.  Each deformation
insertion has positive order, and at each marked order the projection
uses finitely many Laurent modes.  Stability and the bound on $R$
leave finitely many insertions, modes and reference vertex types
at the prescribed $g,m$.  Each of these vertex coefficients is
determined by finite local jets.  Thus the polynomial presentation
also admits a sufficiently deep finite input truncation for the
coefficient in question.

For the fixed pair $(g,m)$, take the deeper of the two input
truncations, retaining the physical scales and leading units.
There are only finitely many Laurent modes at its retained orders.
The change of projection and the removal of the even part preserve
the closing residue, and Lemma~\ref{lem:xy-gaussian-projection}
allows each finite mode replacement. Thus the geometric recursion
and the projected vacuum have the same coefficient of $\epsilon^m$.
For $\mathscr A=\C\{s-s_0\}$ this identifies
\[
 \bigl(F_g^{\mathrm{geom}}\bigr)^{\mathrm{Laurent}}
       =F_g^{\mathrm{proj,for}}
       \quad\text{in }\mathscr A[[\epsilon]][\epsilon^{-1}].
\]

We can now apply the estimate on the parameter cover in
Corollary~\ref{mom-gaussian-boundary}. The polynomial data satisfy the
distinguished and mixed degree bounds, the regular block is taken
at the current parameters, and the geometric vacuum is meromorphic
on the square-root cover. Proposition~\ref{gauss-reference-constant}
gives $C_g=B_{2g}/(2g(2g-2))$ for the reference vacuum. Since
$\lambda=-t$ and $2-2g$ is even, its physical contribution is
$C_gt^{2-2g}$. The strict Gaussian bound in the corollary and
the analytic completion on the cover therefore give
\begin{equation}\label{eq:xy-toric-formal-gap}
 F_g^c-C_gt^{2-2g}-F_g^{\mathrm{reg}}(\epsilon,s)
       \in\epsilon^2\C\{\epsilon,s-s_0\}.
\end{equation}

For descent, the good framing and conifold-adapted marking are those
of \cite[Theorem~4.3]{CCFZ}. The normalized bidifferential and
covariance of recursion give the gluing of the geometric vacuum on
the punctured base and its invariance under
$(\epsilon,v)\mapsto(-\epsilon,-v)$. Thus the complete remainder
$H_g=F_g^c-C_gt^{2-2g}$ satisfies the descent hypothesis of
Corollary~\ref{mom-gaussian-boundary}. In the exact period this yields
\[
 H_g\in\C\{t,s-s_0\},\qquad H_g(0,s)=F_g^{\mathrm{reg}}(0,s).
\]
In particular,
\[
 F_g^c(t,s)=C_gt^{2-2g}+F_g^{\mathrm{reg}}(0,s)+tJ_g(t,s),
 \qquad J_g\in\C\{t,s-s_0\}.
\]
For a pure Gaussian block the regular vacuum is zero. This proves
Theorem~\ref{xy-toric-gap} and recovers the mirror-curve gap in this
polarization \cite[Theorem~5.1 and Corollary~5.2]{CCFZ}.

\end{document}